\documentclass{article}
\usepackage{amsmath,amssymb,amsthm,mathtools,mathrsfs}
\usepackage{microtype}
\usepackage[linkcolor=blue,colorlinks=true,urlcolor=red,bookmarksopen=true]{hyperref}
\numberwithin{equation}{section}
\allowdisplaybreaks[3]
\newcommand{\R}{\mathbb R}

\newcommand{\Div}{\operatorname{div}}
\newcommand{\tr}{\operatorname{tr}}

\newcommand{\eps}{\varepsilon}

\newtheorem{theorem}{Theorem}[section]
\newtheorem{lemma}{Lemma}[section]
\newtheorem{remark}{Remark}[section]
\newtheorem{proposition}{Proposition}[section]
\newtheorem{corollary}{Corollary}[section]
\title{Large-data global strong solutions to the multidimensional
compressible Navier--Stokes--Korteweg equations with degenerate
viscosity and far-field vacuum}
\author{Yongteng G{\small U}$^{a}$, Xiangdi H{\small UANG}$^{a}$\thanks{Email addresses: guyongteng@amss.ac.cn (Y. T. Gu); xdhuang@amss.ac.cn (X. D. Huang); muxilei@amss.ac.cn (M. X. Lei)}, Muxi L{\small EI}$^{a}$   \\  
	{\normalsize a. Institute of Mathematics, Academy of Mathematics and Systems Science,}\\
	{\normalsize Chinese Academy of Sciences, Beijing 100190, China;}\\
}
\date{}
\begin{document}
\maketitle
\begin{abstract}
This paper studies the Cauchy problem for the compressible Navier--Stokes--Korteweg equations in two and three spatial dimensions, and proves the existence and uniqueness of global strong solutions for arbitrarily large initial data in the far-field vacuum case, without any symmetry assumptions. The viscosity coefficient is proportional to \(\rho^\alpha\), and the pressure satisfies \(P(\rho)=\rho^\gamma\).
For a given positive density profile \(\Omega\) with suitable algebraic decay, we assume that the initial data satisfy
\(\rho_0>0\),
\(\rho_0^{\alpha-1}-\Omega^{\alpha-1}\in H^3\),
and \(u_0\in H^2\).

When \(\nu=\varepsilon>0\), the two-dimensional case allows
\(1/2<\alpha<1\) and \(\gamma\ge1\), while the three-dimensional case allows
\(\alpha_\dagger<\alpha<1\) and \(1\le\gamma\le6\alpha-3\),
where \(\alpha_\dagger=0.67816268\ldots\).
When \(\nu>\varepsilon>0\), we also give an explicit admissible range for the parameter ratio
\(\nu/\varepsilon\).

The main difficulty lies in the fact that the diffusion coefficient \(\rho^{\alpha-1}\) tends to infinity at spatial infinity. By combining joint moment estimates with local estimates on diffusion scales, we prove that on any finite time interval the density remains comparable from both sides to the initial density, and that the velocity \(u\) and \(\nabla\rho^{\alpha-1}\) remain uniformly bounded. In addition, we give an explicit far-field acceleration
\(G_\Omega\) such that, even though the velocity itself need not be square integrable, we still have
\(u-tG_\Omega\in C([0,T];H^2)\cap L^2(0,T;H^3)\).
\end{abstract}
\par\vspace{4mm}
\par\vspace{4mm}
\begingroup
\providecommand{\tocsection}[3]{\if\relax\detokenize{#2}\relax\else\numberline{#2}\fi#3}
\providecommand{\tocsubsection}{\tocsection}
\providecommand{\tocparagraph}{\tocsection}
\tableofcontents
\endgroup

\section{Introduction}\label{sec:intro}
We study the Cauchy problem for a fluid on $\mathbb{R}^N$ ($N=2,3$) with density $\rho$ and velocity $u$. Under the normalization $P(\rho)=\rho^\gamma$, the equations are
\begin{equation}\label{main:NSK}
\begin{aligned}
 &\partial_t\rho+\operatorname{div}(\rho u)=0,\\
 &\rho(\partial_t+u\cdot\nabla)u+\nabla P(\rho)\\
 &\qquad=\operatorname{div}\{2\mu(\rho)\mathcal D u+\lambda(\rho)(\operatorname{div} u)I\}\\
 &\qquad\quad+\rho\nabla\{\kappa(\rho)\Delta\rho+
                      \tfrac12\kappa'(\rho)|\nabla\rho|^2\}.
\end{aligned}
\end{equation}
We take
\[
 \mu(\rho)=\nu\rho^\alpha,\qquad
 \lambda(\rho)=2\nu(\alpha-1)\rho^\alpha,
 \qquad
 \kappa(\rho)=\varepsilon^2\alpha^2\rho^{2\alpha-3}.
\]
Here $(\nabla u)_{ij}=\partial_j u_i$, the divergence of a matrix is taken row-wise, and $\mathcal D u=(\nabla u+(\nabla u)^{\top})/2$. We prescribe
\begin{equation}\label{en:far}
 (\rho,u)|_{t=0}=(\rho_0,u_0),\qquad
 \lim_{|x|\to\infty}(\rho,u)(t,x)=(0,0).
\end{equation}
We require $\rho_0(x)>0$ at every finite point, and we allow the initial data to be arbitrarily large without any symmetry assumptions. The question is: when $\alpha<1$ and the density tends to zero at infinity, can strong solutions remain positive and regular for all time? In this case, the viscosity $\mu(\rho)$ vanishes in the far field, while the coefficient $\mu(\rho)/\rho=\nu\rho^{\alpha-1}$ in the velocity equation grows unboundedly.

The capillary force in \eqref{main:NSK} involves third-order derivatives of the density. For the thermodynamics of gradient-dependent stresses, we refer to Dunn and Serrin~\cite{Dunn-Serrin}. The viscosity satisfies
\[
 \lambda(\rho)=2\bigl(\rho\mu'(\rho)-\mu(\rho)\bigr),
\]
which is the relation underlying the density-gradient estimate of Bresch, Desjardins, and Lin~\cite{Bresch-Desjardins-Lin}. For our choice of $\kappa$, the effective velocity formulation of Jüngel~\cite{Jungel} and the generalized Bohm identity of Bresch, Couderc, Noble, and Vila~\cite{Bresch-Couderc-Noble-Vila} allow us to eliminate the third-order derivatives. The resulting second-order system has the common diffusion factor $\rho^{\alpha-1}$.

The mathematical analysis of the compressible Navier–Stokes–Korteweg system has a long history. For the multidimensional Cauchy problem, Hattori and Li~\cite{HL} established the global existence of solutions for sufficiently small initial data. Danchin and Desjardins~\cite{DD} developed a well-posedness theory in critical regularity spaces and proved global existence for small perturbations of a stable equilibrium state. For the initial-boundary value problem, Kotschote~\cite{Kotschote} established the local existence and uniqueness of strong solutions by combining maximal regularity estimates with a fixed-point argument.

In the one-dimensional case, substantial progress has been made in the study of solutions with large initial data. Charve and Haspot~\cite{CH} established the global existence of strong solutions for a class of Korteweg systems with density-dependent viscosity and studied the capillary–viscous vanishing limit. Germain and LeFloch~\cite{GL} developed a finite-energy method for a large class of viscosity and capillarity coefficients and, under suitable structural assumptions, established the existence of finite-energy weak solutions. Recently, Antonelli, Bresch, and Spirito~\cite{ABS} proved the global existence of weak solutions for the one-dimensional periodic problem with power-law viscosity and capillarity coefficients. Their result allows the density to vanish on a set of positive measure.

In multiple space dimensions, the appearance of vacuum brings additional difficulties to the analysis of compressible fluids with density-dependent viscosity. In particular, when
\[
 \mu(\rho)=\nu\rho,\qquad
 \lambda(\rho)=0,\qquad
 \kappa(\rho)=\frac{\varepsilon^2}{\rho},
\]
the system \eqref{main:NSK} reduces to the compressible quantum Navier–Stokes equations. For the periodic problem, Antonelli and Spirito~\cite{AS} established, in two and three dimensions, the global existence of finite-energy weak solutions for large initial data under suitable restrictions on the viscosity and capillarity coefficients. Their weak formulation is able to accommodate vacuum regions. Lacroix-Violet and Vasseur~\cite{LVV} introduced a renormalized formulation in the velocity variable and established the global existence of weak solutions as well as the semiclassical limit. For the Cauchy problem, Antonelli, Hientzsch, and Spirito~\cite{AHS} constructed global finite-energy weak solutions in $\R^N$ with nonzero far-field density. In the isothermal case, Carles, Carrapatoso, and Hillairet~\cite{CCH} established the global existence of weak solutions in the whole space in dimensions up to three, under suitable integrability and moment assumptions on the initial data.

Although the weak-solution theory can accommodate vacuum and arbitrarily large initial data in several settings, the global regularity of strong solutions still requires further estimates on the density and velocity. In particular, for viscosity coefficients that degenerate at vacuum, obtaining a positive lower bound on the density is a central difficulty in the continuation of strong solutions.

Recently, substantial progress has been made in the theory of global existence of strong solutions in multiple dimensions, without symmetry assumptions and for arbitrarily large initial data. For the quantum Navier–Stokes equations with $\nu=\varepsilon$, Huang, Meng, and Zhang~\cite{HMZ} established the global existence of strong solutions for the two- and three-dimensional periodic problem. By developing an improved Nash–Moser iteration, they derived an estimate coupling the effective velocity with the reciprocal of the density, thereby enabling them to obtain a positive lower bound on the density. Subsequently, Huang, Gu, and Lei~\cite{HGL} treated the corresponding Cauchy problem with a strictly positive far-field density. By employing density truncation and a refined iteration argument, they established the global existence of strong solutions for arbitrarily large initial data in the range
\[
 \gamma\ge 1\quad (N=2),\qquad
 1\le\gamma<\frac83\quad (N=3).
\]

For the more general viscosity and capillarity coefficients of the form
\[
 \mu(\rho)=\nu\rho^\alpha,\qquad
 \lambda(\rho)=2\nu(\alpha-1)\rho^\alpha,\qquad
 \kappa(\rho)=\varepsilon^2\alpha^2\rho^{2\alpha-3},
\]
Gu, Huang, Meng, and Zhou~\cite{GHMZ} established the global existence and uniqueness of strong solutions for arbitrarily large periodic initial data in two and three dimensions, within an admissible range of $\alpha<1$ and $\nu\ge\varepsilon>0$. Their analysis exploits the algebraic structure of the viscosity and capillarity coefficients to derive higher-order velocity moment estimates and pointwise bounds on the density. Subsequently, Huang, Lei, and Zhou~\cite{HLZ} extended the large-initial-data theory to the Cauchy problem in $\R^N$ with a strictly positive far-field density. In both works, a key step is to establish two-sided bounds on the density,
\[
 C_T^{-1}\le\rho(t,x)\le C_T,\qquad 0\le t\le T,
\]
which guarantee that the diffusion coefficient $\rho^{\alpha-1}$ remains bounded above and below by positive constants on every finite time interval.

When the density tends to zero at spatial infinity, the situation changes significantly. For the quantum Navier–Stokes equations with $\alpha=1$ and $\nu=\varepsilon=1$, Gu, Huang, and Lei~\cite{GHLvac} established the global existence and uniqueness of strong solutions for the Cauchy problem with arbitrarily large initial data and far-field vacuum, in the range
\[
 \gamma\ge 1\quad (N=2),\qquad
 1\le\gamma\le 3\quad (N=3).
\]
Under suitable regularity and decay assumptions on the initial data, they obtained the pointwise estimates
\[
 C_T^{-1}\rho_0(x)\le\rho(t,x)\le C_T\rho_0(x),
 \qquad 0\le t\le T,
\]
together with uniform bounds on the effective velocity $u+\nabla\log\rho$ and the logarithmic density gradient $\nabla\log\rho$. These estimates allow the strong solution to be continued without requiring the density to have a uniform positive lower bound over the whole space.

The results in \cite{GHMZ,HLZ,GHLvac} naturally raise the following question: when $\alpha<1$ and the far-field density also tends to zero, can one obtain global strong solutions with arbitrarily large initial data for the compressible Navier–Stokes–Korteweg system? In this case, two additional difficulties arise. First, the diffusion coefficient in the velocity equation satisfies
\[
 \frac{\mu(\rho)}{\rho}
 =\nu\rho^{\alpha-1}\longrightarrow+\infty
 \qquad\text{as } |x|\to\infty.
\]
Thus, even if two-sided bounds comparing $\rho$ with $\rho_0$ are established, the diffusion coefficient remains unbounded. Second, the density gradient entering the effective velocity is
\[
 \frac{\nabla\rho^\alpha}{\rho}
 =\alpha\rho^{\alpha-1}\nabla\log\rho
 =\frac{\alpha}{\alpha-1}\nabla\rho^{\alpha-1}.
\]
Therefore, the uniform bound on $\nabla\log\rho$ obtained in the quantum case is insufficient to control the effective velocity correction when $\alpha<1$. Consequently, the analysis must take into account both the growth of the diffusion coefficient and the spatial decay of the density gradient.

Theorem~\ref{main:theorem} treats this case for initial densities with algebraic tails. We prescribe a profile $\Omega$ and measure the initial perturbation of the diffusion factor by $\rho_0^{\alpha-1}-\Omega^{\alpha-1}\in H^3(\R^N)$. The two-sided estimate for $\rho/\rho_0$ then determines the spatial scale needed to estimate the velocity. For sufficiently short time intervals of length $h^2$, we use balls centered at $x$ with radius $h\Omega(x)^{(\alpha-1)/2}$. The rescaled equations are uniformly parabolic on these balls. A weighted velocity moment controls the rescaled drift, while local energy estimates yield bounds on $u$ and $\nabla\rho^{\alpha-1}$ in the original variables. In particular, as shown in Corollary~\ref{vel:tailratio}, the main density profile persists uniformly on finite time intervals.

\subsection{Parameters and data}
Throughout the paper
\begin{equation}\label{main:constants}
 \eta=1-\alpha,\qquad\beta=\sqrt{1-\varepsilon^2/\nu^2},
 \qquad c=\nu(1-\beta),\quad d=\nu(1+\beta).
\end{equation}
Thus $c+d=2\nu$ and $cd=\varepsilon^2$. Define
\begin{equation}\label{main:variables}
 a=\rho^{-\eta},\qquad f=\sqrt a,\qquad
 w=\frac{\nabla\rho^\alpha}{\rho}=-\frac{\alpha}{\eta}\nabla a,
 \qquad v=u+cw .
\end{equation}
We take the smaller root of $c(2\nu-c)=\eps^2$ in $v=u+cw$.
Thus $0<c\le\nu\le d$, and $c=d=\nu$ when $\eps=\nu$.

Let $\alpha_\dagger$ be the unique root in $(2/3,1)$ of
\begin{equation}\label{main:cubic}
 25\alpha^3-31\alpha^2+11\alpha-1=0 .
\end{equation}
We assume $\nu>0$, $0<\varepsilon\le\nu$ and
\begin{align}
 &\tfrac12<\alpha<1 \quad(N=2),\qquad
       \alpha_\dagger<\alpha<1 \quad(N=3),\label{main:params}\\
 &1\le\gamma<\infty \quad(N=2),\qquad
       1\le\gamma\le6\alpha-3 \quad(N=3).\label{main:gamma}
\end{align}
Let $\kappa_N=1-N\eta$ and $p_N=2/\eta-N$. Define
\begin{equation}\label{main:beta-star}
 \beta_{*,2}(\alpha)=\sqrt{2(1-\alpha)},\qquad
 \beta_{*,3}(\alpha)=
 \sqrt{\frac{2(1-\alpha)(25\alpha^3-31\alpha^2+11\alpha-1)}
                  {(3\alpha-2)(3\alpha-1)^2}} .
\end{equation}
We assume $0\le\beta<\beta_{*,N}(\alpha)$, or equivalently,
\begin{equation}\label{main:ratio}
 \boxed{\quad 1\le\frac{\nu}{\varepsilon}<
 \begin{cases}
 (2\alpha-1)^{-1/2}, & N=2,\\[3pt]
 \displaystyle\frac{3\alpha-1}{5\alpha-3}
      \sqrt{\frac{3\alpha-2}{\alpha(2\alpha-1)}}, & N=3 .
 \end{cases}\quad}
\end{equation}
To choose the power in the moment estimate, put
\[
 K_N=\alpha(1+\eta/\kappa_N)=1+(N-1)\eta^2/\kappa_N,\qquad
 p_{\max}=\frac{2}{1-\sqrt{(1-\beta^2)/K_N}} .
\]
Condition \eqref{main:ratio} gives $p_N<p_{\max}$. Fix, for example,
\begin{equation}\label{main:p-choice}
 p=(p_N+p_{\max})/2,\qquad
 p>p_N,\qquad \left(\frac{p-2}{p}\right)^2 K_N<1-\beta^2 .
\end{equation}
Proposition~\ref{neg:sharp-value} proves that the last inequality is
necessary and sufficient for strict pointwise dissipation of the joint
$p$th moment for some $\lambda_0>0$ in \eqref{mom:flux}.

Write $\langle x\rangle=(1+|x|^2)^{1/2}$. Fix a positive smooth function $\Omega$ satisfying
\begin{equation}\label{main:profile}
\begin{gathered}
 N<k<1/\eta,\qquad C_\Omega^{-1}\langle x\rangle^{-k}
       \le\Omega(x)\le C_\Omega\langle x\rangle^{-k},\\
 |\nabla^j\log\Omega(x)|\le C_j\langle x\rangle^{-j}\quad (j\ge1),\\
 F=\Omega^{-\eta/2},\qquad \vartheta=k\eta/2 .
\end{gathered}
\end{equation}
There is room to choose $k$ since $\eta<1/N$. 

The condition $k>N$ makes the mass finite. Another inequality gives $2\vartheta<1$, which implies $F^2|\nabla\log\Omega|\to0$. Indeed, $F^2\lesssim\langle x\rangle^{2\vartheta}$ and $|\nabla\log\Omega|\lesssim\langle x\rangle^{-1}$. No radial symmetry is required. For example, $\Omega=(1+x^{\mathsf T}Cx)^{-k/2}$ satisfies \eqref{main:profile} for any positive definite symmetric matrix $C$. The term "profile" will refer to this time-independent function.

All $H^j$ spaces in the statement use Lebesgue measure on $\R^N$.
The following two fields depend only on the given profile:
\begin{equation}\label{aff:background}
\begin{aligned}
 a_\Omega&=\Omega^{\alpha-1}=F^2,\qquad
 w_\Omega=\Omega^{-1}\nabla\Omega^\alpha
                =-\frac{\alpha}{\eta}\nabla a_\Omega,\\
 G_\Omega&=-\gamma\Omega^{\gamma-1}\nabla\log\Omega
       +\eps^2\nabla\!\left(\alpha a_\Omega\Div w_\Omega+
                                     \tfrac12|w_\Omega|^2\right).
\end{aligned}
\end{equation}
$G_\Omega$ is the physical acceleration in the initial state $(\rho,u)=(\Omega,0)$. Indeed, the viscous stress and convection terms vanish in this state. The pressure force and capillary force give the two terms shown above. Since $\rho_t=0$, there is also $w_t=0$ there. Therefore, the reference fields for $u,v,w$ are respectively
$tG_\Omega$, $cw_\Omega+tG_\Omega$, and $w_\Omega$.

\subsection{Main result}
\begin{theorem}\label{main:theorem}
Consider the Cauchy problem \eqref{main:NSK}, \eqref{en:far} in dimension $N=2,3$. Let $\nu>0$ and $0<\varepsilon\le\nu$, with the constants as in \eqref{main:constants}. Assume
\eqref{main:params}, \eqref{main:gamma}, and the viscosity ratio \eqref{main:ratio} hold.
Let $\Omega$ satisfy \eqref{main:profile}. Assume the initial data satisfy
\begin{equation}\label{main:data}
 \rho_0>0,\qquad
 \xi_0:=\rho_0^{\alpha-1}-\Omega^{\alpha-1}\in H^3(\R^N),
 \qquad u_0\in H^2(\R^N;\R^N).
\end{equation}

Here $F^2+\xi_0$ is taken in its continuous representative, which is
strictly positive at every $x\in\mathbb R^N$, and
$\rho_0=(F^2+\xi_0)^{-1/\eta}$.
Then there exists a global positive strong solution $(\rho,u)$,
smooth at every positive time. For every finite $T>0$ there is a
constant $C_T$ such that on $[0,T]\times\R^N$,
\begin{equation}\label{main:pointwise}
 C_T^{-1}\rho_0\le\rho\le C_T\rho_0,\qquad
 |u|+|v|+|\nabla\rho^{\alpha-1}|\le C_T .
\end{equation}
The density and velocity satisfy
\begin{equation}\label{main:regularity}
\begin{aligned}
 \rho&\in C([0,T];H^3)\cap L^2(0,T;H^4),\\
 \rho_t&\in C([0,T];H^1)\cap L^2(0,T;H^2),\\
 u-tG_\Omega,\quad v-cw_\Omega-tG_\Omega,\quad w-w_\Omega
       &\in C([0,T];H^2)\cap L^2(0,T;H^3).
\end{aligned}
\end{equation}
Let $w_0=\rho_0^{-1}\nabla\rho_0^\alpha$ and $v_0=u_0+cw_0$. Then
\begin{equation}\label{aff:increments}
 v-v_0-tG_\Omega,\quad w-w_0\in C([0,T];H^2),\qquad
 \nabla u\in C([0,T];H^1)\cap L^2(0,T;H^2).
\end{equation}
If $\nabla w_\Omega\in L^2$, then $\nabla v,\nabla w$ belong to the same spaces as $\nabla u$. If $G_\Omega\in L^2$, then
$u\in C([0,T];H^2)\cap L^2(0,T;H^3)$ and
$v-v_0\in C([0,T];H^2)$. Neither of these two conditions requires $v_0$ or
$w_0$ to be square integrable.

The time derivatives of the perturbations satisfy the unweighted estimate
\begin{equation}\label{aff:time}
 \sqrt t\,(u_t-G_\Omega,\ v_t-G_\Omega,\ w_t)\in L^2(0,T;H^1).
\end{equation}
The solution also satisfies the diffusive-scale bound
\begin{equation}\label{main:layer}
 \sup_{0<t\le T}\sqrt t\,
   \big(\|F\nabla v(t)\|_\infty+\|F\nabla w(t)\|_\infty\big)\le C_T .
\end{equation}
Among positive strong solutions that are smooth for positive times, have the prescribed trace, and satisfy the bounds \eqref{main:pointwise} and \eqref{main:layer}, this solution is unique. For $U=u,v,w$, on every finite ball we have
$U_t\in C([0,T];L^2(B_R))\cap L^2(0,T;H^1(B_R))$. On $[t_a,T]$ ($t_a>0$), the estimate \eqref{sc:physical-orders} holds for every finite spatial order.
Moreover $u,v,w\in C([0,T];C_0(\R^N))$.
The functions $\rho,u,v,w$ tend to zero at spatial infinity uniformly
for $0\le t\le T$.
\end{theorem}

The proof also uses the kinetic norms
\begin{equation}\label{main:weighted-space}
 \|q\|_{\mathcal H^j}^2=\sum_{i=0}^j
       \int_{\R^N}\Omega F^{2i}|\nabla^i q|^2\,dx .
\end{equation}
They measure derivatives on the diffusion scale $F$ in the finite
mass measure $\Omega\,dx$.

Sections~\ref{sc:section} and~\ref{bare:energy-trace} also give, for
$U=u,v,w$,
\begin{equation}\label{aff:kinetic}
 U\in C([0,T];\mathcal H^2)\cap L^2(0,T;\mathcal H^3),\qquad
 U_t\in C([0,T];\mathcal H^0)\cap L^2(0,T;\mathcal H^1).
\end{equation}

\begin{remark}[The unweighted solution spaces]\label{aff:scope}
Gu, Huang and Lei \cite[Theorems~1.1 and~1.2]{GHLvac} use
$v-v_0$ in the quantum case $\alpha=1$ with square-integrable initial
pressure force when $\gamma>1$. For \(\gamma=1\), their increments are
\(v-v_0+t\nabla\log\rho_0\). In \eqref{aff:background}, the pressure also contributes a far-field acceleration; moreover, when \(\alpha<1\), the capillary acceleration of the reference density itself may have a non-integrable tail. Section~\ref{aff:energy} proves an unweighted estimate for their sum. It follows that, at any fixed \(t>0\),
\[
 v(t)-v_0\in L^2 \ \Longleftrightarrow\ G_\Omega\in L^2,\qquad
 \nabla v(t)\in L^2 \ \Longleftrightarrow\ \nabla w_\Omega\in L^2 .
\]
For example, let \(\ell=k(1-\alpha)\). In the two-dimensional case, \(\gamma>1\) is sufficient for both conditions to hold simultaneously. In the three-dimensional case, \(\ell<1/2\) and \(k(\gamma-1)>1/2\) are sufficient for both conditions to hold simultaneously. The theorem with explicit reference applies to the entire range of \eqref{main:profile}, including the isothermal endpoint.
\end{remark}

\begin{remark}
The density condition prescribes the tail of the diffusion coefficient \(a_0=\rho_0^{\alpha-1}\). Indeed,
\[
 B_0=(\rho_0/\Omega)^\alpha=(1+F^{-2}\xi_0)^{-\alpha/\eta},
 \qquad
 w_0=-\frac\alpha\eta\nabla F^2-\frac\alpha\eta\nabla\xi_0 .
\]
Since \(\xi_0\in H^3\subset C_0\), \(1+F^{-2}\xi_0\) tends to one, and its positivity gives a positive lower bound. Therefore \(\rho_0\asymp\Omega\), \(\rho_0\in L^1\cap H^3\), and \(w_0\in C_0\). For the \(H^3\) assertion, the derivatives of \(F^{-2}\) up to third order are bounded, composition with \((1+s)^{-1/\eta}-1\) preserves \(H^3\) in this range, and \(\Omega\) belongs to \(H^3\cap W^{3,\infty}\). All initial derivatives of \(u_0\) in \eqref{main:data} are measured with respect to ordinary Lebesgue measure. Even if \(\xi_0=0\), the field \(w_0\) may have infinite unweighted kinetic energy norm; see Appendix~\ref{en:app-weight}.
\end{remark}
\begin{remark}[An example of algebraic decay at infinity]
\label{main:decay-example}
Take $N=3$ and $\alpha=4/5$. Consider
\[
 \Omega(x)=\langle x\rangle^{-4},\qquad
 \rho_0(x)=\langle x\rangle^{-4}(1+\langle x\rangle^{-3})^{-5}.
\]
This gives an example of a positive initial density with algebraic decay:
$\rho_0(x)\sim |x|^{-4}$ (as $|x|\to\infty$). The exponent $k=4$
satisfies the profile condition $3<k<1/(1-\alpha)=5$.

To verify \eqref{main:data}, note that $\alpha-1=-1/5$. Hence, at every finite $x$,
\[
 \rho_0(x)^{-1/5}
   =\langle x\rangle^{4/5}(1+\langle x\rangle^{-3})
   =\langle x\rangle^{4/5}+\langle x\rangle^{-11/5},
 \qquad
 \Omega(x)^{-1/5}=\langle x\rangle^{4/5}.
\]
The common growing term $\langle x\rangle^{4/5}$ cancels pointwise, leaving
$\xi_0(x)=\langle x\rangle^{-11/5}$. Since $11/5>3/2$ and
$|\nabla^j\langle x\rangle^{-11/5}|\le C_j\langle x\rangle^{-11/5-j}$
for $0\le j\le3$, we have $\xi_0\in H^3(\mathbb R^3)$.

More generally, any decay exponent $N<k<1/(1-\alpha)$ allowed by the theorem can be realized in this way. Let $\eta=1-\alpha$, choose
$m>N/2$ and $A\ge0$, and take
\[
 \Omega(x)=\langle x\rangle^{-k},\qquad
 \rho_0(x)=\langle x\rangle^{-k}
   \bigl(1+A\langle x\rangle^{-(m+k\eta)}\bigr)^{-1/\eta}.
\]
Then $\rho_0(x)\sim |x|^{-k}$, and
$\rho_0^{\alpha-1}-\Omega^{\alpha-1}
=A\langle x\rangle^{-m}\in H^3(\mathbb R^N)$.
For every finite $T>0$, the estimate \eqref{main:pointwise} gives
\[
 c_T\langle x\rangle^{-k}
 \le \rho(t,x)\le C_T\langle x\rangle^{-k},
 \qquad 0\le t\le T,\quad x\in\mathbb R^N.
\]
\end{remark}
\begin{remark}[Spherically symmetric solutions]
In a three-dimensional ball, Fan, Huang, and Lei~\cite{FHL2026Ball} proved the global existence and uniqueness of strong solutions for arbitrarily large spherically symmetric initial data (with strictly positive density), under the boundary conditions $u=0$ and $\partial_n\rho=0$. Their result covers $2/3<\alpha<1$, $1\le\gamma\le6\alpha-3$, and $0<\varepsilon\le\nu$. For the Cauchy problem in $\mathbb R^3$, Fan, Huang, and Lei~\cite{FHL2026} obtained global spherically symmetric strong solutions for $2/3<\alpha<1$, allowing the far-field density to be either zero or strictly positive. In both problems, $\alpha$ can be taken arbitrarily close to $2/3$ from above, but neither result includes the endpoint $\alpha=2/3$.
\end{remark}
By comparison, density data of the form
$\rho_0=\Omega(1+\varphi_0)$, satisfying $\inf(1+\varphi_0)>0$, $\langle x\rangle^{s_\rho}\varphi_0\in H^5$, and $s_\rho>4\vartheta$, satisfy \eqref{main:data} on the density side. Indeed,
\[
 \xi_0=F^2\langle x\rangle^{-s_\rho}
   (\langle x\rangle^{s_\rho}\varphi_0)
   \int_0^1(-\eta)(1+r\varphi_0)^{-\eta-1}\,dr .
\]
Since $2\vartheta<s_\rho$, the first factor and its derivatives up to third order are bounded. By smooth composition, the integral is a constant plus an $H^3$ function, and $H^3$ is an algebra. This proves the assertion.

For example, take $\Omega=\langle x\rangle^{-k}$ and let
$\xi_0=A\langle x\rangle^{-m}$, where $A\ge0$ and $m>N/2$. Each of its first three derivatives is bounded by $C_{A,j}\langle x\rangle^{-m-j}$. Therefore $\rho_0=(\langle x\rangle^{k\eta}+\xi_0)^{-1/\eta}$ satisfies the density condition. For this same density, any $u_0\in H^2$ is admissible. Both $A$ and the $H^2$ norm of the velocity can be arbitrarily large.
\paragraph{Role of the upper pressure endpoint.}
The term $\rho^{-1}\nabla P=(\gamma/\alpha)\rho^{\gamma-\alpha}w$ is linear in one component of the augmented unknown. Its contribution to the $p$-th moment involves $\|\rho\|_\infty^{\gamma-\alpha}$. In three dimensions, the time integral of $\|\rho\|_\infty^{5\alpha-3}$ can be obtained before the pointwise upper bound on $\rho$. The inequality $\gamma-\alpha\le5\alpha-3$ explains the closed endpoint in \eqref{main:gamma}. For isothermal pressure, the energy contains $\rho\log\rho$. A small positive spatial moment is sufficient to bound its negative part for the profile in \eqref{main:profile}.

\paragraph{From weighted moments to physical velocity.}
At low density, the moment $\int\rho|v|^p$ allows $v$ to take large values. On a ball of radius comparable to $f_*=\rho(t_*,x_*)^{-\eta/2}$, the change of variables $x=x_*+\delta f_*z$, $t=t_*+\delta^2s$ places the principal coefficients between fixed positive upper and lower bounds. The first estimate on such a ball controls $v/f_*$, which is consistent with the scaling required by the nonlinear equations. Since $f_*\to\infty$ in the far field, a further argument is needed to bound the velocity in physical units. We keep the same spatial and temporal scales but keep the amplitude of $v$ unchanged. An unweighted local energy estimate provides the missing integral bound for a second application of interior regularity. Its constant involves only the previously estimated ratios $u/f$ and $w/f$. Once $v$, $w$, and their first scaled derivatives are bounded, differentiating the system gives higher-order estimates.

We construct the local solution by the iteration in \eqref{lc:picard}. For its maximal time $T_*$, the estimates below hold uniformly for $0<S<\min(T,T_*)$. Then the estimate \eqref{aff:global} gives $T_*=\infty$. Constants may change from line to line. Integrals without a specified domain in the global estimates are taken over $\R^N$. When $M$ is a matrix, $|M|$ denotes the Frobenius norm, and $M:L=\sum_{ij}M_{ij}L_{ij}$.

\section{Effective equations and a finite-power dissipation inequality}
\label{main:effective-section}
\subsection{The effective velocity}
Let $\rho>0$ be smooth and take $v=u+\nu(1-\beta)w$ as in
\eqref{main:variables}. Write $D_t=\partial_t+u\cdot\nabla$.
The continuity equation gives $D_t\rho=-\rho\Div u$ and hence
\[
 D_t a=\eta a\Div u,\qquad
 D_t\partial_i a=\partial_i D_ta-\sum_j(\partial_i u_j)\partial_j a .
\]
Multiplying by $-\alpha/\eta$ gives
\begin{equation}\label{mom:w-material}
 D_tw=-\alpha a\nabla\Div u+\eta w\,\Div u-(\nabla u)^{\mathsf T}w .
\end{equation}
Define $\mathsf T(A):=A^{\mathsf T}-\eta(\tr A)I$. Since $\Div((\nabla u)^{\mathsf T})=\nabla\Div u$ and $1-\eta=\alpha$,
the product rule gives
\[
 \Div\bigl(\rho^\alpha\mathsf T(\nabla u)\bigr)
 =(\nabla u)^{\mathsf T}\nabla\rho^\alpha
  -\eta(\Div u)\nabla\rho^\alpha
  +\alpha\rho^\alpha\nabla\Div u .
\]
Using $\nabla\rho^\alpha=\rho w$ and $\rho^\alpha=\rho a$,
we can therefore write \eqref{mom:w-material} in conservative form as
\begin{equation}\label{mom:w-conservative}
 \rho D_t w=-\Div\bigl(\rho^\alpha\mathsf T(\nabla u)\bigr).
\end{equation}

The capillary term admits a similar expression. Here $\nabla w$ is symmetric because $w$ is a gradient. Using $\Delta w=\nabla\Div w$, one finds
\begin{align*}
 \rho^{-1}\Div(\rho^\alpha\mathsf T(\nabla w))
 &=\alpha a\nabla\Div w+(\nabla w)^{\mathsf T} w-\eta w\,\Div w\\
 &=\nabla\{\alpha a\Div w+|w|^2/2\}.
\end{align*}
For the second equality, $\alpha\nabla a=-\eta w$. Substituting $w=\alpha\rho^{\alpha-2}\nabla\rho$ directly into the scalar potential on the right-hand side yields
\begin{align*}
 \alpha a\Div w
  &=\alpha^2\rho^{2\alpha-3}\Delta\rho
    +\alpha^2(\alpha-2)\rho^{2\alpha-4}|\nabla\rho|^2,\\
 |w|^2/2&=(\alpha^2/2)\rho^{2\alpha-4}|\nabla\rho|^2 .
\end{align*}
Their sum is $\varepsilon^{-2}(\kappa\Delta\rho+\kappa'|\nabla\rho|^2/2)$. This proves
\begin{equation}\label{mom:capillarity}
 \rho\nabla(\kappa\Delta\rho+\kappa'|\nabla\rho|^2/2)
   =\varepsilon^2\Div(\rho^\alpha\mathsf T(\nabla w)).
\end{equation}

Following Gu, Huang, Meng, and Zhou~\cite[Lemma~8.2]{GHMZ}, add $c$ times \eqref{mom:w-conservative} to the momentum equation. Let
$d=2\nu-c$; the resulting viscous stress tensor is
\begin{equation}\label{en:S}
 \mathsf S(A)=\nu A+(\nu-c)A^{\mathsf T}-d\eta(\tr A)I .
\end{equation}
For symmetric $B$, $\mathsf S(B)=d\mathsf T(B)$. Since $\nabla w$ is symmetric and $v=u+cw$, after dividing by
$\rho^\alpha$, the sum of the two fluxes in \eqref{main:NSK} and \eqref{mom:w-conservative} is
\[
 \mathsf S(\nabla u)+\eps^2\mathsf T(\nabla w)
 =\mathsf S(\nabla v)+(\eps^2-cd)\mathsf T(\nabla w).
\]
Any choice satisfying $c(2\nu-c)=\eps^2$ eliminates the last term.
We take $c=\nu(1-\beta)$, so that $d=\nu(1+\beta)$ and
$\nu-c=\nu\beta$. When $\eps=\nu$, the two roots coincide, and
$\mathsf S(A)=\nu(A-\eta(\tr A)I)$. Using
$\rho u=\rho v-c\nabla\rho^\alpha$, we obtain
\begin{align}
 \rho D_t v-\Div\bigl(\rho^\alpha\mathsf S(\nabla v)\bigr)
   &=-\nabla\rho^\gamma, \label{mom:v-conservative}\\
 \rho_t-c\Delta\rho^\alpha+\Div(\rho v)
   &=0. \label{main:density}
\end{align}

Let $b_{\rm L}=\alpha d-\nu$. Taking the divergence of
\eqref{en:S} row by row gives
\[
 \Div\mathsf S(\nabla v)=\nu\Delta v+b_{\rm L}\nabla\Div v,
 \qquad \nu+b_{\rm L}=\alpha d>0.
\]
For $\rho>0$, the product rule is
\[
 \rho^{-1}\Div\big(\rho^\alpha\mathsf S(\nabla v)\big)
 =a\Div\mathsf S(\nabla v)+\mathsf S(\nabla v)w .
\]
Substituting $u=v-cw$ into \eqref{mom:v-conservative} gives
\begin{equation}\label{main:effective}
\begin{aligned}
 &v_t-a(\nu\Delta v+b_{\rm L}\nabla\Div v)
       +[v-(c+\nu)w]\cdot\nabla v\\
 &\qquad=\nu\beta(\nabla v)^{\mathsf T}w
       -\eta d\,w\Div v-(\gamma/\alpha)\rho^{\gamma-\alpha}w .
\end{aligned}
\end{equation}
This equation holds where $\rho>0$.

\subsection{Renormalized equations}
Fix $\lambda_0>0$ and let $h=\lambda_0 w$ and $Z=(v,h)$.
Taking the spatial gradient gives $L=DZ=(A,B)$, where
$A=\nabla v$ and $B=\nabla h$. Substituting $u=v-cw$ into \eqref{mom:w-conservative} gives
\begin{equation}\label{mom:augmented}
 \rho D_t Z-\Div(\rho^\alpha\mathcal F(DZ))=(-\nabla\rho^\gamma,0).
\end{equation}
The two components of the tensor $\mathcal F$ are
\begin{equation}\label{mom:flux}
\begin{aligned}
 \mathcal F_1(A,B)&=\mathsf S(A),\\
 \mathcal F_2(A,B)&=c(B-\eta\tr(B)I)
                     -\lambda_0(A^{\mathsf T}-\eta\tr(A)I).
\end{aligned}
\end{equation}
In deriving the first term of $\mathcal F_2$, we used $B=B^{\mathsf T}$. For estimation, we extend \eqref{mom:flux} to arbitrary pairs of matrices by the displayed formula. This specifies the elliptic operator on unconstrained vector fields when we later use local truncation or differentiate the system.
\subsection{An \texorpdfstring{$L^p$}{Lp} dissipation estimate}
\label{mom:sharp-section}

Let $N=2,3$, $0<\eta=1-\alpha<1/N$, and write
\[
 \kappa_N=1-N\eta,\qquad
 c=\nu(1-\beta),\qquad d=\nu(1+\beta),\qquad
 c+d=2\nu,\qquad cd=\nu^2(1-\beta^2).
\]
Write $\mathcal F_\lambda$ for the flux in \eqref{mom:flux} with
coupling coefficient $\lambda$. For $L=(A,B)$ put
\[
 Q(L)=\mathcal F_0(L):L
     =\mathsf S(A):A+c\bigl(|B|^2-\eta(\tr B)^2\bigr).
\]
With $A_{\rm s}=(A+A^{\mathsf T})/2$ and
$A_{\rm a}=(A-A^{\mathsf T})/2$, we have
\[
 \mathsf S(A):A
 =c|A_{\rm a}|^2+d\bigl(|A_{\rm s}|^2-\eta(\tr A_{\rm s})^2\bigr).
\]
Since $(\tr H)^2\le N|H|^2$ and $0<c\le d$, it follows that
\begin{align}
 c\kappa_N|L|^2\le Q(L)&\le d|L|^2,
 \label{mom:spectral}\\
 \mathsf S(A):A&\ge m_v|A|^2,\qquad
 m_v=\min\{c,d\kappa_N\}.
 \label{neg:velocity-min}
\end{align}

For the $p$th moment, set
\[
 \Phi_p(Z)=|Z|^{p-2}Z,\qquad Y=|Z|^{p/2-1}Z,\qquad
 r_p=\frac{p-2}{p},\qquad p>2 .
\]
At $Z\ne0$, write $s=|Z|$, $E=Z/s$ and $g=|Y|=s^{p/2}$.
The chain rule gives
\[
 \begin{aligned}
 DY&=s^{p/2-1}
       \left(DZ+\frac{p-2}{2}E\otimes\nabla s\right),&
 \nabla g&=\frac p2 s^{p/2-1}\nabla s,\\
 s^{p/2-1}DZ&=DY-r_pE\otimes\nabla g,&
 s^{1-p/2}D\Phi_p(Z)&=DY+r_pE\otimes\nabla g .
 \end{aligned}
\]
Since $\mathcal F_0(H):J=\mathcal F_0(J):H$, the mixed terms cancel:
\begin{equation}\label{neg:power-difference}
 \mathcal F_0(DZ):D\Phi_p(Z)
 =Q(DY)-r_p^2Q(E\otimes\nabla |Y|).
\end{equation}
It remains to estimate the derivative of $|Y|$ by the derivatives of $Y$.

\begin{lemma}\label{neg:rank-test}
Let $Y=(Y_1,Y_2)$ be a smooth $\R^{2N}$-valued field, and for $Y\ne0$ let
$E=Y/|Y|$. Then
\[
 Q(E\otimes\nabla |Y|)
 \le \frac{K_N}{1-\beta^2}\,Q(DY),\qquad
 K_N=1+\frac{(N-1)\eta^2}{\kappa_N}.
\]
The constant is sharp.
\end{lemma}

\begin{proof}
Write $g=|Y|$, $E=(e,f)=(Y_1/g,Y_2/g)$, and $K=DY=(A,B)$.
If $\nabla g=0$, the estimate holds immediately. Otherwise choose orthonormal coordinates whose first direction is
$n=\nabla g/|\nabla g|$. Differentiating $g^2=|Y_1|^2+|Y_2|^2$ along $n$ yields
\[
 |\nabla g|=\partial_n g
 =e\cdot\partial_nY_1+f\cdot\partial_nY_2
 =e\cdot An+f\cdot Bn .
\]
Here $An=\sum_j n_j\partial_jY_1$ and $Bn=\sum_j n_j\partial_jY_2$.
In the chosen coordinates, these are the first columns of $A$ and $B$:
\[
 \begin{aligned}
 An=(a,a'),&\qquad a=A_{11},\quad a'=(A_{21},\ldots,A_{N1}),\\
 Bn=(b,b'),&\qquad b=B_{11},\quad b'=(B_{21},\ldots,B_{N1}).
 \end{aligned}
\]

\emph{Estimate for the first column.}
Let
\[
 \theta=1-(N-1)\eta,\qquad z=\frac{\theta}{\kappa_N}
 =1+\frac{\eta}{\kappa_N}.
\]
Since $\theta+(N-1)\eta=1$, the weighted Cauchy--Schwarz inequality gives
\[
 \left(\sum_{i=1}^N h_i\right)^2
 \le \frac{h_1^2}{\theta}+\sum_{i=2}^N\frac{h_i^2}{\eta}.
\]
Therefore,
\[
 \sum_{i=1}^N h_i^2-\eta\left(\sum_{i=1}^N h_i\right)^2
 \ge \left(1-\frac{\eta}{\theta}\right)h_1^2
 =\frac{h_1^2}{z}.
\]
Equality holds when $h_i=(\eta/\theta)h_1$ for $i\ge2$.

For the $A$ block, grouping $A_{ij}$ with $A_{ji}$ and using
$cd=\nu^2(1-\beta^2)$, completing the square yields
\[
 \begin{aligned}
 \mathsf S(A):A
 &=d\left(\sum_i A_{ii}^2-\eta(\tr A)^2\right)
   +\sum_{i>j}\left\{\nu(A_{ij}^2+A_{ji}^2)
                             +2\nu\beta A_{ij}A_{ji}\right\}\\
 &=d\left(\sum_i A_{ii}^2-\eta(\tr A)^2\right)
   +\sum_{i>j}\left\{\frac{cd}{\nu}A_{ij}^2
                             +\nu(A_{ji}+\beta A_{ij})^2\right\}\\
 &\ge\frac d z A_{11}^2+\frac{cd}{\nu}\sum_{i=2}^N A_{i1}^2 .
 \end{aligned}
\]
The last line uses the diagonal estimate and retains the square term for $j=1$. For the $B$ block, the same diagonal estimate gives
\[
 \begin{aligned}
 c\bigl(|B|^2-\eta(\tr B)^2\bigr)
 &=c\left(\sum_i B_{ii}^2-\eta(\tr B)^2\right)
     +c\sum_{i\ne j}B_{ij}^2\\
 &\ge\frac c z B_{11}^2+c\sum_{i=2}^N B_{i1}^2 .
 \end{aligned}
\]
Adding the two inequalities yields
\[
 Q(K)\ge
 \frac d z a^2+\frac{cd}{\nu}|a'|^2+\frac c z b^2+c|b'|^2 .
\]

\emph{Estimate for the modulus.}
Write $e=(e_1,e')$, $f=(f_1,f')$, and let $M=E\otimes n$. Applying the Cauchy--Schwarz inequality with the four weights just obtained yields
\begin{equation}\label{neg:scalar-cauchy}
 \begin{aligned}
 |K:M|^2=|\nabla g|^2
 &=|e_1a+e'\cdot a'+f_1b+f'\cdot b'|^2\\
 &\le
 \left(\frac d z a^2+\frac{cd}{\nu}|a'|^2
                  +\frac c z b^2+c|b'|^2\right)V
 \le Q(K)V ,
 \end{aligned}
\end{equation}
where \(V=\dfrac{z}{d}e_1^2+\dfrac{\nu}{cd}|e'|^2+\dfrac{z}{c}f_1^2+\dfrac{1}{c}|f'|^2\). 
Since $Q$ is invariant under orthonormal coordinate transformations, without loss of generality we may choose the first coordinate axis along $n$, so that $n=(1,0,\ldots,0)$. In the chosen coordinates $n=(1,0,\ldots,0)$, the two blocks of $M=E\otimes n$ are $A=e\otimes n$ and $B=f\otimes n$. Since only
their first columns are nonzero,
\[
 |A|^2=e_1^2+|e'|^2,\qquad A^{\mathsf T}:A=e_1^2,\qquad
 \tr A=e_1,\qquad |B|^2=f_1^2+|f'|^2,\qquad \tr B=f_1 .
\]
Substituting into the two terms of $Q(M)$ and using $2\nu-c=d$, we get
\[
 \begin{aligned}
 \mathsf S(A):A
 &=\nu(e_1^2+|e'|^2)+(\nu-c)e_1^2-d\eta e_1^2
   =\alpha d\,e_1^2+\nu|e'|^2,\\
 c\bigl(|B|^2-\eta(\tr B)^2\bigr)
 &=c(f_1^2+|f'|^2)-c\eta f_1^2
   =\alpha c\,f_1^2+c|f'|^2 .
 \end{aligned}
\]
Adding these two expressions gives
\begin{equation}\label{neg:axial-table}
 U:=Q(M)=\alpha d\,e_1^2+\nu|e'|^2+\alpha c\,f_1^2+c|f'|^2 .
\end{equation}
Finally, $\nabla g=|\nabla g|n$, so $E\otimes\nabla g=|\nabla g|M$.
By the quadratic homogeneity of $Q$ and \eqref{neg:scalar-cauchy},
\[
 Q(E\otimes\nabla g)=|\nabla g|^2Q(M)
 =U|\nabla g|^2\le UV\,Q(K).
\]
To estimate $UV$, use $\theta\le\alpha$ and $\alpha<1<z$:
\[
 \frac1\alpha-1=\frac{\eta}{\alpha}
 \le\frac{\eta}{\theta}=1-\frac1z,\qquad
 \frac c\alpha+\frac d z
 =\nu\left(\frac1\alpha+\frac1z\right)
  -\nu\beta\left(\frac1\alpha-\frac1z\right)\le2\nu .
\]
The minus sign in the second formula comes from $c=\nu(1-\beta)$.
Substituting \eqref{neg:axial-table}, we obtain
\[
 \begin{aligned}
 \frac U\alpha+\frac{cd}{z}V
 &=2\nu(e_1^2+f_1^2)
   +\nu\left(\frac1\alpha+\frac1z\right)|e'|^2
   +\left(\frac c\alpha+\frac d z\right)|f'|^2\\
 &\le2\nu\bigl(|e|^2+|f|^2\bigr)=2\nu .
 \end{aligned}
\]
Therefore
\[
 UV\le\frac{\alpha z}{4cd}
       \left(\frac U\alpha+\frac{cd}{z}V\right)^2
 \le\frac{\alpha z\,\nu^2}{cd}
 =\frac{K_N}{1-\beta^2},
 \qquad
 \alpha z=1+\frac{(N-1)\eta^2}{\kappa_N}.
\]

\emph{Equality.}
Take $E=(n,n)/\sqrt2$ and
\[
 G=\operatorname{diag}\left(1,\frac{\eta}{\theta},\ldots,
                                  \frac{\eta}{\theta}\right),
 \qquad K=(A,B)=\left(\frac Gd,\frac Gc\right).
\]
These values are realized at $x=0$ by $Y(x)=E+Kx$. The diagonal
estimate is an equality, and all off-diagonal entries vanish. Thus
\[
 Q(K)=\frac1z\left(\frac1d+\frac1c\right),\qquad
 \nabla g=\frac1{\sqrt2}\left(\frac1d+\frac1c\right)n,\qquad
 Q(E\otimes n)=\alpha\nu .
\]
It follows that
\[
 \frac{Q(E\otimes\nabla g)}{Q(K)}
 =\frac{\alpha\nu z}{2}\left(\frac1d+\frac1c\right)
 =\frac{K_N}{1-\beta^2}.
\]
Since $\nabla g=K^{\mathsf T}E$, this also proves
\begin{equation}\label{neg:sharp}
 \max_{|E|=1,\;K\ne0}\frac{Q(P_EK)}{Q(K)}
 =\frac{K_N}{1-\beta^2},
 \qquad P_EK:=E\otimes(K^{\mathsf T}E).
\end{equation}
\end{proof}

\begin{proposition}\label{neg:sharp-value}
Let $p>2$. There exist $\lambda_0>0$ and $\delta_p>0$ such that
\[
 \mathcal F_{\lambda_0}(L):\bigl(L+(p-2)P_E L\bigr)
 \ge\delta_p|L|^2
 \qquad\bigl(|E|=1,\ L\in\R^{2N\times N}\bigr)
\]
if and only if
\begin{equation}\label{neg:single-condition}
 \boxed{\quad r_p^2K_N<1-\beta^2,\qquad r_p=\frac{p-2}{p}.\quad}
\end{equation}
Equivalently,
\begin{equation}\label{main:trace-determinant}
 D_N(\alpha,p)>\frac{\kappa_Np^2}{4}\beta^2,\qquad
 D_N(\alpha,p)=\kappa_N(p-1)-\frac{N-1}{4}\eta^2(p-2)^2 .
\end{equation}
When $\eps=\nu$, the condition reduces to $D_N(\alpha,p)>0$.
\end{proposition}

\begin{proof}
Combining \eqref{neg:power-difference} with Lemma~\ref{neg:rank-test}
gives
\[
 \mathcal F_0(DZ):D\Phi_p(Z)
 \ge\left(1-\frac{r_p^2K_N}{1-\beta^2}\right)Q(DY).
\]
Moreover, $DZ:(E\otimes\nabla s)=|\nabla s|^2$, so
\[
 |DY|^2=s^{p-2}
 \left(|DZ|^2+\left(\frac{p^2}{4}-1\right)|\nabla s|^2\right)
 \ge s^{p-2}|DZ|^2 .
\]
Under \eqref{neg:single-condition}, the lower bound in
\eqref{mom:spectral} therefore yields
\[
 \mathcal F_0(DZ):D\Phi_p(Z)\ge\delta_0|Z|^{p-2}|DZ|^2,
 \qquad
 \delta_0=c\kappa_N\left(1-\frac{r_p^2K_N}{1-\beta^2}\right)>0 .
\]
At a point with $Z=E$ and $DZ=L$, the chain rule gives
$D\Phi_p(Z)=L+(p-2)P_E L$. Any such $E,L$ can be prescribed by an
affine field.

For the coupling choose
\begin{equation}\label{neg:coupling}
 \lambda_0=\frac{\delta_0}{2(p-1)},\qquad \delta_p=\frac{\delta_0}{2}.
\end{equation}
For $L=(A,B)$, one has
\[
 (\mathcal F_{\lambda_0}-\mathcal F_0)(L)
 =(0,-\lambda_0\mathsf T(A)),\qquad
 |\mathsf T(A)|^2
 =|A|^2-\eta(2-N\eta)(\tr A)^2\le |A|^2 .
\]
Since $|P_E L|\le|L|$, Cauchy--Schwarz gives
\[
 \begin{aligned}
 \big|(\mathcal F_{\lambda_0}-\mathcal F_0)(L):
                    \bigl(L+(p-2)P_E L\bigr)\big|
 &\le\lambda_0|\mathsf T(A)|(p-1)|L|\\
 &\le\tfrac12\delta_0|L|^2 .
 \end{aligned}
\]
Subtracting this error proves the required bound. For the ordinary
test $L$, the error is at most $\lambda_0|L|^2$, giving
\begin{equation}\label{neg:elliptic}
 \mathcal F_{\lambda_0}(L):L\ge\kappa_F|L|^2,\qquad
 \kappa_F=c\kappa_N-\lambda_0>0 .
\end{equation}

Conversely, suppose that for some $\lambda_0>0$ the power estimate holds.
Apply it to $E=(e,f)$, $L=(A,B)$, and then to $(e,-f)$, $(A,-B)$.
The coupling terms have opposite signs. Averaging then gives the same positive lower bound for $\mathcal F_0$.

Take an equality pair $E,K$ in \eqref{neg:sharp}, and prescribe at the test point
$Z=E$, $DZ=L=K-r_pP_EK$. Since
$P_E^2=P_E$ and $(p/2)(1-r_p)=1$, the chain rule gives
\[
 DY=L+\frac{p-2}{2}P_E L=K,\qquad E\otimes\nabla|Y|=P_EK .
\]
Moreover, since $K\ne0$ and $r_p<1$, we have $L\ne0$. Therefore
\eqref{neg:power-difference} gives
\[
 0<\delta_p|L|^2
 \le Q(K)-r_p^2Q(P_EK)
 =\left(1-\frac{r_p^2K_N}{1-\beta^2}\right)Q(K).
\]
This proves \eqref{neg:single-condition}. Multiplying by
$\kappa_Np^2$ and using $p^2-(p-2)^2=4(p-1)$ yields
\eqref{main:trace-determinant}.
\end{proof}

Fix $p$ according to \eqref{main:p-choice}, and fix $\lambda_0$ according to
\eqref{neg:coupling}. Since $p>2$, the map $\Phi_p(z)=|z|^{p-2}z$
is continuously differentiable, and $D\Phi_p(0)=0$. Therefore, for
$Z=(v,\lambda_0w)$, Proposition~\ref{neg:sharp-value} gives the pointwise estimate
\begin{equation}\label{mom:coercivity}
 \mathcal F(DZ):D(|Z|^{p-2}Z)
 \ge \delta_p |Z|^{p-2}|DZ|^2 .
\end{equation}
At points where $Z=0$, both sides vanish.

\subsection{Viscosity ratio}
Since $r_p=1-2/p$ is continuous and strictly increasing in $p$,
there exists an exponent $p>p_N=2/\eta-N$ satisfying
\eqref{neg:single-condition} if and only if
\[
 \beta^2<1-r_{p_N}^2K_N
       =\frac{4D_N(\alpha,p_N)}{\kappa_N p_N^2}
       =\beta_{*,N}^2 .
\]
In the equality case, every $p>p_N$ fails the strict test. For $p_2=2\alpha/\eta$
and $p_3=(3\alpha-1)/\eta$, substitution gives
\begin{align}
 D_2(\alpha,p_2)&=\frac{2(2\alpha-1)\alpha^2}{1-\alpha},
       \label{mom:2d-new-range}\\
 D_3(\alpha,p_3)&=\frac{25\alpha^3-31\alpha^2+11\alpha-1}{2(1-\alpha)} .
       \label{mom:3d-new-range}
\end{align}
In three dimensions the cubic increases from $-1/27$ to $4$ on
$[2/3,1]$. Indeed its derivative $75\alpha^2-62\alpha+11$ is
positive and increasing there. Thus $\beta_{*,N}^2>0$ exactly in
the ranges \eqref{main:params} under $0<\eta<1/N$. Finally,
$\nu/\eps=(1-\beta^2)^{-1/2}$ gives \eqref{main:ratio}.

\begin{remark}[Comparison of the two roots]\label{mom:minus-examples}
Here are two instances of \eqref{main:ratio} for the smaller root.
\[
\begin{array}{c|c|c|c}
 (N,\alpha)&p_N&\text{range of }\beta&\text{range of }\nu/\eps\\ \hline
 (2,3/5)&3&[0,2/\sqrt5)&[1,\sqrt5)\\
 (3,4/5)&7&[0,\sqrt{19}/7)&[1,7/\sqrt{30})
\end{array}
\]
The equality example $E=(n,n)/\sqrt2$ in \eqref{neg:sharp} gives
the same ratio $K_N/(1-\beta^2)$ if $c$ and $d$ are interchanged.
Thus either root must satisfy \eqref{neg:single-condition} for the
pointwise estimate on the full matrix space. For the larger root a
different direction can impose a further restriction.

To see this, take $\nu=1$, $c=1+\beta$, $d=1-\beta$ and orthogonal
unit vectors $n,m$. Put $E=(n,m)/\sqrt2$, $M=E\otimes n$ and
$K=\mathcal F_0^{-1}(M)$. The first block of $K$ is a combination of
$I,n\otimes n$ and the second is a multiple of $m\otimes n$.
Thus $K^{\mathsf T}E=(K:M)n$, and equality holds in
\eqref{neg:scalar-cauchy}. The first longitudinal and second transverse
entries of \eqref{neg:axial-table} give
\[
 \frac{Q(P_E K)}{Q(K)}=\frac{\alpha d+c}{2}
          \frac{(1+\eta/\kappa_N)/d+1/c}{2}.
\]
For $N=3$, $\alpha=4/5$, $\nu/\eps=5/4$, one has $\beta=3/5$ and
the threshold for the two roots is $(p_3/(p_3-2))^2$. Indeed,
\[
 \underbrace{\frac{6/5}{1-(3/5)^2}}_{\text{smaller root}}
 =\frac{15}{8}<\frac{49}{25}
 =\left(\frac{p_3}{p_3-2}\right)^2
 <\frac{21}{10}
 =\underbrace{\frac{\alpha d+c}{2}\frac{(1+\eta/\kappa_3)/d+1/c}{2}}_{\text{larger root}} .
\]
Hence some $p>7$ works for the smaller root, while every $p>7$
fails for the larger root on the full matrix space. In the
two-dimensional example the displayed ratio for the larger root is
$(4+\beta)(2+\beta)/(5(1-\beta^2))$. It reaches $9=(p_2/(p_2-2))^2$
at $\beta=(\sqrt{1711}-3)/46$ and then increases. The smaller root
continues to work up to $\beta<2/\sqrt5$.
\end{remark}

For comparison with the periodic estimate of Gu, Huang, Meng and
Zhou~\cite[Remark~5.3]{GHMZ}, write $x=\beta/(1-\beta)$ and
$\kappa=\kappa_N$. Their condition on the coefficients is
$\mathcal B=2\kappa\eta(1+x)-\alpha(x+\sqrt N\,\eta)^2>0$.
Expanding the squares gives
\begin{align*}
 &4\kappa(1+2x)-\alpha^2(2x+1+\kappa)^2-4\alpha\mathcal B\\
 &\qquad=4\eta\{2\kappa+(2\sqrt N-N)\alpha^2\}x
             +\eta^2\{4\kappa+N(4-N)\alpha^2\}\ge0 .
\end{align*}
Since $2x+1+\kappa\ge(1+x)(1+\kappa)$ and
$(1+\kappa)^2-4\kappa K_N=(N-2)^2\eta^2$, we obtain
\[
 1-\beta^2=\frac{1+2x}{(1+x)^2}>
  \frac{\alpha^2(1+\kappa)^2}{4\kappa}\ge\alpha^2K_N .
\]
This is \eqref{neg:single-condition} at $p=2/\eta>p_N$.

\section{Local existence by iteration}\label{lc:physical-spaces}

Write $A=F^2=\Omega^{-\eta}$, $W=w_\Omega$, $G=G_\Omega$ and
\[
 \bar v=cW+tG,\qquad \bar u=tG,\qquad
 g=\frac{a}{A}-1,\qquad Y=(v-\bar v,w-W).
\]
For $\ell=k\eta<1$, $r=\langle x\rangle$ and $j\ge0$,
\begin{equation}\label{aff:orders}
\begin{aligned}
 |\nabla^j A|&\le C_j r^{\ell-j},&
 |\nabla^j W|&\le C_j r^{\ell-1-j},\\
 |\nabla^jG|&\le C_j(r^{2\ell-3-j}+r^{-1-k(\gamma-1)-j})
                  \le C_j r^{-1-j}.
\end{aligned}
\end{equation}
Let $D=\alpha c$, $L_v z=\Div\mathsf S(\nabla z)$ and
$\pi(a)=(\gamma/\alpha)a^{-(\gamma-\alpha)/\eta}$.
Equations \eqref{main:density} and \eqref{mom:v-conservative} give
\begin{equation}\label{lc:pair}
\begin{aligned}
 a_t-Da\Delta a+u\cdot\nabla a&=\eta a\Div v,\\
 v_t-aL_vv+u\cdot\nabla v&=\mathsf S(\nabla v)w-\pi(a)w,\qquad
 w=-\tfrac{\alpha}{\eta}\nabla a,\quad u=v-cw .
\end{aligned}
\end{equation}
Indeed $Da\Delta a=-\eta c a\Div w$ and
$(\partial_t+u\cdot\nabla)a=\eta a\Div u$.

\begin{proposition}[Local solution]\label{lc:local-theorem}
At time $t_0\ge0$ prescribe compatible $a_*,v_*$, with
$w_*=-(\alpha/\eta)\nabla a_*$, such that
\begin{equation}\label{lc:data}
 0<m\le a_*/A\le M,\qquad
 g_*=a_*/A-1\in L^2,\qquad
 Y_*=(v_*-cW-t_0G,w_*-W)\in H^2 .
\end{equation}
There is a unique solution of \eqref{lc:pair} in the following class on
$I=[t_0,t_0+\tau]$:
\begin{equation}\label{lc:class}
\begin{gathered}
 \tfrac12m\le a/A\le 2M,\qquad
 g\in C(I;L^2),\qquad Y\in C(I;H^2),\\
 \sum_{j=1}^3\int_I\|F\nabla^jY\|_2^2\,dt<\infty .
\end{gathered}
\end{equation}
The lifespan has a positive lower bound for bounded
$t_0,m^{-1},M,\|g_*\|_2,\|Y_*\|_{H^2}$. The solution is smooth on
$(t_0,t_0+\tau]\times\R^N$.
\end{proposition}

Set $a^0=a_*$, $v^0=v_*+(t-t_0)G$. For $n\ge0$ put
$w^n=-(\alpha/\eta)\nabla a^n$ and $u^n=v^n-cw^n$.
Solve successively
\begin{equation}\label{lc:picard}
\boxed{\begin{aligned}
 v^{n+1}_t-a^n L_vv^{n+1}+u^n\cdot\nabla v^{n+1}
     &=\mathsf S(\nabla v^{n+1})w^n-\pi(a^n)w^n,\\
 a^{n+1}_t-Da^n\Delta a^{n+1}+u^n\cdot\nabla a^{n+1}
     &=\eta a^n\Div v^{n+1},\\
 (a^{n+1},v^{n+1})(t_0)&=(a_*,v_*).
\end{aligned}}
\end{equation}

\subsection{The linear velocity and density equations}

Let $I=[t_0,t_0+\tau]$, $0<\tau\le1$. Write $C_I X=C(I;X)$ and $L^q_I X=L^q(I;X)$. For a vector field $z$ put
\[
 E_j(z)=\sum_{|\mu|\le j}\|\partial^\mu z\|_2^2,\qquad
 D_j(z)=\sum_{|\mu|\le j}\|F\nabla\partial^\mu z\|_2^2 .
\]
Write $P_n=v^n-\bar v$, $Q_n=w^n-W$, $g_n=a^n/A-1$. In one step put
\[
 b=a^n,\quad U=u^n=tG+P_n-cQ_n,\quad W_n=w^n=W+Q_n,\quad
 P=v^{n+1}-\bar v,\quad Q=w^{n+1}-W .
\]
Set $P_*=v_*-cW-t_0G$, $Q_*=w_*-W$. Our hypothesis on the inputs is
\begin{equation}\label{it:ball}
 \frac m2\le 1+g_n\le 2M,\qquad
 \sup_I\big(\|g_n\|_2^2+E_2(P_n)+E_2(Q_n)\big)\le R^2,\qquad
 \nabla b=-\frac{\eta}{\alpha}W_n .
\end{equation}
Here $C_R$ may also depend on $m,M$, a bound for $t_0+1$, the
profile and the fixed parameters. Constants in front of the principal
dissipations depend only on $m,M$ and the fixed parameters. In particular,
\begin{align}
 \partial_i g_n
   &=-\frac{\eta}{\alpha A}(Q_{n,i}-g_nW_i),&
 \|g_n\|_{H^3}&\le C(\|g_n\|_2+\|Q_n\|_{H^2}),\notag\\
 \|\nabla b\|_\infty&\le C_R,&
 b_{ij}&=-\tfrac{\eta}{\alpha}
                 \big(\partial_jW_i+\partial_j Q_{n,i}\big).
 \label{it:coeff}
\end{align}
Differentiate the first identity through order two, using
$A^{-1},A^{-1}W\in W^{2,\infty}$. We use
$H^2(\R^N)\hookrightarrow L^\infty\cap W^{1,4}$ throughout this section.

\begin{proposition}[Effective velocity for a given coefficient]\label{it:velocity}
Under \eqref{it:ball} the first equation of \eqref{lc:picard}
has a unique solution with $P(t_0)=P_*$ and
\begin{equation}\label{it:vbd}
 P\in C(I;H^2),\qquad
 \frac{d}{dt}E_2(P)+\kappa_v D_2(P)\le C_R(1+E_2(P)).
\end{equation}
\end{proposition}
\begin{proof}
By $\nabla b=-(\eta/\alpha)W_n$ the equation for $P$ is
\begin{align}
 P_t-\Div(b\mathsf S(\nabla P))
     &=-U\cdot\nabla P+\alpha^{-1}\mathsf S(\nabla P)W_n+R_v,\notag\\
 R_v&=bL_v\bar v-U\cdot\nabla\bar v
               +\mathsf S(\nabla\bar v)W_n-\pi(b)W_n-G .
 \label{it:veq}
\end{align}
At $(b,U,W_n)=(A,tG,W)$ the last line equals
\[
 R_v^0=t\{A L_vG-cG\cdot\nabla W+\mathsf S(\nabla G)W\}
                       -t^2G\cdot\nabla G .
\]
The constant term vanishes by \eqref{aff:background}. From \eqref{aff:orders},
$|D^j R_v^0|\le C_{j,t_0}(r^{\ell-3-j}+r^{-3-j})$, $r=\langle x\rangle$.
The other terms are
\begin{align*}
 R_v-R_v^0={}&g_n A L_v\bar v-(P_n-cQ_n)\cdot\nabla\bar v
       +\mathsf S(\nabla\bar v)Q_n\\
 &-(\pi(b)-\pi(A))W-\pi(b)Q_n ,\\
 \pi(b)&=\pi(A)(1+g_n)^{-(\gamma-\alpha)/\eta}.
\end{align*}
The profile multipliers are bounded with their first derivatives.
Equations \eqref{it:ball} and \eqref{it:coeff} give
$\sup_I\|R_v\|_{H^1}\le C_R$.

Take $\mathcal V=\{\psi\in L^2:F\nabla\psi\in L^2\}$. The principal
form satisfies
\[
 \int b\,\mathsf S(\nabla\psi):\nabla\psi
   \ge \tfrac12 m\,m_v\|F\nabla\psi\|_2^2 .
\]
The first-order forms cost at most
$\epsilon\|F\nabla\psi\|_2^2+C_{\epsilon,R}\|\psi\|_2^2$.
The parabolic form theorem on $\mathcal V\subset L^2\subset\mathcal V'$
gives the unique energy solution with the stated datum \cite{LionsForms}.
For $1\le|\mu|\le2$ differentiate the divergence in \eqref{it:veq}.
For $\mu=e_i+e_j$ its commutator is
\[
 b_i\mathsf S(\nabla P_j)+b_j\mathsf S(\nabla P_i)
                                  +b_{ij}\mathsf S(\nabla P).
\]
Its $L^2$ norm is bounded by
\[
 C_R(\|D^2P\|_2+\|\nabla P\|_2)
              +C\|\nabla Q_n\|_4\|\nabla P\|_4
 \le C_R\|P\|_{H^2}.
\]
One derivative of the right side of \eqref{it:veq} has norm at most
$C_R(1+\|P\|_{H^2})$, by the same $L^4\cdot L^4$ estimate.
For the source term use
\[
 \langle\partial^\mu S,\partial^\mu P\rangle
    =-\langle\partial^{\mu-e_i}S,\partial_i\partial^\mu P\rangle
       \quad(\mu_i>0).
\]
Young's inequality and $\inf F>0$ give \eqref{it:vbd}.
For the differentiated tests use first differences
$\delta_h f=(f(\cdot+he_i)-f)/h$. The identities
\[
 \delta_h(fz)=f(\cdot+he_i)\delta_hz+(\delta_h f)z,\qquad
 \delta_h f=\int_0^1\partial_i f(\cdot+\theta h e_i)\,d\theta
\]
give the same bounds since $F(\cdot+he_i)\asymp F$ for $|h|\le1$.
At the second step the first estimate already gives $P\in L^2_I H^2$,
so $\nabla P\in L^2_I L^4$. The limit of the tests gives
$\partial^\mu P\in L^2_I\mathcal V$ and
$\partial_t\partial^\mu P\in L^2_I\mathcal V'$.
The Hilbert-triple trace gives continuity in $H^2$.
\end{proof}

\begin{proposition}[Density gradient and compatibility]\label{it:scalar}
Let $v^{n+1}=\bar v+P$ be given by Proposition~\ref{it:velocity}.
The second equation of \eqref{lc:picard} has a solution with
$g_{n+1}(t_0)=g_*$ and $Q(t_0)=Q_*$. It satisfies
\begin{align}
 w^{n+1}&=-\tfrac{\alpha}{\eta}\nabla a^{n+1},\qquad
 g_{n+1}\in C(I;H^3),\qquad Q\in C(I;H^2),\notag\\
 E_2(Q)'+\kappa_w D_2(Q)
    &\le K_0D_2(P)+C_R(1+E_2(P)+E_2(Q)).
 \label{it:wbd}
\end{align}
Here $K_0$ depends only on $m,M$ and the fixed parameters.
\end{proposition}
\begin{proof}
Put $w'=W+Q$, $v'=\bar v+P$. We first solve
\begin{align}
 w'_t={}&\nabla\{Db\Div w'-\alpha b\Div v'-U\cdot w'\}\notag\\
 &+D\Div\{b(\nabla w'-(\nabla w')^{\mathsf T})\},\qquad w'(t_0)=w_* .
 \label{it:gradstep}
\end{align}
In terms of $Q$ this is
\begin{align}
 Q_t-\Div(Db\nabla Q)
 ={}&-\alpha\nabla(b\Div P)-\nabla(U\cdot Q)+R_w\notag\\
   &+D\{(\Div Q)\nabla b-(\nabla Q)^{\mathsf T}\nabla b\},\notag\\
 R_w={}&\nabla\{-\alpha t b\Div G-U\cdot W\}.
 \label{it:qeq}
\end{align}
Here $D=\alpha c$ cancels the two occurrences of $b\Div W$.
The fixed and variable parts of the source term are
\begin{align*}
 R_w^0&=-t\nabla(\alpha A\Div G+G\cdot W),\\
 R_w-R_w^0&=-\nabla\{\alpha t g_n A\Div G+(P_n-cQ_n)\cdot W\}.
\end{align*}
The first line and its first derivatives are $O_{t_0}(r^{\ell-3})$.
In the second line, use $A\Div G,W\in W^{2,\infty}$ and \eqref{it:coeff}.
Hence $\sup_I\|R_w\|_{H^1}\le C_R$. The term
$\nabla(b\Div P)$ defines, via
\[
 |\langle\nabla(b\Div P),\psi\rangle|
        \le C M\|F\nabla P\|_2\|F\nabla\psi\|_2 .
\]
an element of $L^2_I\mathcal V'$.
The formal theorem yields $Q$. In the differential test, the principal coupling at each $|\mu|\le2$ satisfies
\begin{align*}
 \alpha\left|\int b\,\Div\partial^\mu P\,\Div\partial^\mu Q\right|
 &\le \tfrac18 mD\|F\nabla\partial^\mu Q\|_2^2
                 +C_{m,M,D,\alpha,N}\|F\nabla\partial^\mu P\|_2^2 .
\end{align*}
The commutator with $b$ satisfies the estimate in Proposition~\ref{it:velocity} for both $P,Q$. For the remaining differential drift terms, use
\[
 \|U\cdot Q\|_{H^2}\le C_R\|Q\|_{H^2},\qquad
 \|D^2 b\,\nabla Q\|_2
 \le C\|\nabla W\|_\infty\|\nabla Q\|_2+
                     C\|\nabla Q_n\|_4\|\nabla Q\|_4 .
\]
By the same difference-quotient and trace argument, this proves \eqref{it:wbd}. At the first differential level, $Q\in L^2_I H^2$, which is enough to handle the products in the second level.

It remains to recover $a^{n+1}$. Write
$C_{ij}=\partial_i w'_j-\partial_j w'_i$ and sum over $l$.
Taking the curl of \eqref{it:gradstep} gives
\[
 (C_{ij})_t=D\partial_l\{b\,\partial_lC_{ij}
              +(\partial_i b)C_{lj}-(\partial_j b)C_{li}\}.
\]
Since $W$ is a gradient, $C_{ij}=\partial_i Q_j-\partial_j Q_i$
has an $L^2$ trace. Testing and using \eqref{it:coeff} gives
\[
 (\|C\|_2^2)'+c_m\|F\nabla C\|_2^2\le C_R\|C\|_2^2,\qquad
 C(t_0)=0,\qquad C=0.
\]
Define $g_{n+1}$ by
\begin{equation}\label{it:gstep}
 \partial_t g_{n+1}
    =\eta(1+g_n)\Div(v'-cw')+\frac{\eta}{\alpha A}U\cdot w',
       \qquad g_{n+1}(t_0)=g_* .
\end{equation}
Now $A\,\partial_t g_{n+1}
=-(\eta/\alpha)(Db\Div w'-\alpha b\Div v'-U\cdot w')$.
By \eqref{it:gradstep},
$\partial_t[\nabla(A(1+g_{n+1}))+(\eta/\alpha)w']=0$.
The bracket vanishes at $t_0$, so $a^{n+1}=A(1+g_{n+1})$ solves
\eqref{lc:picard} with the asserted gradient. The terms of
\eqref{it:gstep} independent of $P_n,Q_n,P,Q,g_n$ are
$\eta t\Div G$ and $(\eta t/\alpha) A^{-1}G\cdot W$, both $O(r^{-2})$.
The other terms belong to $L^\infty_I L^2$. Integrating in time gives
$g_{n+1}\in C_I L^2$. The first identity of \eqref{it:coeff} then gives
$g_{n+1}\in C_I H^3$.
\end{proof}

\subsection{Bounds on a common time interval}

\begin{proposition}[Bounds independent of the iteration index]\label{it:uniform}
For the data \eqref{lc:data}, there exist $R<\infty$ and $0<\tau\le1$ such that on $I=[t_0,t_0+\tau]$,
\begin{align}
 \tfrac12 m\le a^n/A&\le 2M,\notag\\
 \sup_I\big(\|g_n\|_2^2+E_2(P_n)+E_2(Q_n)\big)
   +\int_I\big(D_2(P_n)+D_2(Q_n)\big)\,dt&\le R^2,\qquad n\ge1 .
 \label{it:uniform-bound}
\end{align}
The same $\tau$ works for bounded $t_0,m^{-1},M,\|g_*\|_2$, and
$\|P_*,Q_*\|_{H^2}$.
\end{proposition}
\begin{proof}
Choose a fixed $0<\omega\le1$ such that
\[
 \omega^2 K_0\le\tfrac12\kappa_v,\qquad
 \omega^2\alpha^2N^2\le D m_v .
\]
Let $E^\sharp=E_2(P)+\omega^2 E_2(Q)$.
Adding \eqref{it:vbd} and $\omega^2$ times \eqref{it:wbd} gives
\[
 (E^\sharp)'+c_0\big(D_2(P)+\omega^2D_2(Q)\big)
             \le C_R(1+E^\sharp).
\]
Write $U'=v'-cw'=tG+P-cQ$, $\delta U_n=P_n-cQ_n$. In
\eqref{it:gstep}, use
\begin{align*}
 \Div U'&=t\Div G+\Div(P-cQ),\\
 A^{-1}U\cdot w'&=tA^{-1}G\cdot W+
                         A^{-1}\delta U_n\cdot w'+t A^{-1}G\cdot Q .
\end{align*}
By Sobolev embedding and \eqref{it:ball},
$\|\partial_tg_{n+1}\|_2\le C_R(1+\sqrt{E^\sharp})$.
Set $E_+=E^\sharp+\|g_{n+1}\|_2^2$ and $E_{\rm in}=E_+(t_0)$.
\begin{align}
 E_+(t)+c_0\int_{t_0}^t[D_2(P)+\omega^2D_2(Q)]\,ds
    &\le e^{C_R(t-t_0)}(1+E_{\rm in})-1. \label{it:gron}
\end{align}
The integrating factor $e^{-C_R(t-t_0)}$ gives the kernel
$e^{C_R(t-s)}\ge1$ in the dissipation integral.

For the pointwise ratio, when $N\le3$, $H^3\hookrightarrow W^{1,\infty}$.
Integrating \eqref{it:gstep} once more yields
\begin{align}
 \|g_{n+1}(t)-g_*\|_\infty
 &\le C_R\int_{t_0}^t(1+\|P,Q\|_{H^3})\,ds\notag\\
 &\le C_R\big(\tau+\sqrt\tau\,\|P,Q\|_{L^2_I H^3}\big).
 \label{it:ratio}
\end{align}
Choose $R$ first, and then $\tau$, so that
\[
 R^2\ge C_N(1+\omega^{-2})(1+c_0^{-1})(1+E_{\rm in}),
 \quad e^{C_R\tau}\le2,\quad C_R(\tau+R\sqrt\tau)\le m/2 .
\]
The constant $C_N$ accounts for the finite sum over derivatives.
The last $C_R$ also absorbs $(\inf F)^{-1}$. Equations \eqref{it:gron}
and \eqref{it:ratio} now give \eqref{it:uniform-bound} and
\[
 \tfrac12 m\le 1+g_{n+1}\le M+m/2\le 2M .
\]
The starting fields satisfy $g_0=g_*$, $P_0=P_*$, $Q_0=Q_*$ as an iteration on $I$.
Propositions~\ref{it:velocity} and~\ref{it:scalar}
only need \eqref{it:ball} to hold for the first input. Induction proves
\eqref{it:uniform-bound}.
\end{proof}

\subsection{Differences of successive iterates}

\begin{proposition}[Convergence of the iteration]\label{it:cauchy}
Write $\delta f_n=f^n-f^{n-1}$ for iterated physical fields and
$\delta g_n=g_n-g_{n-1}$. On a possibly smaller common interval $I$ set
\[
 e_n=(\delta v_n,\delta w_n),\quad
 X_n=\|e_n\|_{L^\infty_I L^2}+\|F\nabla e_n\|_{L^2_I L^2},
 \quad b_n=\|\delta g_n\|_{L^\infty_I L^2}.
\]
Then, for $n\ge2$,
\begin{equation}\label{it:contract}
 X_{n+1}+\tau^{-1/4}b_{n+1}
       \le \tfrac12(X_n+\tau^{-1/4}b_n).
\end{equation}
\end{proposition}
\begin{proof}
Let $\mathcal U^n=(v^n,w^n)$, and put
\[
 \mathcal A(P_1,Q_1)=\big(\mathsf S(P_1),D Q_1-\alpha(\tr P_1)I\big).
\]
Use the product $(P_1,Q_1):_\omega(P_2,Q_2)=P_1:P_2+\omega^2Q_1:Q_2$.
Our choice of $\omega$ gives
\[
 \mathcal A(P_1,Q_1):_\omega(P_1,Q_1)
 \ge \tfrac12m_v|P_1|^2+\tfrac12\omega^2D|Q_1|^2 .
\]
From \eqref{it:uniform-bound} and $H^2\hookrightarrow L^\infty$,
\begin{align}
 \|F\nabla\mathcal U^n\|_{L^2_I L^\infty}
 &\le C\|F\nabla(P_n,Q_n)\|_{L^2_I H^2}
             +\sqrt\tau\,\|F\nabla(\bar v,W)\|_\infty\le C_R,\notag\\
 \|\nabla \mathcal U^n\|_{L^1_I L^\infty}&\le C_R\sqrt\tau,
             \qquad n\ge1 .
 \label{it:drift}
\end{align}
Indeed $|D^jF|\le C_j F$ for $j=1,2$, and
$F|\nabla W|+F|\nabla G|\le C$ by \eqref{aff:orders}.

We display the terms with a coefficient difference. In the divergence
of the principal flux the additional tensor is
\[
 T_n=A\delta g_n\,\mathcal A(\nabla\mathcal U^n),\qquad
 \|F^{-1}T_n\|_{L^2_I L^2}
     \le C b_n\|F\nabla\mathcal U^n\|_{L^2_I L^\infty}\le C_R b_n .
\]
In \eqref{it:gradstep} the additional lower-order divergence is
$-\nabla(\delta u_n\cdot w^n)$. Its primitive has norm at most
$C_R\sqrt\tau X_n$ in $L^2_I L^2$. The remaining difference terms,
apart from the frozen terms acting on $e_{n+1}$, are
\begin{align*}
 S_{1,n}={}&-\delta u_n\cdot\nabla v^n+
          \alpha^{-1}\mathsf S(\nabla v^n)\delta w_n\\
 &-\pi(a^n)\delta w_n
          -(\pi(a^n)-\pi(a^{n-1}))w^{n-1},\\
 S_{2,n}={}&D\{(\Div w^n)\nabla\delta a_n
                          -(\nabla w^n)^{\mathsf T}\nabla\delta a_n\}.
\end{align*}
Here $\nabla\delta a_n=-(\eta/\alpha)\delta w_n$ and
$|\pi(a^n)-\pi(a^{n-1})|\le C_R|\delta g_n|$. Therefore
\[
 \|S_{1,n},S_{2,n}\|_{L^1_I L^2}
       \le C_R\{\sqrt\tau X_n+\tau b_n\}.
\]
In the $\omega$ product, pair the difference equation with $e_{n+1}$.
All initial differences vanish. The two divergence terms are paired with
$F\nabla e_{n+1}$, and the source terms are paired with $e_{n+1}$. For the frozen
lower-order terms, use Young's inequality as in \eqref{it:vbd}, and
integrate over $[t_0,s]$. Taking the supremum over $s$ gives
\begin{align*}
 X_{n+1}^2
 &\le C_R\tau X_{n+1}^2+
            C_R(b_n+\sqrt\tau X_n)X_{n+1},\\
 X_{n+1}&\le C_R(b_n+\sqrt\tau X_n)
\end{align*}
after reducing $\tau$. The scalar difference in \eqref{it:gstep} is
\begin{align*}
 (\delta g_{n+1})_t
   ={}&\eta(1+g_n)\Div\delta u_{n+1}
       +\eta\delta g_n\Div u^n\\
     &+\frac{\eta}{\alpha A}
           (u^n\cdot\delta w_{n+1}+\delta u_n\cdot w^n).
\end{align*}
The time integrals of these four terms are bounded in $L^2$ by
$C_R\sqrt\tau X_{n+1}$, $C_R\sqrt\tau b_n$,
$C_R\tau X_{n+1}$, and $C_R\tau X_n$, respectively. Hence
\begin{align}
 b_{n+1}&\le C_R\sqrt\tau(X_{n+1}+b_n+\sqrt\tau X_n),\notag\\
 X_{n+1}+\tau^{-1/4}b_{n+1}
    &\le C_R\tau^{1/4}(X_n+\tau^{-1/4}b_n).
 \label{it:two-diffs}
\end{align}
Taking $C_R\tau^{1/4}\le1/2$ proves \eqref{it:contract}.
\end{proof}

\subsection{Limit and physical variables}

\begin{proof}[Proof of Proposition~\ref{lc:local-theorem}]
By \eqref{it:uniform-bound}, $X_2+b_2<\infty$.
Summing \eqref{it:contract} gives
\[
 \sum_{n=2}^\infty
 \big(\|e_n\|_{C_I L^2}+\|F\nabla e_n\|_{L^2_I L^2}
                        +\|\delta g_n\|_{C_I L^2}\big)<\infty .
\]
Let $g,P,Q$ be the limits of $g_n,P_n,Q_n$, respectively. For $0<s<2$,
\[
 \|P_n-P_m,Q_n-Q_m\|_{C_IH^s}
 \le C_R\|P_n-P_m,Q_n-Q_m\|_{C_I L^2}^{\,1-s/2}.
\]
Using the same interpolation with the uniform $H^3$ bound in \eqref{it:coeff}, we obtain
$g_n\to g$ in $C_IH^{s'}$, where $s'<3$, $s'\ge0$.
Choose $N/2<s<2$. The lower bound $1+g\ge m/2$ follows from uniform convergence. On each compact ball $B$,
\begin{align*}
 (a^n,u^n,w^n)&\longrightarrow
       (A(1+g),\,tG+P-cQ,\,W+Q)\quad\text{in }C(I\times\overline B),\\
 \nabla(v^n,w^n)&\longrightarrow\nabla(\bar v+P,W+Q)
                                         \quad\text{in }L^2(I\times B).
\end{align*}
Therefore, the divergence equation and
$\nabla[A(1+g_n)]=-(\eta/\alpha)(W+Q_n)$ pass to the limit in the distributional sense.
Weak lower semicontinuity gives the time-integrated and spatially essential-supremum bounds in \eqref{lc:class}.

For the highest-order trace, take $Y=(P,Q)$, $|\mu|\le2$. The differentiated limit equation for the perturbations gives, with $K$ from
\eqref{it:uniform-bound},
\[
 |\langle\partial_t\partial^\mu Y,\phi\rangle|
 \le C_K\big(1+\|Y\|_{H^2}+\|F\nabla\partial^\mu Y\|_2\big)
                                  \|\phi\|_{\mathcal V}.
\]
The principal flux uses the last norm on the right-hand side. The commutators and differentiated source terms have the $L^2$ bounds in \eqref{it:veq}
and \eqref{it:qeq}. Therefore
\begin{equation}\label{it:trace}
 \partial^\mu Y\in L^2_I\mathcal V,\quad
 \partial_t\partial^\mu Y\in L^2_I\mathcal V'
 \quad\Longrightarrow\quad \partial^\mu Y\in C_I L^2 .
\end{equation}
Its trace equals $\partial^\mu(P_*,Q_*)$, which follows from distributional convergence to the common initial data. For the two solutions in \eqref{lc:class},
the proof of \eqref{it:two-diffs} applies on each short interval whenever they agree at the left endpoint of that interval, with the two solutions placed in the coefficient and solution slots respectively. The constants use their bounds in
\eqref{lc:class}. The resulting difference satisfies
$X+\tau^{-1/4}b\le\tfrac12(X+\tau^{-1/4}b)$. This proves uniqueness.

We give the initial regularity step for positive time. On a compact interior cylinder $K$, $a,a^{-1},\nabla a$ are bounded, and
$\nabla Z\in L^\infty_t L_x^4(K)$. For a smooth space-time cutoff
$\chi$ in $K$, $L_a=\partial_t-a\Div\mathcal F(\nabla\,\cdot)$ gives
\[
 L_a(\chi Z)\in L^\infty_t L_x^4,\qquad
 (\chi Z)|_{t=\inf I_K}=0 .
\]
Extend $a$ from a ball containing the support of $\chi$ by nearest-point projection. The principal estimate \eqref{int:frozen-estimate} gives
a solution in $W^{1,2}_{16,4}$ with that source term. To identify it with
$\chi Z$, their difference $e$ satisfies $L_a e=0$ and has zero initial trace. For $m_*(x)=(1+|x|^2)^{-N-1}$, both solutions and their
first derivatives belong to $L^2(m_*\,dx\,dt)$. Testing with $m_*e$, using
$|\nabla m_*|\le C m_*$ and the boundedness of $\nabla a$, gives
\[
 \left(\int m_*|e|^2\right)'+c_K\int m_*|\nabla e|^2
                      \le C_K\int m_*|e|^2,\qquad e=0 .
\]
The mixed-norm embedding, where $2/16+N/4<1$, gives boundedness of $\nabla Z$ on a smaller cylinder. The difference quotients in \eqref{pos:weak-quot}
there prove \eqref{pos:nested}. Iterating this estimate and
$\nabla a=-(\eta/\alpha)w$ gives all interior spatial derivatives.
The equations for $a,Z$ give the time derivatives.
\end{proof}

\begin{corollary}[Local solution in physical variables]\label{it:physical}
Let $\rho=a^{-1/\eta}$ and $u=v-cw$. For the solution of
Proposition~\ref{lc:local-theorem},
\begin{equation}\label{it:physical-space}
 \begin{aligned}
 (2M)^{-1/\eta}\Omega\le\rho&\le(2/m)^{1/\eta}\Omega,\\
 \rho&\in C_IH^3\cap L^2_IH^4,\\
 \rho_t&\in C_IH^1\cap L^2_I H^2,\\
 u-tG,\quad v-cW-tG,\quad w-W&\in C_IH^2\cap L^2_IH^3 .
 \end{aligned}
\end{equation}
Solve \eqref{main:NSK} for $(\rho,u)$ on $I$ with the given trace, and satisfy \eqref{en:far} at spatial infinity.
\end{corollary}
\begin{proof}
At $t_0=0$, the data in \eqref{main:data} give
\[
 g_*=\xi_0/A,\quad
 (P_*,Q_*)=\big(u_0-(c\alpha/\eta)\nabla\xi_0,\,
                           -(\alpha/\eta)\nabla\xi_0\big).
\]
At each time, $w=-(\alpha/\eta)\nabla a$ and $u-tG=P-cQ$.
Since $\inf F>0$, \eqref{it:uniform-bound} gives
$P,Q\in L^2_IH^3$. Differentiating the first identity in
\eqref{it:coeff} at the limit gives
\[
 \|g\|_{C_I H^3}+\|g\|_{L^2_I H^4}
 \le C\big((1+\sqrt\tau)\|g\|_{C_I L^2}
                       +\|Q\|_{C_I H^2}+\|Q\|_{L^2_I H^3}\big).
\]
Using $\rho=\Omega(1+g)^{-1/\eta}$, composition on $1+g\in[m/2,2M]$,
and $\rho_t=-\Div(\rho(P-cQ))-t\Div(\rho G)$,
the product estimates in $H^2,H^3$ give \eqref{it:physical-space}.
Moreover, $W,G\in C_0$ and $H^2\hookrightarrow C_0$.
Mass conservation follows from $(\partial_t+u\cdot\nabla)a=\eta a\Div u$.
Subtracting $c$ times \eqref{mom:w-conservative} from \eqref{mom:v-conservative} gives the momentum equation.
\end{proof}

\begin{corollary}[Dependence on local data]\label{it:dependence}
Consider two sets of compatible data on the same profile, with the common bound of
Proposition~\ref{it:uniform}. Denote their difference by $\delta$. On the interval of Proposition~\ref{it:cauchy}, possibly shortened according to the same bound,
\begin{equation}\label{it:dependence-est}
 \begin{aligned}
 &\|\delta(v,w)\|_{C_I L^2}
   +\|F\nabla\delta(v,w)\|_{L^2_I L^2}
   +\tau^{-1/4}\|\delta g\|_{C_I L^2}\\
 &\hspace{14mm}\le C_R\big(\|\delta(v_*,w_*)\|_2
                           +\tau^{-1/4}\|\delta g_*\|_2\big).
 \end{aligned}
\end{equation}
In particular, convergence of the data differences on the right-hand side implies
$\delta(v,w)\to0$ in $C_IH^s$, where $0\le s<2$, and $\delta g\to0$
in $C_IH^{s'}$, where $0\le s'<3$.
\end{corollary}
\begin{proof}
Use $X=\|\delta(v,w)\|_{C_IL^2}+\|F\nabla\delta(v,w)\|_{L^2_IL^2}$,
$b=\|\delta g\|_{C_IL^2}$, $x_*=\|\delta(v_*,w_*)\|_2$, and
$b_*=\|\delta g_*\|_2$. Retain the initial energy in the test of the difference equation. The estimate for the coefficient difference is
\[
 \|A\delta g\,\mathcal A(\nabla\mathcal U_2)/F\|_{L^2_I L^2}
  \le b\|F\nabla\mathcal U_2\|_{L^2_I L^\infty}\le C_R b ,
 \qquad \mathcal U_2=(v_2,w_2).
\]
Now integrating the scalar difference from $t_0$ retains $b_*$. As in
\eqref{it:two-diffs}, the two inequalities are
\begin{align*}
 X^2&\le C_R x_*^2+C_R\tau X^2+C_R(b+\sqrt\tau X)X,\\
 b&\le b_*+C_R\sqrt\tau(X+b).
\end{align*}
Apply Young's inequality in the first line and take square roots.
Adding $\tau^{-1/4}$ times the second line gives
\[
 X+\tau^{-1/4}b\le C_R x_*+\tau^{-1/4}b_*
                   +C_R\tau^{1/4}(X+\tau^{-1/4}b).
\]
Absorb the last term. The two strong convergence assertions follow by
interpolation with the uniform $H^2$ and $H^3$ bounds for $Y$ and $g$.
\end{proof}

At a restart time, the only data norms needed in \eqref{it:uniform-bound} are
$\|g_*\|_2$, $\|P_*,Q_*\|_{H^2}$, and the two bounds on $1+g_*$.
If the maximal time $T_*$ is finite, then applying the construction at
$t_0<T_*$ and letting $t_0$ tend to $T_*$ gives the criterion
\begin{equation}\label{lc:continuation-criterion}
 \limsup_{t\uparrow T_*}
 \big(\|a/A\|_\infty+\|A/a\|_\infty+\|g\|_2+\|Y\|_{H^2}\big)=\infty .
\end{equation}

\section{Energy estimates on the whole space}\label{ld:section}

Fix $0<S<\min\{T,T_*\}$, and write $Q_t=(0,t)\times\R^N$, where
$0<t\le S$. All spatial integrals are over $\R^N$. We present the energy calculation for smooth positive solutions. The constant
$C_T$ depends only on $T$, the initial data, the profile, and the parameters in Theorem~\ref{main:theorem}, and is independent of $S$.

\subsection{Mass and basic energy identities}

Let
\[
 H(s)=
 \begin{cases}
  s^\gamma/(\gamma-1),&\gamma>1,\\
  s\log s,&\gamma=1,
 \end{cases}
 \qquad sH'(s)-H(s)=s^\gamma .
\]
For $v=u+cw$, where $c=\nu(1-\beta)$, define
\[
 E_u(t)=\int\left[\frac{\rho}{2}(|u|^2+\eps^2|w|^2)+H(\rho)\right]dx,
 \qquad
 E_v(t)=\int\left[\frac{\rho}{2}|v|^2+H(\rho)\right]dx .
\]

\begin{proposition}[Mass and energy identities]
For every $0\le t\le S$,
\begin{align}
 \int\rho(t,x)\,dx
 =\int\rho_0(x)\,dx&=:M, \label{ld:mass}\\
 E_u(t)+2\nu\int_{Q_t}\rho^\alpha
       \bigl(|\mathcal D u|^2-\eta(\Div u)^2\bigr)\,dx\,ds
 &=E_u(0), \label{ld:physical-energy}\\
 E_v(t)+\int_{Q_t}\rho^\alpha\mathsf S(\nabla v):\nabla v\,dx\,ds
 +c\alpha\gamma\int_{Q_t}\rho^{\gamma+\alpha-3}
                            |\nabla\rho|^2\,dx\,ds
 &=E_v(0). \label{ld:effective-energy}
\end{align}
\end{proposition}

\begin{proof}
Integrating the continuity equation gives \eqref{ld:mass}. The same
equation gives, for $D_t=\partial_t+u\cdot\nabla$,
\[
 \int\rho D_t z\cdot z\,dx
 =\frac12\frac{d}{dt}\int\rho|z|^2\,dx,
 \qquad
 \frac{d}{dt}\int H(\rho)\,dx=-\int\rho^\gamma\Div u\,dx .
\]

Following \cite[Propositions~4.1 and~4.2]{GHMZ}, test the momentum
equation by $u$ and \eqref{mom:w-conservative} by $\eps^2w$.
By \eqref{mom:capillarity}, the two capillary terms cancel:
\[
 -\eps^2\int\rho^\alpha\mathsf T(\nabla w):\nabla u\,dx
 +\eps^2\int\rho^\alpha\mathsf T(\nabla u):\nabla w\,dx=0 .
\]
Indeed, $\mathsf T(A):B=A^{\mathsf T}:B-\eta(\tr A)(\tr B)
=\mathsf T(B):A$. Adding the internal energy identity and integrating
in time gives \eqref{ld:physical-energy}.

Next test \eqref{mom:v-conservative} by $v$ and add the same internal
energy identity. Since $v-u=cw$ and
$w=\alpha\rho^{\alpha-2}\nabla\rho$, the pressure contribution is
\[
 \int\rho^\gamma\Div(v-u)\,dx
 =-c\int\nabla\rho^\gamma\cdot w\,dx
 =-c\alpha\gamma\int\rho^{\gamma+\alpha-3}|\nabla\rho|^2\,dx .
\]
Integrating in time yields \eqref{ld:effective-energy}.
\end{proof}

\subsection{Isothermal entropy and basic energy bounds}

\begin{proposition}[Basic energy bounds]
For every admissible $\gamma\ge1$,
\begin{equation}\label{ld:basic}
 \begin{aligned}
 &\sup_{0\le t\le S}\int
   \bigl(\rho|u|^2+\rho|v|^2+|\nabla\rho^{\alpha-1/2}|^2
         +\rho^\gamma\bigr)\,dx\\
 &\quad+\int_{Q_S}
   \bigl[\rho^\alpha\bigl(|\mathcal D u|^2+|\nabla v|^2\bigr)
          +\rho^{\gamma+\alpha-3}|\nabla\rho|^2\bigr]\,dx\,dt
 \le C_T .
 \end{aligned}
\end{equation}
If $\gamma=1$, then for every $0<\zeta<\min\{2,k-N\}$,
\[
 \sup_{0\le t\le S}\int
 \rho(t,x)\bigl(\langle x\rangle^\zeta+|\log\rho(t,x)|\bigr)\,dx
 \le C_{T,\zeta}.
\]
\end{proposition}

\begin{proof}
The two dissipation terms and the capillary energy satisfy
\[
 \begin{aligned}
 |\mathcal D u|^2-\eta(\Div u)^2
    &\ge (1-N\eta)|\mathcal D u|^2,\\
 \mathsf S(\nabla v):\nabla v&\ge m_v|\nabla v|^2,\\
 \rho|w|^2
    &=\frac{\alpha^2}{(\alpha-\tfrac12)^2}
                       |\nabla\rho^{\alpha-1/2}|^2 .
 \end{aligned}
\]
The first inequality follows from $(\Div u)^2\le N|\mathcal D u|^2$,
and the second is \eqref{neg:velocity-min}. For $\gamma>1$,
$H(\rho)=\rho^\gamma/(\gamma-1)\ge0$, so the two energy identities
directly give \eqref{ld:basic}.

Let $\gamma=1$. Set $W_\zeta=\langle x\rangle^\zeta$ and
$M_\zeta(t)=\int W_\zeta\rho(t)\,dx$. Since
$\rho_0\asymp\langle x\rangle^{-k}$ and $k>N+\zeta$, both
$M_\zeta(0)$ and $\int\rho_0|\log\rho_0|\,dx$ are finite.
The elementary inequality
$s\log s+W_\zeta s\ge-e^{-1-W_\zeta}$ gives
\begin{equation}\label{ld:negative-entropy}
 \int(\rho\log\rho)_-\,dx\le M_\zeta(t)+C_\zeta,
 \qquad C_\zeta=\int e^{-1-W_\zeta}\,dx<\infty .
\end{equation}
Write $K_u(t)=\tfrac12\int\rho(|u|^2+\eps^2|w|^2)\,dx$.
By \eqref{ld:physical-energy} and \eqref{ld:negative-entropy},
\[
 K_u(t)+\int(\rho\log\rho)_+\,dx\le C_0+M_\zeta(t).
\]
Since $|\nabla W_\zeta|^2\le\zeta^2 W_\zeta$, the continuity
equation gives
\[
 M_\zeta'(t)
 =\int\rho u\cdot\nabla W_\zeta\,dx
 \le K_u(t)+\frac{\zeta^2}{2}M_\zeta(t)
 \le C_0+\left(1+\frac{\zeta^2}{2}\right)M_\zeta(t).
\]
Gronwall's inequality bounds $M_\zeta$ on $[0,S]$. The preceding
two estimates then bound $\int\rho|\log\rho|\,dx$. Substituting this
bound into \eqref{ld:physical-energy} and \eqref{ld:effective-energy},
and using \eqref{ld:mass} for $\int\rho\,dx$, gives \eqref{ld:basic}
also at $\gamma=1$.
\end{proof}

\subsection{An integral estimate for the density maximum in dimension three}

\begin{proposition}[Density gradient and density maximum]
In dimensions $N=2,3$,
\begin{equation}\label{ld:weighted-hessian}
 \int_{Q_S}\rho^\alpha
 \bigl(|\nabla u|^2+|\nabla^2\rho^{\alpha-1}|^2\bigr)\,dx\,dt
 \le C_T .
\end{equation}
In dimension three, put $b_0=(3\alpha-2)/2$ and $\phi=\rho^{b_0}$.
Then
\begin{equation}\label{ld:homogeneous-time}
 \int_0^S\left(\|\nabla^2\phi(t)\|_2^2
       +\int\rho^{3\alpha-6}|\nabla\rho|^4\,dx\right)dt\le C_T
\end{equation}
and
\begin{equation}\label{ld:max-time}
 \int_0^S\|\rho(t)\|_\infty^{5\alpha-3}\,dt\le C_T .
\end{equation}
\end{proposition}

\begin{proof}
Since $\nabla w$ is symmetric and $\nabla v=\nabla u+c\nabla w$,
\[
 |\nabla v|^2+2|\mathcal D u|^2-|\nabla u|^2
       -\frac{c^2}{2}|\nabla w|^2
 =2\left|\mathcal D u+\frac c2\nabla w\right|^2\ge0 .
\]
Multiplying by $\rho^\alpha$ and using \eqref{ld:basic} gives
\eqref{ld:weighted-hessian}, since
$w=-(\alpha/\eta)\nabla\rho^{\alpha-1}$.

Now take $N=3$. To obtain the capillary estimate of
\cite[Proposition~4.3]{GHMZ}, write the quartic term in terms of $w$. At a fixed time let
\[
 J=\int\rho^{3\alpha-6}|\nabla\rho|^4\,dx
   =\alpha^{-4}\int\rho^{2-\alpha}|w|^4\,dx .
\]
The identity $\rho^{2-\alpha}w=\alpha\nabla\rho$ allows us to integrate by parts directly. Using
$|\Div(|w|^2w)|\le C|w|^2|\nabla w|$, we obtain
\begin{align*}
 \alpha^4 J
 &=\alpha\int\nabla\rho\cdot |w|^2w\,dx
   =-\alpha\int\rho\,\Div(|w|^2w)\,dx\\
 &\le C_\alpha
   \left(\int\rho^\alpha|\nabla w|^2\,dx\right)^{1/2}
   \left(\int\rho^{2-\alpha}|w|^4\,dx\right)^{1/2}.
\end{align*}
Hence $J\le C_\alpha\int\rho^\alpha|\nabla w|^2\,dx$.
The choice of $b_0$ gives
$\nabla\phi=(b_0/\alpha)\rho^{\alpha/2}w$. Differentiating once more,
\begin{equation}\label{ld:hessian-identity}
 \nabla^2\phi
 =\frac{b_0}{\alpha}\rho^{\alpha/2}\nabla w
  +\frac{b_0}{2\alpha}\rho^{1-\alpha/2}w\otimes w .
\end{equation}
The square of the $L^2$ norm of the second term is a constant multiple of $J$. Therefore
\begin{equation}\label{ld:homogeneous-pointwise}
 \|\nabla^2\phi\|_2^2+J
 \le C_\alpha\int\rho^\alpha|\nabla w|^2\,dx
 \le C_\alpha\int\rho^\alpha|\nabla^2\rho^{\alpha-1}|^2\,dx .
\end{equation}
Integrating in time and applying \eqref{ld:weighted-hessian} proves
\eqref{ld:homogeneous-time}.

Finally, the homogeneous Sobolev inequality in $\R^3$ gives
\begin{equation}\label{ld:sobolev}
 \sup_{0\le t\le S}\|\rho^{\alpha-1/2}(t)\|_6^2
 \le C\sup_{0\le t\le S}\|\nabla\rho^{\alpha-1/2}(t)\|_2^2\le C_T,
 \qquad
 \int_0^S\|\nabla\phi\|_6^2\,dt
 \le C\int_0^S\|\nabla^2\phi\|_2^2\,dt\le C_T .
\end{equation}
Here $\rho^{\alpha-1/2}$ vanishes at infinity, and the estimate for $\nabla\phi$ follows from
\eqref{app:homo-gradient-six}, because
$\int\phi^{1/b_0}\,dx=M$.

Let $Q_0=6\alpha-3=6(\alpha-\tfrac12)$ and $r_0=Q_0/b_0$.
Then $\int\phi^{r_0}\,dx=\int\rho^{Q_0}\,dx$ is uniformly bounded by \eqref{ld:sobolev}.
The Gagliardo--Nirenberg inequality gives
\[
 \|\phi\|_\infty
 \le C\|\nabla\phi\|_6^{6/(r_0+6)}
       \|\phi\|_{r_0}^{r_0/(r_0+6)} .
\]
Raise this inequality to the power $(r_0+6)/3$. Since
$b_0(r_0+6)/3=Q_0/3+2b_0=5\alpha-3$, we obtain
\[
 \|\rho(t)\|_\infty^{5\alpha-3}
 \le C\left(\int\rho(t)^{6\alpha-3}\,dx\right)^{1/3}
       \|\nabla\rho(t)^{(3\alpha-2)/2}\|_6^2 .
\]
Integrating in time gives \eqref{ld:max-time}. At the upper pressure endpoint
$\gamma=6\alpha-3$, this is exactly the power
$\gamma-\alpha$ needed in the velocity moment estimate.
\end{proof}
\subsection{Joint moments of the effective velocity and density gradient}

Use the exponent $p$ chosen for the joint flux, and retain the fixed positive number
$\lambda_0$ used there. Thus $Z=(v,\lambda_0w)$ and
\begin{equation}\label{ld:p-coercivity}
 \mathcal F(\nabla Z):\nabla(|Z|^{p-2}Z)
       \ge \delta_p |Z|^{p-2}|\nabla Z|^2 ,\qquad \delta_p>0 .
\end{equation}
Write
\[
 Y_p(t)=\int\rho|Z|^p dx,\qquad
 \mathcal D_p(t)=\int\rho^\alpha|Z|^{p-2}|\nabla Z|^2 dx .
\]
Initially $Y_p(0)\le M(\|v_0\|_\infty+
\lambda_0\|w_0\|_\infty)^p$. In particular, no global unweighted
$L^p$ norm of $w_0$ is needed. Multiply the augmented equation by
$|Z|^{p-2}Z$. The continuity equation converts the material derivative into $Y_p'/p$. The pressure acts only on the first $N$ components.
This yields the identity
\begin{equation}\label{ld:tested-pressure}
 \tfrac1p Y_p'+\int\rho^\alpha\mathcal F(\nabla Z):
                      \nabla(|Z|^{p-2}Z)\,dx
       =-\int |Z|^{p-2}v\cdot\nabla P(\rho)\,dx .
\end{equation}
Since $p>2$, $Z\mapsto |Z|^{p-2}Z$ is continuously differentiable at the origin and its derivative there vanishes. Away from zero,
\[
 \partial_j(|Z|^{p-2}Z)
  =|Z|^{p-2}\partial_jZ+
                (p-2)|Z|^{p-4}(Z\cdot\partial_j Z)Z .
\]
This proves $|\Div(|Z|^{p-2}v)|\le C_{N,p}|Z|^{p-2}|\nabla Z|$,
including its value at $Z=0$. Integrating the right-hand side of
\eqref{ld:tested-pressure} by parts and using Young's inequality with the factors
$\rho^{\alpha/2}|Z|^{(p-2)/2}|\nabla Z|$ and
$\rho^{\gamma-\alpha/2}|Z|^{(p-2)/2}$ gives
\begin{equation}\label{ld:Y-first}
 Y_p'+c_p\mathcal D_p\le C_p\int\rho^{2\gamma-\alpha}|Z|^{p-2}dx,
 \qquad c_p>0 .
\end{equation}

In the two-dimensional case, take $\chi\in C^\infty(\R)$ supported in $(1,\infty)$,
with $\chi=1$ on $[2,\infty)$ and $0\le\chi\le1$.
Let $h=\chi(\rho)\rho^{\alpha-1/2}$. Since $0<2\alpha-1<1$,
$\|h\|_2^2\le\int_{\rho>1}\rho^{2\alpha-1}dx\le M$.
The derivative of the cutoff contributes only on $1<\rho<2$;
there $\rho^{\alpha-1/2}|\chi'(\rho)||\nabla\rho|
\le C_\alpha|\nabla\rho^{\alpha-1/2}|$. Thus $h$ is bounded in $H^1$
by \eqref{ld:basic}. The two-dimensional embedding into each finite
$L^a$, $2\le a<\infty$, applied at
$a=m/(\alpha-1/2)>2$ gives
\begin{equation}\label{ld:2d-density-moment}
 \sup_{0\le t\le S}\int_{\rho>2}\rho^m dx\le C_{T,m},
             \qquad 1<m<\infty .
\end{equation}
Let $m=1+p(\gamma-(\alpha+1)/2)>1$. By H\"older's inequality and
\eqref{ld:2d-density-moment},
\begin{align*}
 \rho^{2\gamma-\alpha}|Z|^{p-2}
    &=(\rho|Z|^p)^{(p-2)/p}\rho^{2m/p},\\
 \int\rho^{2\gamma-\alpha}|Z|^{p-2}
    &\le Y_p^{1-2/p}
    \left(2^{m-1}M+\int_{\rho>2}\rho^m\right)^{2/p}
    \le C_T(1+Y_p).
\end{align*}
Multiplying \eqref{ld:Y-first} by $e^{-C_Tt}$ gives
\[
 e^{-C_Tt}(1+Y_p(t))
       +c_p\int_0^t e^{-C_Ts}\mathcal D_p(s)\,ds\le 1+Y_p(0).
\]
Consequently
\begin{equation}\label{ld:2d-Y-bound}
 \sup_{0\le t\le S}Y_p(t)+\int_0^S\mathcal D_p(t)dt\le C_T
          \qquad (N=2,\ \gamma\ge1).
\end{equation}

In dimension three impose
\begin{equation}\label{ld:gamma-range}
                    1\le\gamma\le6\alpha-3 .
\end{equation}
Here it is advantageous to leave the derivative on the pressure.
Indeed,
\begin{equation}\label{ld:pressure-direct}
 \nabla P(\rho)=\frac{\gamma}{\alpha}\rho^{1+\gamma-\alpha}w .
\end{equation}
The product in \eqref{ld:tested-pressure} now involves both $v$ and
$w$. Both already appear in $Z$, and
$2\lambda_0|v||w|\le |v|^2+\lambda_0^2|w|^2=|Z|^2$. Hence
\begin{equation}\label{ld:joint-Y}
 Y_p'+p\delta_p\mathcal D_p
  \le \frac{p\gamma}{2\alpha\lambda_0}
                          \|\rho\|_\infty^{\gamma-\alpha}Y_p .
\end{equation}
The power $\gamma-\alpha$ is positive and at most $5\alpha-3$.
Using $y^{\gamma-\alpha}\le 1+y^{5\alpha-3}$ for $y\ge0$ and
\eqref{ld:max-time}, we obtain
$\int_0^S\|\rho\|_\infty^{\gamma-\alpha}dt\le C_T$.
Apply the integrating factor
$\exp[-(p\gamma/(2\alpha\lambda_0))
\int_0^t\|\rho\|_\infty^{\gamma-\alpha}d\tau]$ in
\eqref{ld:joint-Y}. It lies between $e^{-C_T}$ and one, giving
\begin{equation}\label{ld:3d-Y-bound}
 \sup_{0\le t\le S}Y_p(t)+\int_0^S\mathcal D_p(t)dt\le C_T .
\end{equation}
At $\gamma=6\alpha-3$, the pressure uses exactly the full integrability from
\eqref{ld:max-time}; the above integrating factor still has a
uniform positive lower bound. At $\gamma=1$, only the internal energy argument changes. The same augmented moment estimate applies there.

\subsection{Upper bound for the density}

\begin{lemma}\label{ld:morrey-mass}
Let $0<\eta<1/N$, $\alpha=1-\eta$, and $p>\max(N,1/\eta)$.
Let $\rho$ be positive and continuous, with a local weak gradient,
$\int\rho=M<\infty$, and
$B=\|\alpha\rho^{1/p+\alpha-2}\nabla\rho\|_p<\infty$.
Then
\begin{equation}\label{ld:morrey-upper}
 \|\rho\|_\infty
 \le C_{N,\alpha,p}M^{(1-N/p)/(1-N\eta)}B^{N/(1-N\eta)} .
\end{equation}
\end{lemma}
\begin{proof}
Let $s_0=\eta-1/p$, $\Xi=\rho^{-s_0}$, and $\theta=1-N/p$.
The chain rule holds on every compact ball on which $\rho$ has positive upper and lower bounds. It gives
\[
 \nabla \Xi=-\frac{s_0}{\alpha}\rho^{1/p}w,\qquad
 K=\|\nabla \Xi\|_p=\frac{s_0}{\alpha}B.
\]
In the statement of the lemma, $w$ denotes $\alpha\rho^{\alpha-2}\nabla\rho$.
For any two distinct points $x,y$, take the ball centered at
$(x+y)/2$ with radius $2|x-y|$. After scaling it to the unit ball,
subtract the mean of $\Xi$ and use the Sobolev--Morrey inequality.
Undoing the scaling, bound both oscillations relative to this mean by
$C_{N,p}|x-y|^{1-N/p}\|\nabla \Xi\|_{L^p(B)}$. Hence
\begin{equation}\label{ld:negative-morrey}
        |\Xi(x)-\Xi(y)|\le C_{N,p}K |x-y|^\theta .
\end{equation}
Appendix~\ref{app:homogeneous} gives a line-integral proof. No integrability of the growth function $\Xi$ at infinity is involved here. Also $K>0$, since $K=0$ would make $\Xi$ constant on every ball and
$\rho$ a positive constant on all of $\R^N$, contradicting finite mass.

At a given point $x_0$ set $\Xi_*=\Xi(x_0)$ and
$l=(\Xi_*/(C_{N,p}K))^{1/\theta}$. Formula \eqref{ld:negative-morrey}
gives $\Xi\le2\Xi_*$ on $B_l(x_0)$ and therefore
$\rho\ge (2\Xi_*)^{-1/s_0}$ there. Integrating this lower bound on the
ball yields
\[
 M\ge |B_1|(C_{N,p}K)^{-N/\theta}2^{-1/s_0}
       \Xi_*^{N/\theta-1/s_0}
    = C_{N,p,\alpha} K^{-N/\theta}
                  \rho(x_0)^{1-Ns_0/\theta}.
\]
The power on the right is positive because
$\theta-Ns_0=1-N\eta>0$. Raising this inequality to
$\theta/(1-N\eta)$ gives \eqref{ld:morrey-upper} after taking the
supremum in $x_0$.
\end{proof}

In our choice of parameters $p>2/\eta-N>\max(N,1/\eta)$.
At each time $B\le\lambda_0^{-1}Y_p(t)^{1/p}$. Lemma
\ref{ld:morrey-mass}, \eqref{ld:2d-Y-bound} and \eqref{ld:3d-Y-bound}
now give a number $R$ such that
\begin{equation}\label{ld:final-upper}
                \sup_{0\le t\le S}\|\rho(t)\|_\infty\le R .
\end{equation}
In both dimensions we have obtained
\begin{equation}\label{ld:moment}
 \sup_{t\le S}\int\rho |Z|^p+\int_0^S\mathcal D_p(t)\,dt\le C_T .
\end{equation}

\section{Comparison of the density with its initial value}\label{pre:section}
All constants below are independent of the centre and of $S$.
Write
\begin{equation}\label{pre:moment}
 \sup_{t\le S}\int\rho(|v|^2+\lambda_0^2|w|^2)^{p/2}\le C_T,\qquad
 0<\rho\le R_T
\end{equation}
by \eqref{ld:moment} and \eqref{ld:final-upper}.

\subsection{Spatial oscillation on the diffusion scale}

Retain $f=\rho^{-\eta/2}$, $s_0=\eta-1/p$, $\theta=1-N/p$ and
write $\Xi=\rho^{-s_0}=f^{m_0}$, where $m_0=2s_0/\eta$. The upper
bound for the density gives a positive lower bound $f\ge m=R_T^{-\eta/2}$.
From \eqref{pre:moment} and the chain rule used above,
\begin{equation}\label{set:negative-gradient}
 \nabla \Xi=-\frac{s_0}{\alpha}\rho^{1/p} w,\qquad
          \sup_{0\le t\le S}\|\nabla \Xi(t)\|_p\le K_T .
\end{equation}
In particular \eqref{ld:negative-morrey} gives the uniform difference
estimate
\begin{equation}\label{rel:morrey}
         |\Xi(t,x)-\Xi(t,y)|\le C K_T |x-y|^\theta .
\end{equation}

Fix $(t_*,x_*)\in[0,S]\times\R^N$. In just this argument write
$f_*=f(t_*,x_*)$, $\rho_*=f_*^{-2/\eta}$, $\Xi_*=f_*^{m_0}$. A ball
of radius $r=\delta f_*$ has diffusion time
$r^2/f_*^2=\delta^2$ at its centre. On this ball, at every fixed time,
application of \eqref{rel:morrey} gives
\begin{equation}\label{rel:space-small}
 \frac{|\Xi(t,x)-\Xi(t,x_*)|}{\Xi_*}
       \le CK_T\delta^\theta f_*^{-\sigma},\qquad
 \sigma=m_0-\theta=1-\frac{2/\eta-N}{p}>0 .
\end{equation}
This is the first use of the stronger restriction $p>2/\eta-N$
beyond $p>1/\eta$. It ensures that at a centre with a very small density
the relative oscillation of $\Xi$ on the potentially very large ball
does not grow. Since $f_*^{-\sigma}\le m^{-\sigma}$, choose one
$0<\delta\le1$ for all centres and all $S$ so that the right-hand side
in \eqref{rel:space-small} is at most $1/16$.

\subsection{Change of the mean density in time}

Choose $\chi\in C_c^\infty(B_1)$ with $\chi\ge0$, $\int\chi=1$. Keep
$r=\delta f_*$ fixed as time varies and put
\[
 m_\chi(t)=\int_{B_1}\chi(y)\rho(t,x_*+ry)\,dy .
\]
Consider first times after $t_*$ and stop if $\Xi(t,x_*)/\Xi_*$ reaches
either endpoint of $[3/4,5/4]$. Up to and including the first such
time, \eqref{rel:space-small} gives $11/16\le \Xi/\Xi_*\le21/16$
throughout $B_r(x_*)$. Since
$\rho/\rho_*=(\Xi/\Xi_*)^{-1/s_0}$, the two densities on this ball are
comparable by constants depending only on $s_0$. Next,
$|u|=|v-cw|\le(1+c/\lambda_0)|Z|$, so that on the same ball
\[
 \left(\int_{B_r(x_*)}|u(t,x)|^p dx\right)^{1/p}
          \le C_T\rho_*^{-1/p}
\]
by \eqref{pre:moment}. The continuity equation and integration by
parts in $y$ give the exact formula
\[
 m_\chi'(t)=\frac1r\int_{B_1}\nabla\chi(y)\cdot
                          (\rho u)(t,x_*+ry)\,dy .
\]
The change of variables $x=x_*+ry$ gives
$\|u(t,x_*+r\cdot)\|_{L^p(B_1)}
=r^{-N/p}\|u(t)\|_{L^p(B_r(x_*))}$. H\"older's inequality thus gives
\[
 \frac{|m_\chi'(t)|}{\rho_*}
 \le C\|\nabla\chi\|_{p/(p-1)} r^{-1-N/p}
                      \|u(t)\|_{L^p(B_r(x_*))}
 \le C_T r^{-1-N/p}\rho_*^{-1/p}.
\]
An integration over at most $\delta^2$ units of time costs at most
\begin{equation}\label{rel:average}
 \frac{|m_\chi(t)-m_\chi(t_*)|}{\rho_*}
 \le C_T\delta^{1-N/p}f_*^{-1-N/p+2/(\eta p)}
 = C_T\delta^\theta f_*^{-\sigma}.
\end{equation}

We give the size of the change in $m_\chi$ that an exit would require.
At $t_*$ every point in the ball satisfies $15/16\le \Xi/\Xi_*\le17/16$.
If the centre reaches $3/4$, then $\Xi/\Xi_*\le13/16$ throughout the ball.
The function $x\mapsto x^{-1/s_0}$ is decreasing and $\chi$ has mass
one, so at this exit
\[
 \frac{m_\chi(t)-m_\chi(t_*)}{\rho_*}\ge
                 (13/16)^{-1/s_0}-(15/16)^{-1/s_0}>0 .
\]
If the centre reaches $5/4$, the whole ball satisfies $\Xi/\Xi_*\ge19/16$.
In that case
\[
 \frac{m_\chi(t_*)-m_\chi(t)}{\rho_*}\ge
                 (17/16)^{-1/s_0}-(19/16)^{-1/s_0}>0 .
\]
Let $b_{s_0}$ be the smaller of these two positive numbers. Reduce
$\delta$, still independently of the centre, until
$C_T\delta^\theta m^{-\sigma}<b_{s_0}/2$ in \eqref{rel:average}.
The continuity of $t\mapsto \Xi(t,x_*)$ rules out both exits before
$t_*+\delta^2$. Integrating $m_\chi'$ backwards in time gives exactly the
same argument on $[t_*-\delta^2,t_*]$. At either end of the existence
interval use the intersection with $[0,S]$. We have proved
\begin{equation}\label{rel:intrinsic-comparison}
 C^{-1}\rho_*\le\rho(t,x)\le C\rho_*\quad
 (|x-x_*|\le\delta f_*,\ |t-t_*|\le\delta^2,\ 0\le t\le S).
\end{equation}
Fix $x$ and $t>0$. Set $n=\lceil t/\delta^2\rceil$ and $t_j=jt/n$.
At this centre \eqref{rel:intrinsic-comparison} gives
\[
 C^{-n}\le\prod_{j=1}^n\frac{\rho(t_j,x)}{\rho(t_{j-1},x)}
        =\frac{\rho(t,x)}{\rho_0(x)}\le C^n,\qquad
 n\le\lceil T/\delta^2\rceil .
\]
In particular,
\begin{equation}\label{rel:rho-ratio}
 C_T^{-1}\rho_0(x)\le\rho(t,x)\le C_T\rho_0(x)
             \qquad (0\le t\le S,\ x\in\R^N).
\end{equation}
Since $a_0/A=1+\xi_0/A$ is bounded above and below, the diffusion
coefficient now satisfies
\[
 \frac{a(t,x)}{F(x)^2}
 =\left(\frac{\rho(t,x)}{\rho_0(x)}\right)^{-\eta}
     \left(1+\frac{\xi_0(x)}{F(x)^2}\right)
 \in[c_T,C_T].
\]

\section{Unweighted bounds for the velocity and the density gradient}
\label{physical:section}

Keep $Z=(v,\lambda_0w)$, $u=v-cw$, and let $p$ be the single exponent
of \eqref{main:p-choice}. We shall prove
\begin{equation}\label{vel:goal}
 \sup_{0<t\le S}\big(\|Z(t)\|_\infty+
                  \sqrt t\,\|F\nabla Z(t)\|_\infty\big)\le C_T .
\end{equation}
The constants below are uniform for $S<\min\{T,T_*\}$.

\subsection{The two forms of the equation}
For $Z=(z_1,z_2)$ define
\[
 u(Z)=z_1-(c/\lambda_0)z_2,\qquad w(Z)=z_2/\lambda_0,\qquad
 C(a)Z=\big(-\tfrac{\gamma}{\alpha}\rho^{\gamma-\alpha}w(Z),0\big).
\]

Since $\gamma>\alpha$ and $\rho\le C_T$, we have $\sup_{Q_S}|C(a)|\le C_T$.
The componentwise product rule gives
\begin{align*}
 \rho^{-1}\Div(\rho^\alpha\mathcal F(\nabla Z))
   &=a\Div\mathcal F(\nabla Z)+\mathcal F(\nabla Z)w,\\
 \Div(a\mathcal F(\nabla Z))
   &=a\Div\mathcal F(\nabla Z)+\mathcal F(\nabla Z)\nabla a,\qquad
 w-\nabla a=w/\alpha .
\end{align*}
Therefore
\begin{align}
 Z_t-a\Div\mathcal F(\nabla Z)
   &=-u\cdot\nabla Z+\mathcal F(\nabla Z)w+C(a)Z,\label{vel:nondiv}\\
 Z_t-\Div(a\mathcal F(\nabla Z))
   &=-u\cdot\nabla Z+\alpha^{-1}\mathcal F(\nabla Z)w+C(a)Z .
 \label{grad:augmented-div}
\end{align}
The first form is used for interior estimates, and the second form is used for the localized $p$-th power test.

\subsection{A time-integrable estimate for the drift term}
Fix $0<t\le S$. Choose $0<c_T\le1/2$ such that $c_T\sqrt T(1+\|\nabla F\|_\infty)\le1/16$, and set
\[
 h=c_T\sqrt t,\qquad r_x=hF(x).
\]

For $|x-y|\le2r_x$, \eqref{rel:rho-ratio} and the Lipschitz bound on $F$
give, for all $0\le s\le S$,
\begin{align}
 \tfrac78F(x)\le F(y)\le\tfrac98F(x),\qquad
 cF(x)^2\le a(s,y)\le CF(x)^2 .\label{vel:radius}
\end{align}
Let $x_*$ be a centre, $F_*=F(x_*)$ and $Q_R=(-R^2,0)\times B_R$.
On $Q_1$ write
\begin{align}
 s=t+h^2\sigma,\quad x=x_*+hF_*y,\qquad
 b=\frac{a(s,x)}{F_*^2},\quad
 (X,U_*,W_*)=\frac{h}{F_*}(Z,u,w)(s,x).
 \label{vel:scales}
\end{align}
The physical cylinder lies in $(0,t]\times\R^N$, since $h^2\le t/4$.
The estimate $\rho(s,x)\ge c_T F_*^{-2/\eta}$ on this cylinder gives
\begin{align}
 \int_{B_1}|X(\sigma,y)|^p\,dy
 &=h^{p-N}F_*^{-p-N}\int_{B_{r_{x_*}}(x_*)}|Z(s,x)|^p\,dx\notag\\
 &\le C_T h^{p-N}F_*^{\,2/\eta-N-p}\int\rho(s)|Z(s)|^p
 \le C_T h^{p-N} .\label{vel:scaled-moment}
\end{align}
Here $2/\eta-N-p<0$ and $\inf F>0$. By linearity of $u(Z),w(Z)$,
\begin{equation}\label{vel:normalized}
 \|X,U_*,W_*\|_{L^\infty_\sigma L^p_y(Q_1)}\le C_T h^{1-N/p}.
\end{equation}
Also
\[
 c_T'\le b\le C_T',\qquad
 \nabla_y b=\frac h{F_*}\nabla_x a=-\frac{\eta}{\alpha}W_*,
 \qquad \sup_\sigma[b(\sigma)]_{C^{1-N/p}(B_1)}\le C_T .
\]
In the new variables $\partial_\sigma X=(h^3/F_*)\partial_s Z$,
$\nabla_yX=h^2\nabla_xZ$, and
\begin{equation}\label{velocity:unit}
 X_\sigma-b\Div_y\mathcal F(\nabla_yX)
 =-U_*\cdot\nabla_yX+\mathcal F(\nabla_yX)W_*+h^2 C(a)X .
\end{equation}
The first-order matrices $B_j$ in this system satisfy
\[
 \sum_j\|B_j\|_{L^\infty_\sigma L^p_y}
       \le C\|U_*,W_*\|_{L^\infty_\sigma L^p_y}\le C_T,\qquad
 \|h^2 C(a)X\|_{L^\infty_\sigma L^p_y}\le C_T h^{1-N/p}.
\]
The ellipticity bound \eqref{neg:elliptic} holds for this $\lambda_0$.
Lemma~\ref{int:lame-local-lemma}
applies to \eqref{velocity:unit} with constants independent of $h,F_*$.
At its centre $|X(0,0)|\le C_T h^{1-N/p}$. Thus
\begin{align}
 \|(u,w)(s)/F\|_\infty&\le C_Ts^{-N/(2p)},\qquad 0<s\le S,\label{uw:rough-drift}\\
 \int_0^t\!\big(\|u/\sqrt a\|_\infty^2+\|w/\sqrt a\|_\infty^2\big)\,ds
 &\le C_T\,\frac{t^{\,1-N/p}}{1-N/p}.
 \label{vel:drift-int}
\end{align}
For the first line apply the construction at each target $s$.
The power $F_*^{-p}$ in \eqref{vel:scaled-moment} comes from the
amplitude $hZ/F_*$. A bound on $Z$ itself requires a second integral
estimate.

\subsection{Testing on balls with fixed radius during integration}
Fix $t$ and $r_x=hF(x)$ as above. Let $\chi\in C_c^\infty(B_2)$,
$\chi|_{B_1}=1$, $0\le\chi\le1$, and put
\begin{align*}
 \chi_x(y)&=\chi((y-x)/r_x),&
 J_x(s)&=r_x^{-N}\int\chi_x^2|Z(s)|^p,\\
 \Phi&=|Z|^{p-2}Z,&
 K_x(s)&=\int\chi_x^2a|Z|^{p-2}|\nabla Z|^2 .
\end{align*}
Since $r_x$ depends on the target $t$, it stays fixed for $0\le s\le t$.
The exact test of \eqref{grad:augmented-div} is
\begin{equation}\label{vel:four-terms}
 \begin{aligned}
 \tfrac1p r_x^N J_x'+\int\chi_x^2 a\mathcal F(\nabla Z):\nabla\Phi
      &=I_1+I_2+I_3+I_4,\\
 I_1&=-\int\chi_x^2(u\cdot\nabla Z)\cdot\Phi,\\
 I_2&=\alpha^{-1}\int\chi_x^2(\mathcal F(\nabla Z)w)\cdot\Phi,\\
 I_3&=-2\int a\chi_x\mathcal F(\nabla Z):(\Phi\otimes\nabla\chi_x),\\
 I_4&=\int\chi_x^2(C(a)Z)\cdot\Phi .
 \end{aligned}
\end{equation}
The second term on the left is at least $\delta_p K_x$ by
\eqref{mom:coercivity}. In $I_1,I_2,I_3$ take the common factor
$\chi_x\sqrt a\,|Z|^{(p-2)/2}|\nabla Z|$ in $L^2$. Young's inequality
and \eqref{vel:radius} give
\begin{align*}
 |I_1|&\le\epsilon K_x+C_\epsilon\int\chi_x^2|u|^2a^{-1}|Z|^p,\\
 |I_2|&\le\epsilon K_x+C_\epsilon\int\chi_x^2|w|^2a^{-1}|Z|^p,\\
 |I_3|&\le\epsilon K_x+C_\epsilon\int a|\nabla\chi_x|^2|Z|^p
       \le\epsilon K_x+C_{T,\epsilon}h^{-2}\int_{B_{2r_x}(x)}|Z|^p,\\
 |I_4|&\le C_T r_x^N J_x .
\end{align*}
With $\epsilon=\delta_p/8$ this yields
\begin{equation}\label{vel:mean-ode}
 J_x'(s)+\frac{p\delta_p}{2r_x^N}K_x(s)
 \le C_T(1+s^{-N/p}+h^{-2})
              r_x^{-N}\int_{B_{2r_x}(x)}|Z(s)|^p .
\end{equation}
The term $s^{-N/p}$ is integrable by \eqref{vel:drift-int}; the
cutoff term costs $th^{-2}=c_T^{-2}$.

For the outer ball choose a maximal $r_x/2$-separated set
$\{y_j\}_{j=1}^J\subset B_{2r_x}(x)$. Then
\begin{align*}
 \bigcup_{j=1}^J B_{r_x/2}(y_j)&\supset B_{2r_x}(x),&
 J\,|B_{r_x/4}|&\le |B_{9r_x/4}|,\\
 \tfrac78 r_x\le r_{y_j}\le\tfrac98r_x,\qquad
 B_{r_x/2}(y_j)&\subset\{\chi_{y_j}=1\},&
 J&\le 9^N .
\end{align*}
Hence, writing $\mathcal M_t(s)=\sup_y J_y(s)$, we have
\begin{align*}
 r_x^{-N}\int_{B_{2r_x}(x)}|Z(s)|^p
 &\le\sum_{j=1}^J(r_{y_j}/r_x)^N J_{y_j}(s)\le C_N\mathcal M_t(s),\\
 \mathcal M_t(s)
 &\le |B_2|\|Z_0\|_\infty^p+
             C_T\int_0^s(1+\tau^{-N/p}+h^{-2})\mathcal M_t(\tau)\,d\tau .
\end{align*}
For fixed $s$, $x\mapsto J_x(s)$ is continuous by the substitution
$y=x+r_x z$. Local existence bounds $\mathcal M_t$ on $[0,t]$.
Gronwall and \eqref{vel:mean-ode} now give
\begin{align}
 \sup_{0\le s\le t}\sup_x r_x^{-N}
            \int_{B_{r_x}(x)} |Z(s)|^p &\le C_T\|Z_0\|_\infty^p,
 \label{loc:uniform-average}\\
 \sup_x r_x^{-N}\int_0^t K_x(s)\,ds &\le C_T\|Z_0\|_\infty^p .
 \label{vel:mean-diss}
\end{align}
Both estimates hold for every target $0<t\le S$.

\subsection{Point evaluation in physical units}
Set $V(\sigma,y)=Z(t+h^2\sigma,x_*+hF_*y)$. Direct differentiation gives
\[
 \partial_\sigma V=h^2 Z_s,\qquad
 \nabla_yV=hF_*\nabla_x Z,\qquad
 b\,\Div_y\mathcal F(\nabla_yV)=h^2a\,\Div_x\mathcal F(\nabla_xZ).
\]
Thus $V$ satisfies \eqref{velocity:unit} with the same
$b,U_*,W_*,C(a)$ and with $X$ replaced by $V$. The new data estimate
is precisely \eqref{loc:uniform-average}:
\begin{align*}
 \|V\|_{L^\infty_\sigma L^p_y(Q_1)}^p
   &= (hF_*)^{-N}\sup_{t-h^2<s<t}\int_{B_{hF_*}(x_*)}|Z(s)|^p
     \le C_T\|Z_0\|_\infty^p,\\
 \|h^2C(a)V\|_{L^\infty_\sigma L^p_y(Q_1)}
   &\le C_T\|V\|_{L^\infty_\sigma L^p_y(Q_1)} .
\end{align*}
The interior estimate can also be written on the physical cylinder.
For this calculation write $r=hF_*$,
$I_\theta=(t-\theta^2h^2,t)$, $B_\theta^*=B_{\theta r}(x_*)$, and let
\begin{align*}
 [K]_{q,p;\theta}
   &=\left(h^{-2}\int_{I_\theta}
          \left(r^{-N}\int_{B_\theta^*}|K(s,x)|^p\,dx\right)^{q/p}
             ds\right)^{1/q},\\
 [K]_{\infty,p;\theta}
   &=\sup_{s\in I_\theta}
          \left(r^{-N}\int_{B_\theta^*}|K(s,x)|^p\,dx\right)^{1/p}.
\end{align*}
The factors $h^{-2}$ and $r^{-N}$ are precisely the two Jacobians.
For example, for finite $q$,
\[
 \|\partial_\sigma V\|_{q,p;Q_\theta}=h^2[Z_s]_{q,p;\theta},
 \qquad \|D_y^2 V\|_{q,p;Q_\theta}=r^2[D_x^2 Z]_{q,p;\theta}.
\]
Fix $q\ge p$ with $2/q+N/p<1$. The cutoff estimate
\eqref{int:nesting} of Appendix~\ref{sec:parabolic-appendix} yields
\begin{equation}\label{vel:physical-cylinder}
 \begin{aligned}
 &[Z]_{q,p;2/3}+h^2[Z_s]_{q,p;2/3}
    +r[\nabla Z]_{q,p;2/3}+r^2[D^2 Z]_{q,p;2/3}\\
 &\hspace{12mm}\le C_T\big([Z]_{\infty,p;1}
                         +h^2[C(a)Z]_{\infty,p;1}\big).
 \end{aligned}
\end{equation}
For point evaluation the heat-kernel factor in that appendix has norm
\[
 \left(\int_0^1 \sigma^{-q'(1/2+N/(2p))}\,d\sigma\right)^{1/q'}
 =\big(1-q'(1/2+N/(2p))\big)^{-1/q'},\quad q'=\frac q{q-1}.
\]
Thus the same right side controls $|Z(t,x_*)|+r|\nabla Z(t,x_*)|$.
For the outer integral the two available estimates are
\begin{align*}
 [Z]_{\infty,p;1}^p
 &\le C_T h^{-N}F_*^{\,2/\eta-N}
          \sup_{s\in I_1}\int\rho(s)|Z(s)|^p
                   &&\text{by density comparison},\\
 [Z]_{\infty,p;1}^p
 &\le C_T\|Z_0\|_\infty^p &&\text{by \eqref{loc:uniform-average}} .
\end{align*}
The second estimate is uniform as $F_*\to\infty$.

The representative on the upper time face is obtained by continuity.
Taking the supremum over the centres gives
\begin{align}
 \sup_{0<t\le S}\sqrt t\,\|F\nabla Z(t)\|_\infty
       +\sup_{0\le t\le S}\|Z(t)\|_\infty &\le C_T,\label{uw:layer-bound}\\
 \sup_{0\le t\le S}
  (\|u\|_\infty+\|v\|_\infty+\|\nabla\rho^{\alpha-1}\|_\infty)
       &\le C_T.\label{grad:target}
\end{align}
In the second line $w=-(\alpha/\eta)\nabla\rho^{\alpha-1}$
and $u=v-cw$.

\subsection{The exterior limit on shrinking time intervals}
The same estimates retain the spatial decay of $Z_0$. For $0\le\tau\le1$ set
\[
 M_R(\tau)=\sup_{\substack{0<t\le S\\ |x|\ge R}}J_x(t\tau),
 \qquad k_R=\sup_{|x|\ge R}|Z_0(x)|^p ,
\]
using the radius belonging to each target $t$. Since $Z_0\in C_0$,
$k_R\downarrow0$. For $|x|\ge R$ large, \eqref{main:profile} gives
\[
 |y|\ge|x|-2c_T\sqrt T F(x)\ge |x|/2\quad(y\in B_{2r_x}(x)).
\]
Consequently \eqref{vel:mean-ode} and the same covering give
\begin{equation}\label{vel:exterior-volterra}
 M_R(\tau)\le C k_{R/2}
   +C_T\int_0^\tau(1+\sigma^{-N/p})M_{R/2}(\sigma)\,d\sigma .
\end{equation}
Indeed $t[1+(t\sigma)^{-N/p}+h^{-2}]\le C_T(1+\sigma^{-N/p})$.
The suprema are measurable by continuity in $x,t>0$. By
\eqref{loc:uniform-average} (or the bound for $\mathcal M_t$),
$M_R\le C_T$. Monotone decrease in $R$ and dominated convergence give
\[
 M_\infty(\tau)\le C_T\int_0^\tau(1+\sigma^{-N/p})M_\infty(\sigma)\,d\sigma,
 \qquad M_\infty=0 .
\]
A second use of \eqref{vel:exterior-volterra}, with upper integration
limit one, yields $\sup_{\tau\le1}M_R(\tau)\to0$. Evaluating the last
interior bound at $|x_*|\ge R$ now proves
\begin{equation}\label{vel:exterior}
 \lim_{R\to\infty}\sup_{\substack{0<t\le S\\|x|\ge R}}
 \big(|Z(t,x)|+\sqrt t\,F(x)|\nabla Z(t,x)|\big)=0 .
\end{equation}

\begin{corollary}[Persistence of the leading density profile]\label{vel:tailratio}
For $0\le s\le t\le S$ one has
\begin{equation}\label{vel:lograte}
 \left|\log\frac{\rho(t,x)}{\rho(s,x)}\right|
 \le C_T\left(\frac{\sqrt t-\sqrt s}{F(x)}
                          +\frac{t-s}{F(x)^2}\right).
\end{equation}
In particular, for data \eqref{main:data},
\[
 \lim_{R\to\infty}\sup_{\substack{0\le t\le S\\ |x|\ge R}}
       F(x)\left|\frac{\rho(t,x)}{\Omega(x)}-1\right|=0 .
\]
\end{corollary}
\begin{proof}
For $\rho>0$ the continuity equation and $w=\alpha a\nabla\log\rho$
give
\[
 \partial_t\log\rho=-\Div u-\frac{u\cdot w}{\alpha a}.
\]
By \eqref{vel:radius}, \eqref{uw:layer-bound} and $u=v-cw$ the two
terms at time $\tau>0$ are bounded by
$C_T/(\sqrt\tau\,F(x))$ and $C_T/F(x)^2$. Integrating in $\tau$
gives \eqref{vel:lograte}, including $s=0$ by the local trace.
For the sharper exterior limit set
\[
 \omega(R)=\sup_{\substack{0<\tau\le S\\|x|\ge R}}
       \big(|Z(\tau,x)|+\sqrt\tau\,F(x)|\nabla Z(\tau,x)|\big).
\]
Keeping this factor in the two integrals gives
\begin{align*}
 F(x)\left|\log\frac{\rho(t,x)}{\rho_0(x)}\right|
 &\le C_T\left(\sqrt t\,\omega(R)
             +\frac{t}{F(x)}\omega(R)^2\right)\qquad(|x|\ge R),\\
 F(x)\left|\log\frac{\rho_0(x)}{\Omega(x)}\right|
 &=\frac{F(x)}{\eta}
       \left|\log\!\left(1+\frac{\xi_0(x)}{F(x)^2}\right)\right|
       \le C\frac{|\xi_0(x)|}{F(x)} .
\end{align*}
Now $\omega(R)\to0$ by \eqref{vel:exterior}, $F(x)\to\infty$,
and $\xi_0$ is bounded. On the bounded range of
$h=\log(\rho/\Omega)$, $|e^h-1|\le C_T|h|$, as required.
\end{proof}

\section{Unweighted higher-order estimates and continuation}\label{sc:section}

\subsection{The equations for the perturbations}\label{aff:energy}
Let $0<S<\min(T,T_*)$. Write $A=F^2$, $W=w_\Omega$, $G=G_\Omega$ and set
\begin{equation}\label{aff:variables}
 \begin{aligned}
 &Z_b=(cW,\lambda_0 W),\quad J=(G,0),\quad \bar Z=Z_b+tJ,
                  \quad V=Z-\bar Z,\quad g=a/A-1,\\
 &\delta w=w-W=V_2/\lambda_0,\qquad
       \delta u=u-tG=V_1-cV_2/\lambda_0 .
 \end{aligned}
\end{equation}
By \eqref{rel:rho-ratio} and \eqref{uw:layer-bound},
\begin{equation}\label{aff:coeff-low}
 c_TF^2\le a\le C_TF^2,\qquad
 \|g,V,u,w,\nabla a\|_\infty\le C_T .
\end{equation}
The two scalar identities follow by differentiating $a=A(1+g)$.
Indeed,
\[
 A\nabla g=\nabla a-(1+g)\nabla A,qquad
 A g_t=\eta a\Div u-u\cdot\nabla a .
\]
Substituting $\nabla a=-(\eta/\alpha)w$ and
$\nabla A=-(\eta/\alpha)W$ gives
\begin{equation}\label{aff:scalar}
 \nabla g=-\frac{\eta}{\alpha A}(\delta w-gW),\qquad
 g_t=\eta(1+g)\Div u+\frac{\eta}{\alpha A}u\cdot w .
\end{equation}

Write $LP=\Div\mathcal F(\nabla P)$ and
$\mathcal B(Z)\nabla P=-u\cdot\nabla P+\mathcal F(\nabla P)w$.
At $Z_b$ one has $u(Z_b)=0$, $w(Z_b)=W$ and
$\nabla W=(\nabla W)^{\mathsf T}$. By \eqref{mom:flux} and $cd=\eps^2$,
\[
 \mathcal F(\nabla Z_b)=(\eps^2\mathsf T(\nabla W),0).
\]
Thus the second component of $A LZ_b+\mathcal B(Z_b)\nabla Z_b+C(A)Z_b$
vanishes. Its first component equals
\begin{align*}
 &\eps^2\big\{A\Div\mathsf T(\nabla W)+\mathsf T(\nabla W)W\big\}
                    -\frac{\gamma}{\alpha}\Omega^{\gamma-\alpha}W\\
 &\qquad=\eps^2\nabla\big(\alpha A\Div W+|W|^2/2\big)
                 -\gamma\Omega^{\gamma-1}\nabla\log\Omega=G ,
\end{align*}
by \eqref{mom:capillarity}. Since $w(J)=0$, we also have $C(A)J=0$.
In particular, the constant term in
\[
 E_b:=AL\bar Z+\mathcal B(\bar Z)\nabla\bar Z+C(A)\bar Z-\partial_t\bar Z
\]
vanishes. The terms of degree one and two in $t$ give
\begin{equation}\label{aff:residual}
 E_b=t\{ALJ+\mathcal B(Z_b)\nabla J+\mathcal B(J)\nabla Z_b\}
                            +t^2\mathcal B(J)\nabla J .
\end{equation}
For $r=\langle x\rangle$ and $\ell=k\eta<1$, \eqref{aff:orders} gives
\begin{align}
 |\nabla^j G|&\le C_j(r^{-1-k(\gamma-1)-j}+r^{2\ell-3-j}),
       &|\nabla^{j+2}W|&\le C_jr^{\ell-3-j},\label{aff:profile-acc}\\
 |\nabla^j E_b|&\le C_{j,T}(r^{\ell-3-j}+r^{-3-j}),
       &\sup_{0\le t\le T}\|E_b(t)\|_{H^j}&\le C_{j,T} .\label{aff:resnorm}
\end{align}
For example, $|ALJ|\le C r^\ell r^{-3}$,
$|W||\nabla G|+|G||\nabla W|\le C r^{\ell-3}$, and
$|G||\nabla G|\le C r^{-3}$. Each additional spatial derivative
lowers these powers by one. The squared tail integral is bounded by
\[
 C_{j,T}\int_1^\infty
          \big(s^{N-1+2(\ell-3-j)}+s^{N-1-2(3+j)}\big)\,ds<\infty ,
 \qquad j\ge0 .
\]
In particular the forcing $E_b$ is square integrable even at
$\gamma=1$, where the pressure term in $G$ can have a $|x|^{-1}$ tail.

Subtracting the reference field in \eqref{vel:nondiv} yields
\begin{align}
 V_t&=aLV+\mathcal B(Z)\nabla V+H+E_b,\label{aff:nondiv}\\
 H&=gAL\bar Z+\mathcal B(V)\nabla\bar Z+(C(a)-C(A))\bar Z+C(a)V .
 \label{aff:H}
\end{align}
For the energy test we use $w-\nabla a=w/\alpha$, so that
\begin{equation}\label{aff:eq}
 V_t-\Div(a\mathcal F(\nabla V))=S_V,\qquad
 S_V=-u\cdot\nabla V+\alpha^{-1}\mathcal F(\nabla V)w+H+E_b .
\end{equation}
For the derivative of $H$, put $M=AL\bar Z$, $Q=C(A)\bar Z$ and
$\Phi(s)=(1+s)^{-(\gamma-\alpha)/\eta}$. Equation \eqref{aff:H} becomes
\[
 H=gM+\mathcal B(V)\nabla\bar Z+(\Phi(g)-1)Q+\Phi(g)C(A)V .
\]
By \eqref{aff:orders} all of $M,Q,C(A),\nabla\bar Z$ are bounded in
$W^{1,\infty}$ uniformly on $[0,T]$. For instance,
$|M|\le C_T(r^{2\ell-3}+r^{\ell-3})$ and
$|\nabla M|\le C_T(r^{2\ell-4}+r^{\ell-4})$.
One differentiation gives
\begin{align*}
 \partial_i H={}& M\partial_i g+g\partial_i M
      +\mathcal B(\partial_i V)\nabla\bar Z
      +\mathcal B(V)\nabla\partial_i\bar Z\\
 &+\Phi'(g)(\partial_i g)\big(Q+C(A)V\big)+(\Phi(g)-1)\partial_i Q\\
 &+\Phi(g)\big((\partial_i C(A))V+C(A)\partial_i V\big).
\end{align*}
Here $1+g$ stays in a compact subinterval of $(0,\infty)$, so
$|\Phi(g)-1|\le C_T|g|$ and $|\Phi(g)|+|\Phi'(g)|\le C_T$.
Using $|\nabla g|\le C_T(|g|+|V|)$ from \eqref{aff:scalar} and
$\|V\|_\infty\le C_T$, we obtain
\begin{equation}\label{aff:Hnorm}
 |H|\le C_T(|g|+|V|),\qquad
 |\nabla H|\le C_T(|g|+|V|+|\nabla V|).
\end{equation}

\subsection{First and second derivatives}
We use the order of differentiation in
Gu, Huang, Meng and Zhou~\cite[Section~6]{GHMZ}. For $0\le j\le2$ set
\[
 e_j=\|g\|_2^2+\sum_{|\mu|\le j}\|\partial^\mu V\|_2^2,\qquad
 \mathscr D_j=\sum_{|\mu|\le j}\|F\nabla\partial^\mu V\|_2^2 .
\]
Write $P_i=\partial_iV$, $P_{ij}=\partial_i\partial_jV$ and
$a_i=\partial_i a$. All integrals below are over $\R^N$.
Put $\kappa_F=c\kappa_N-\lambda_0>0$. By
$\mathcal F(M):M\ge\kappa_F|M|^2$ and \eqref{aff:coeff-low} there exists
$\theta_T>0$, independent of $S$, such that for every test field $P$,
\begin{equation}\label{high:form-lower}
 \int a\mathcal F(\nabla P):\nabla P\ge\theta_T\|F\nabla P\|_2^2,
 \qquad \|F^{-1}\|_\infty<\infty .
\end{equation}

\begin{proposition}[First derivative estimate]\label{high:first}
For every $0\le t\le S$,
\[
 e_1(t)+\int_0^t\mathscr D_1(s)\,ds\le C_T(1+e_1(0)).
\]
\end{proposition}
\begin{proof}
Substituting $u=tG+\delta u$ and $w=W+\delta w$ in \eqref{aff:scalar} gives
\begin{align*}
 g_t={}&\eta(1+g)(\Div\delta u+t\Div G)\\
 &+\frac{\eta}{\alpha A}
       (\delta u\cdot w+tG\cdot\delta w+tG\cdot W).
\end{align*}
Here $|\Div G|+A^{-1}|G\cdot W|\le C\langle x\rangle^{-2}$,
which belongs to $L^2$ for $N=2,3$. Since $\delta u,\delta w$ are
linear combinations of the two blocks of $V$,
\begin{align}
 \|g_t\|_2
 &\le C_T\big(1+\|\nabla V\|_2+\|V\|_2\big),\notag\\
 \|S_V\|_2
 &\le \big(\|u\|_\infty+C\|w\|_\infty\big)\|\nabla V\|_2
                    +\|H\|_2+\|E_b\|_2\notag\\
 &\le C_T\big(1+\|\nabla V\|_2+\|g\|_2+\|V\|_2\big)
 \label{high:scalar-source}
\end{align}
by \eqref{aff:Hnorm} and \eqref{aff:resnorm}.
Testing the two equations by $V$ and $g$, respectively, gives
\[
 \frac12e_0'+\int a\mathcal F(\nabla V):\nabla V
                 =\int S_V\cdot V+\int g_tg .
\]
By \eqref{high:scalar-source},
\[
 \left|\int (S_V\cdot V+g_tg)\right|
   \le C_T(1+e_0^{1/2}+\|\nabla V\|_2)e_0^{1/2}
   \le \tfrac12\theta_T\|F\nabla V\|_2^2+C_T(1+e_0).
\]
Here $\|\nabla V\|_2\le\|F^{-1}\|_\infty\|F\nabla V\|_2$.

Next differentiate \eqref{aff:eq} in $x_i$. Since $\mathcal F$ is linear
with constant coefficients,
\[
 (P_i)_t-\Div(a\mathcal F(\nabla P_i))
       =\Div\big(a_i\mathcal F(\nabla V)\big)+\partial_iS_V .
\]
Integration against $P_i$ yields
\begin{align*}
 \tfrac12(\|P_i\|_2^2)' +\int a\mathcal F(\nabla P_i):\nabla P_i
   &=-\int a_i\mathcal F(\nabla V):\nabla P_i
                                      -\int S_V\cdot\partial_iP_i,\\
 \left|\int a_i\mathcal F(\nabla V):\nabla P_i
                         +\int S_V\cdot\partial_iP_i\right|
   &\le \big(C\|a_i\|_\infty\|\nabla V\|_2+\|S_V\|_2\big)
                      \|F^{-1}\|_\infty\|F\nabla P_i\|_2\\
   &\le \tfrac12\theta_T\|F\nabla P_i\|_2^2+C_T(1+e_1).
\end{align*}
Here $a_i=-(\eta/\alpha)w_i$. Summing over $i$ and adding the
zeroth-order estimate gives
\begin{equation}\label{high:first-differential}
 e_1'+\theta_T\mathscr D_1\le C_T(1+e_1).
\end{equation}
Multiplication by $e^{-C_Tt}$ and integration from $0$ to $t$ prove
the assertion.
\end{proof}

\begin{proposition}[Second derivative estimate]\label{high:second}
Write $e=e_2$. The solution satisfies
\begin{equation}\label{aff:global}
 \sup_{0\le t\le S}e(t)+\int_0^S\mathscr D_2(t)\,dt\le C_T .
\end{equation}
\end{proposition}
\begin{proof}
For $P_\mu=\partial^\mu V$ set
$J_\mu=\partial^\mu(a\mathcal F(\nabla V))-a\mathcal F(\nabla P_\mu)$.
The product rule gives
\begin{equation}\label{aff:comm-form}
 J_{e_i+e_j}=a_i\mathcal F(\nabla P_j)+a_j\mathcal F(\nabla P_i)
                                 +a_{ij}\mathcal F(\nabla V).
\end{equation}
The first two terms cost $C_T|D^2V|$. For the third, differentiate
$a_i=-(\eta/\alpha)(W_i+(V_2)_i/\lambda_0)$ to obtain
\begin{align*}
 |a_{ij}\mathcal F(\nabla V)|
  &\le C\big(|\partial_j W_i|+|\partial_j(V_2)_i|\big)|\nabla V|\\
  &\le C\big(\|\nabla W\|_\infty|\nabla V|+|\nabla V|^2\big).
\end{align*}
For the differentiated source in the equation for $P_{ij}$ use
$\partial_{ij}S_V=\partial_i(\partial_jS_V)$. In particular
\begin{align}
 \partial_j S_V
  ={}&-u\cdot\nabla P_j+\alpha^{-1}\mathcal F(\nabla P_j)w
       -(\partial_j u)\cdot\nabla V
       +\alpha^{-1}\mathcal F(\nabla V)\partial_j w\notag\\
    &+\partial_j H+\partial_j E_b .\label{high:source-differentiated}
\end{align}
The first two terms are bounded by $C_T|D^2V|$. For the next two use
\[
 \partial_j u=t\partial_jG+(P_j)_1-(c/\lambda_0)(P_j)_2,\qquad
 \partial_j w=\partial_jW+\lambda_0^{-1}(P_j)_2 .
\]
Consequently
\begin{align*}
 |(\partial_j u)\cdot\nabla V|
      +|\mathcal F(\nabla V)\partial_j w|
 \le C_T\big((|\nabla G|+|\nabla W|)|\nabla V|+|\nabla V|^2\big).
\end{align*}
Using \eqref{aff:Hnorm} for $\partial_jH$ yields
\begin{equation}\label{aff:J-bound}
 |J_{e_i+e_j}|+|\nabla S_V|\le C_T\big(|D^2V|+|\nabla V|+|\nabla V|^2
                                  +|\nabla E_b|+|g|+|V|\big).
\end{equation}

To estimate $|\nabla V|^2$ in $L^2$, use indices
$1\le d\le 2N$ for the components of $V$ and $1\le j\le N$
for spatial derivatives. Integration by parts gives
\begin{align*}
 \int|\nabla V|^4
 &=-\sum_{d,j}\int V_d\,\partial_j\big(|\nabla V|^2\partial_jV_d\big),\\
 \partial_j\big(|\nabla V|^2\partial_jV_d\big)
 &=|\nabla V|^2\partial_{jj}V_d
       +2\sum_{k,b}(\partial_k V_b)(\partial_{jk}V_b)(\partial_jV_d).
\end{align*}
This identity holds first on $C_c^\infty$ and passes to $H^2$ by
$H^2\hookrightarrow L^\infty\cap W^{1,4}$ in dimensions two and three.
H\"older's inequality gives
\begin{equation}\label{aff:GN}
 \int|\nabla V|^4\le C_N\|V\|_\infty\|D^2V\|_2\|\nabla V\|_4^2,
 \qquad \|\nabla V\|_4^2\le C_N\|V\|_\infty\|D^2V\|_2 .
\end{equation}
By \eqref{uw:layer-bound} and boundedness of $\bar Z$, the amplitude
$\|V\|_\infty$ in this inequality is bounded independently of $e$.
Equations \eqref{high:scalar-source}, \eqref{aff:comm-form}--\eqref{aff:GN}
and $\|\nabla E_b\|_2\le C_T$ now give
\begin{equation}\label{aff:comm}
 \sum_{1\le|\mu|\le2}\|J_\mu\|_2+\|S_V\|_{H^1}+\|g_t\|_2
                                    \le C_T(1+e^{1/2}) .
\end{equation}

For $1\le|\mu|\le2$ choose $i$ with $\mu_i>0$ and set
$H_\mu=J_\mu+(\partial^{\mu-e_i}S_V)\otimes e_i$, where $e_i$ is
the $i$th coordinate vector. Differentiation and testing yield
\begin{align}
 (P_\mu)_t-\Div(a\mathcal F(\nabla P_\mu))&=\Div H_\mu,\notag\\
 \tfrac12(\|P_\mu\|_2^2)' +\int a\mathcal F(\nabla P_\mu):\nabla P_\mu
          &=-\int H_\mu:\nabla P_\mu .\label{aff:tested}
\end{align}
By Cauchy--Schwarz and \eqref{aff:comm},
\[
 \left|\int H_\mu:\nabla P_\mu\right|
 \le\|F^{-1}H_\mu\|_2\|F\nabla P_\mu\|_2
 \le\tfrac12\theta_T\|F\nabla P_\mu\|_2^2+C_T(1+e).
\]
Sum over $|\mu|=2$ and use \eqref{high:first-differential} and
$e_1\le e$. By \eqref{high:form-lower},
\begin{equation}\label{aff:energy-est}
 e'+c_T\mathscr D_2\le C_T(1+e).
\end{equation}

We now show that \eqref{aff:tested} continues to hold up to the initial time.
By \eqref{lc:class},
\(P_\mu\in L^2(0,S;\mathcal V)\), where
\[
 \mathcal V=\{\phi\in L^2:F\nabla\phi\in L^2\},
\]
and for vector-valued functions the space above is defined componentwise.

For any \(\phi\in C_c^\infty\), the distributional identity \eqref{aff:tested} gives
\[
 |\langle (P_\mu)_t,\phi\rangle|
 \le \big(C_T\|F\nabla P_\mu\|_2
       +\|F^{-1}H_\mu\|_2\big)
                         \|F\nabla\phi\|_2 .
\]
Take a cutoff function \(\chi_R\) supported in \(B_{2R}\) and identically one on \(B_R\). Then
\[
 \|F\nabla((1-\chi_R)\phi)\|_2
 \le \|F\nabla\phi\|_{L^2(|x|>R)}
         +C R^{\ell/2-1}\|\phi\|_{L^2(R<|x|<2R)}
 \qquad(R\ge1).
\]
For any \(\phi\in\mathcal V\), the right-hand side of the inequality above tends to zero as \(R\to\infty\). Truncating first and then applying local mollification extends the duality pairing above to the whole space \(\mathcal V\).

Since \(V\in C([0,S];H^2)\) on the interval of existence of the local solution, combining this with \eqref{aff:comm} gives
\[
 (P_\mu)_t\in L^2(0,S;\mathcal V').
\]
Therefore, using the energy identity in the Hilbert triple
\[
 \mathcal V\subset L^2\subset\mathcal V'
\]
together with the initial trace in \eqref{it:trace} yields \eqref{aff:tested}.
For the zeroth-order energy estimate, it suffices to take the inner product of the source term with \(V\).
In addition, \eqref{high:scalar-source} shows that
\(g_t\in L^2(0,S;L^2)\), which also justifies testing the scalar equation by energy methods.

Finally, the initial conditions give
\[
 g(0)=A^{-1}\xi_0,\qquad
 V(0)=\big(u_0-(c\alpha/\eta)\nabla\xi_0,
                      -(\lambda_0\alpha/\eta)\nabla\xi_0\big).
\]
In particular,
\[
 e(0)\le C\big(\|\xi_0\|_{H^3}^2+\|u_0\|_{H^2}^2\big).
\]
For \(t\le S\), integrating \eqref{aff:energy-est} in time gives
\[
 e^{-C_Tt}(1+e(t))
 +c_T\int_0^t e^{-C_Ts}\mathscr D_2(s)\,ds
                \le 1+e(0).
\]
Since \(S\le T\), this yields \eqref{aff:global}.
\end{proof}

Suppose for contradiction that the maximal existence time satisfies \(T_*<\infty\), and take \(T=T_*+1\).
For any \(s<T_*\), using the solution at time \(s\) as initial data to restart the local solution, the initial data in \eqref{lc:data} satisfy
\[
 \begin{aligned}
 \|(a/A)(s)\|_\infty+\|(A/a)(s)\|_\infty
 &\le C_T,\\
 \|g(s)\|_2+\|v(s)-cW-sG,\,w(s)-W\|_{H^2}
    &\le C_{\lambda_0} e_2(s)^{1/2}\le C_T .
 \end{aligned}
\]
Here the first inequality follows from \eqref{aff:coeff-low}, and the second from \eqref{aff:global}.

By Proposition~\ref{lc:local-theorem}, for all the initial data above, the local existence time has a positive lower bound \(\tau>0\) independent of \(s\). Here, when restarting the local solution, the reference velocity is still taken to be the \(cW+tG\) corresponding to the absolute time \(t\).

Choose \(s\) sufficiently close to \(T_*\) such that
\[
 s<T_*<s+\tau.
\]
By uniqueness of the local solution, the original solution can be continued beyond \(T_*\), which contradicts \eqref{lc:continuation-criterion}.
Therefore, \(T_*=\infty\).

\section{Time derivatives and the Sobolev traces}\label{bare:energy-trace}

\subsection{A time-weighted estimate for the acceleration}
For $1\le|\mu|\le2$, write $P=\partial^\mu V$ and take $H_\mu$ as in
\eqref{aff:tested}. By \eqref{aff:comm} and \eqref{aff:global},
\[
 P_t=\Div\big(a\mathcal F(\nabla P)+H_\mu\big),\qquad
 \sup_{0\le s\le T}\|H_\mu(s)\|_2\le C_T .
\]
The term $aLV$ in $V_t$ requires a second factor of $F$ on $D^2V$.
For $R\ge1$ choose the multiplier
\begin{equation}\label{time:mult}
 m_R=\frac{F^2}{1+F^2/R^2}\uparrow F^2,\qquad
 \frac{F\nabla m_R}{m_R}=\frac{2\nabla F}{1+F^2/R^2},\qquad
 0<m_R\le\min\{R^2,F^2\}.
\end{equation}
At fixed $R$, multiplication by $m_R$ and by $\sqrt{m_R}$ is bounded
on $\mathcal V$. Indeed for either multiplier $M$,
\[
 \|FM\nabla P\|_2\le\|M\|_\infty\|F\nabla P\|_2,\qquad
 \|FP\nabla M\|_2\le C\|M\|_\infty\|P\|_2 .
\]
Set $K_R=\|\sqrt{m_R}P\|_2^2$, $L_R=\|F\sqrt{m_R}\nabla P\|_2^2$.
The time identity for $\sqrt{m_R}P$ in
$\mathcal V\subset L^2\subset\mathcal V'$ and the test $m_RP$ give
\begin{equation}\label{time:exact}
 \begin{aligned}
 \tfrac12 K_R'+\int m_R a\mathcal F(\nabla P):\nabla P
    &=I_1+I_2+I_3,\\
 I_1&=-\int a\mathcal F(\nabla P):(P\otimes\nabla m_R),\\
 I_2&=-\int m_R H_\mu:\nabla P,\qquad
 I_3=-\int H_\mu:(P\otimes\nabla m_R).
 \end{aligned}
\end{equation}
Use $a\asymp_T F^2$, $|\nabla m_R|\le Cm_R/F$ and
$\sqrt{m_R}/F\le1$. For any $\epsilon>0$,
\begin{align*}
 |I_1|&\le C_T\int (F\sqrt{m_R}|\nabla P|)(\sqrt{m_R}|P|)
       \le\epsilon L_R+C_{\epsilon,T}K_R,\\
 |I_2|&\le \|H_\mu\|_2
           \left\|\frac{\sqrt{m_R}}{F}F\sqrt{m_R}\nabla P\right\|_2
       \le\epsilon L_R+C_\epsilon\|H_\mu\|_2^2,\\
 |I_3|&\le C\|H_\mu\|_2
           \left\|\frac{\sqrt{m_R}}{F}\sqrt{m_R}P\right\|_2
       \le C(\|H_\mu\|_2^2+K_R).
\end{align*}
The integral on the left of \eqref{time:exact} is at least
$\kappa_F\inf_{[0,T]\times\R^N}(a/F^2)\,L_R$. Choose $2\epsilon$ smaller than half this
coefficient. If $\mu_i>0$, then
$|F\partial^\mu V|\le |F\nabla\partial^{\mu-e_i}V|$.
Consequently \eqref{aff:global} gives
\begin{equation}\label{time:K}
 K_R'+c_T L_R\le C_T(1+K_R),\qquad
 \int_0^T K_R(s)\,ds\le\int_0^T\mathscr D_2(s)\,ds\le C_T .
\end{equation}
Fix $0<\delta<t\le T$. Multiplication by $s$ and integration yield
\[
 tK_R(t)+c_T\int_\delta^t sL_R(s)\,ds
 \le\delta K_R(\delta)+\int_\delta^t
       \{(1+C_Ts)K_R(s)+C_Ts\}\,ds .
\]
At fixed $R$ one has
$\delta K_R(\delta)\le\delta R^2\sup_s\|P(s)\|_2^2\to0$.
The remaining bound is independent of $R$. Let $\delta\downarrow0$,
then $R\uparrow\infty$. Monotone convergence for each $t$, followed by
summation over $1\le|\mu|\le2$, gives
\begin{equation}\label{time:gain}
 \sup_{0<t\le T}t\sum_{j=1}^2\|F\nabla^j V(t)\|_2^2
   +\int_0^T t\sum_{j=2}^3\|F^2\nabla^j V\|_2^2\,dt\le C_T .
\end{equation}

Write $\mathcal R=\mathcal B(Z)\nabla V+H+E_b$ in \eqref{aff:nondiv}.
Since $\mathcal B$ is linear in $u,w$ and $\nabla\bar Z$ is bounded,
\begin{align*}
 \|\mathcal B(Z)\nabla V\|_2
     &\le C_T\|\nabla V\|_2,\\
 \|\nabla(\mathcal B(Z)\nabla V)\|_2
     &\le C_T\big(\|D^2 V\|_2+\|\nabla V\|_2+\|\nabla V\|_4^2\big).
\end{align*}
It follows from \eqref{aff:GN}, \eqref{aff:Hnorm},
\eqref{aff:resnorm} and \eqref{aff:global} that
$\|\mathcal R\|_{H^1}\le C_T$. For each spatial index $i$,
\[
 \partial_i V_t=aL\partial_iV+(\partial_i a)LV+\partial_i\mathcal R,
 \qquad \|(\partial_i a)LV\|_2\le C_T\|D^2V\|_2 .
\]
Hence for almost every $t>0$,
\begin{equation}\label{time:derivative}
 \|V_t\|_{H^1}\le C_T\big(1+\|F^2D^2 V\|_2+\|F^2D^3V\|_2\big).
\end{equation}
Squaring and integrating against $t\,dt$ in \eqref{time:derivative}
proves \eqref{aff:time} by \eqref{time:gain} and the identities
\[
 v_t-G=(V_1)_t,\qquad w_t=\lambda_0^{-1}(V_2)_t,\qquad
 u_t-G=(V_1)_t-(c/\lambda_0)(V_2)_t .
\]

\subsection{Recovery of the density and the initial values}
Set $W_1=w-W$ and $U_1=u-tG$. Since $F\ge\inf F>0$,
\[
 \int_0^T\|V\|_{H^3}^2\,dt
 \le C\int_0^T\big(\|V\|_2^2+\mathscr D_2\big)\,dt\le C_T .
\]
By \eqref{it:trace}, $V\in C([0,T];H^2)$. Substitution of
$W_1=V_2/\lambda_0$ and $U_1=V_1-cV_2/\lambda_0$ gives
\begin{equation}\label{time:affine-traces}
 \begin{aligned}
 &W_1,\ U_1,\ v-cW-tG\in C([0,T];H^2)\cap L^2(0,T;H^3),\\
 &W_1(0)=-\tfrac{\alpha}{\eta}\nabla\xi_0,\qquad U_1(0)=u_0,\qquad
 (v-cW-tG)(0)=u_0+cW_1(0).
 \end{aligned}
\end{equation}
To recover $g$, differentiate the first identity of \eqref{aff:scalar}.
For any multiindex $\nu$ with $|\nu|\le3$,
\[
 \partial^\nu\nabla g
 =-\frac{\eta}{\alpha}\sum_{\beta\le\nu}\binom{\nu}{\beta}
  \big\{\partial^\beta(A^{-1})\partial^{\nu-\beta}W_1
        -\partial^\beta(A^{-1}W)\partial^{\nu-\beta}g\big\}.
\]
Here $A^{-1}=O(\langle x\rangle^{-\ell})$ and
$A^{-1}W=O(\langle x\rangle^{-1})$ by \eqref{aff:orders}.
Each further derivative improves these bounds by one power of
$\langle x\rangle^{-1}$. Hence for $0\le j\le3$,
\begin{equation}\label{time:density-lift}
 \|g\|_{H^{j+1}}\le C_j(\|g\|_{H^j}+\|W_1\|_{H^j}).
\end{equation}
The multipliers are independent of time. Iterating the same inequality
on differences at $s,t$ for $j=0,1,2$ therefore gives
\[
 \|g(t)-g(s)\|_{H^3}\le C\big(\|g(t)-g(s)\|_2+
                                 \|W_1(t)-W_1(s)\|_{H^2}\big).
\]
The scalar equation gives $\|g(t)-g(s)\|_2\le
|t-s|\sup_{[0,T]}\|g_t\|_2$ by \eqref{aff:comm}.
At $j=3$ integrate the square of \eqref{time:density-lift} to obtain
\begin{equation}\label{time:gtrace}
 g\in C([0,T];H^3)\cap L^2(0,T;H^4),\qquad g(0)=\xi_0/A .
\end{equation}

Let $J_0(z)=(1+z)^{-1/\eta}-1$, so that
$\rho=\Omega+\Omega J_0(g)$. All derivatives of $J_0$ through order
four are bounded on the range of $g$. In the fourth-order chain rule,
\begin{align*}
 |D^4J_0(g)|\le C_T\big(&|D^4g|+|Dg|\,|D^3g|+|D^2g|^2\\
                         &+|Dg|^2|D^2g|+|Dg|^4\big).
\end{align*}
For $N=2,3$, $\|Dg\|_\infty+\|D^2g\|_4\le C\|g\|_{H^3}\le C_T$.
Together with $|J_0(g)|\le C_T|g|$ these bounds give
\[
 \|\rho\|_{H^4}\le\|\Omega\|_{H^4}
      +C\|\Omega\|_{W^{4,\infty}}\|J_0(g)\|_{H^4}
      \le C_T(1+\|g\|_{H^4}).
\]
Smooth composition in $H^3$ gives $\rho\in C([0,T];H^3)$.
Finally $\rho_t=-\Div(\rho U_1)-t\Div(\rho G)$, and for $j=1,2$,
\begin{align*}
 \|\rho_t\|_{H^j}
 &\le C\big(\|\rho\|_\infty\|U_1\|_{H^{j+1}}
       +\|U_1\|_\infty\|\rho\|_{H^{j+1}}
       +t\|G\|_{W^{j+1,\infty}}\|\rho\|_{H^{j+1}}\big).
\end{align*}
Continuity of multiplication in $H^2$ and
$\|t\rho(t)G\|_{H^2}\le C_T t$ yield the initial value of $\rho_t$.
Thus
\begin{align}
 \rho&\in C([0,T];H^3)\cap L^2(0,T;H^4),
   &\rho(0)&=(A+\xi_0)^{-1/\eta},\notag\\
 \rho_t&\in C([0,T];H^1)\cap L^2(0,T;H^2),
   &\rho_t(0)&=-\Div(\rho_0 u_0).\label{time:rho}
\end{align}

\subsection{The kinetic norms and the acceleration trace}
For orders zero through two,
\[
 \Omega F^{2i}=\Omega^{1-i\eta}\in L^\infty,\qquad
 \|V(t)-V(s)\|_{\mathcal H^2}\le C\|V(t)-V(s)\|_{H^2}.
\]
For order three, $\Omega F^6=(\Omega F^4)F^2\le C F^2$.
The reference terms are estimated separately:
\[
 \int\Omega F^{2j}|\nabla^j\bar Z(t)|^2
 \le\|\Omega\|_1\sup_x F^{2j}|\nabla^j\bar Z(t)|^2\le C_{j,T}.
\]
Indeed $F^j|\nabla^jW|=O(r^{\ell-1-j(1-\ell/2)})$ and
$F^j|\nabla^jG|=O(r^{-1-j(1-\ell/2)})$. It follows that
\begin{equation}\label{time:weightedZ}
 Z\in C([0,T];\mathcal H^2)\cap L^2(0,T;\mathcal H^3).
\end{equation}

In the nondivergence equation write $\mathcal R=\mathcal B(Z)\nabla V+H+E_b$.
Equations \eqref{aff:Hnorm} and \eqref{aff:GN} yield
\begin{align*}
 \|\mathcal R\|_{H^1}&\le C_T(1+\sqrt e),\\
 \|\sqrt\Omega\,aLV\|_2&\le C_T\|D^2V\|_2,\\
 \|\sqrt\Omega F\nabla(aLV)\|_2
   &\le C_T(\|D^2V\|_2+\|F D^3V\|_2).
\end{align*}
The multipliers used here satisfy
\[
 \sqrt\Omega\,F^2=\Omega^{1/2-\eta}\le C,\qquad
 \sqrt\Omega F|\nabla a|\le C_T,\qquad
 \sqrt\Omega F a\le C_T F .
\]
This proves $\int_0^T\|V_t\|_{\mathcal H^1}^2\le C_T$.
For the trace, write for $s,t\in[0,T]$
\begin{align*}
 &\|\sqrt\Omega(a(t)LV(t)-a(s)LV(s))\|_2\\
 &\qquad\le C_T\|D^2(V(t)-V(s))\|_2
       +C\|g(t)-g(s)\|_\infty\|D^2V(s)\|_2 ,
\end{align*}
using $a=A(1+g)$. Also
\begin{align*}
 \|\mathcal B(Z(t))\nabla V(t)-\mathcal B(Z(s))\nabla V(s)\|_2
 &\le C_T\|\nabla(V(t)-V(s))\|_2\\
 &\quad+C\|Z(t)-Z(s)\|_\infty\|\nabla V(s)\|_2 .
\end{align*}
All terms in $H$ are continuous in $L^2$ by \eqref{aff:H}, \eqref{time:gtrace}
and the bounded profile multipliers. Formula \eqref{aff:residual} gives
the same conclusion for $E_b$. Hence $V_t\in C([0,T];\mathcal H^0)$
with the trace
\[
 V_t(0)=a_0 LV(0)+\mathcal B(Z_0)\nabla V(0)+H(0)
 \quad\text{in }\mathcal H^0,\qquad E_b(0)=0 .
\]
In particular,
\begin{equation}\label{time:localacc}
 U_t\in C([0,T];L^2(B_L))\cap L^2(0,T;H^1(B_L)),
 \qquad L<\infty,\quad U=u,v,w ,
\end{equation}
since $\Omega,F$ are bounded above and below on $B_L$. This proves
\eqref{aff:kinetic} without requiring the unweighted norm
$\|A D^2V(0)\|_2$.

\paragraph{First time derivatives at the initial state.}
Put $g_0=g(0)=\xi_0/A$. The mass equation gives
\begin{align}
 g_t={}&\eta(1+g)(t\Div G+\Div U_1)\notag\\
 &+\frac{\eta}{\alpha A}
       (tG\cdot W+tG\cdot W_1+U_1\cdot W+U_1\cdot W_1).
 \label{time:first-variation}
\end{align}
The term independent of $U_1,W_1,g$ in the second line has
\[
 |\partial^\mu(A^{-1}G\cdot W)|\le C_\mu
             r^{-\ell}r^{-1}r^{\ell-1}r^{-|\mu|}
             =C_\mu r^{-2-|\mu|}.
\]
The other fixed multipliers $A^{-1}G$ and $A^{-1}W$ have bounded
derivatives. For $j=1,2$, the product rule in \eqref{time:first-variation}
and the bounds \eqref{time:affine-traces}, \eqref{time:gtrace} yield
\begin{align*}
 \|g_t(t)\|_{H^j}
 &\le C_T(1+\|g(t)\|_{H^j}+\|U_1(t),W_1(t)\|_{H^{j+1}}),\\
 g_t&\in C([0,T];H^1)\cap L^2(0,T;H^2),\\
 \dot g_0:=g_t(0)
 &=\eta(1+g_0)\Div u_0+\frac{\eta}{\alpha A}u_0\cdot w_0 .
\end{align*}
At order one continuity follows term by term from multiplication
$H^2\cdot H^1\subset H^1$ in $N\le3$. Consequently
\[
 \left\|\frac{g(t)-g_0}{t}-\dot g_0\right\|_{H^1}
 \le\sup_{0\le s\le t}\|g_t(s)-\dot g_0\|_{H^1}
                 \longrightarrow0\qquad(t\downarrow0).
\]
For $U=u,v,w$ the same integration in the kinetic measure gives
\begin{align}
 \left\|\frac{U(t)-U(0)}{t}-U_t(0)\right\|_{\mathcal H^0}
 &\le\sup_{0\le s\le t}\|U_t(s)-U_t(0)\|_{\mathcal H^0}\longrightarrow0,
 \notag\\
 \frac{\|U(t)-U(0)\|_{\mathcal H^1}}{\sqrt t}
 &\le\left(\int_0^t\|U_t(s)\|_{\mathcal H^1}^2\,ds\right)^{1/2}
                         \longrightarrow0 .\label{time:rate}
\end{align}
On $B_L$ the first line also holds with $L^2(B_L)$ in place of
$\mathcal H^0$, since $\inf_{B_L}\Omega>0$.

\begin{corollary}[Second time derivative of the density]\label{time:rtt}
On every finite interval,
\[
 \rho_{tt}\in L^2(0,T;L^2),\qquad
 \|\rho_t(t)-\rho_t(s)\|_2
          \le |t-s|^{1/2}\|\rho_{tt}\|_{L^2(s,t;L^2)},\quad 0\le s<t\le T .
\]
\end{corollary}
\begin{proof}
The time derivative of the continuity equation is
\begin{equation}\label{time:mass2}
 \rho_{tt}=-u\cdot\nabla\rho_t-\rho_t\Div u
                      -u_t\cdot\nabla\rho-\rho\Div u_t .
\end{equation}
By \eqref{rel:rho-ratio} and $w=\alpha a\nabla\log\rho$, we have
\[
 \rho\le C_T\Omega,\quad
 |\nabla\rho|\le C_T\Omega F^{-2},\quad
 \left\|\frac{\nabla\rho}{\sqrt\Omega}\right\|_\infty+
 \left\|\frac{\rho}{\sqrt\Omega F}\right\|_\infty\le C_T .
\]
Thus the terms on the right of \eqref{time:mass2} satisfy
\begin{align*}
 \|u\cdot\nabla\rho_t\|_2
    &\le C_T\|\rho_t\|_{H^1},\\
 \|\rho_t\Div u\|_2
    &\le C\|\rho_t\|_{H^2}\big(t\|\nabla G\|_2+\|\nabla U_1\|_2\big),\\
 \|u_t\cdot\nabla\rho+\rho\Div u_t\|_2
    &\le C_T\big(\|\sqrt\Omega\,u_t\|_2+
                            \|\sqrt\Omega F\nabla u_t\|_2\big).
\end{align*}
The first two bounds are square integrable in time by
\eqref{time:affine-traces} and \eqref{time:rho}. The last one uses
\eqref{aff:kinetic}, proved above. Integrating \eqref{time:mass2}
in $L^2$ and using the trace $\rho_t(0)=-\Div(\rho_0u_0)$ gives
the asserted estimate.
\end{proof}

\subsection{The velocity increments at infinity}
For $t\in[0,T]$, \eqref{aff:variables} and \eqref{time:affine-traces} give
\begin{align*}
 v(t)-v_0-tG&=V_1(t)-V_1(0),\\
 w(t)-w_0&=\lambda_0^{-1}(V_2(t)-V_2(0)),\\
 \nabla u(t)&=t\nabla G+\nabla V_1(t)-(c/\lambda_0)\nabla V_2(t).
\end{align*}
The first two differences are continuous in $H^2$. The last line
belongs to $C_tH^1\cap L^2_tH^2$, since $\nabla G\in H^2$.
Further, for $t>0$,
\begin{alignat*}{2}
 v(t)-v_0 &=tG+R_0(t),\qquad &R_0(t)&\in H^2,\\
 \nabla v(t)&=c\nabla W+R_1(t),&
 R_1(t)&=t\nabla G+\nabla V_1(t)\in H^1 .
\end{alignat*}
As $c>0$, membership of the left sides in $L^2$ is equivalent,
respectively, to $G\in L^2$ and $\nabla W\in L^2$.
The supplementary statements of Theorem~\ref{main:theorem} use
\[
 G\in L^2\ \Longrightarrow\ G\in H^3,\qquad
 \nabla W\in L^2\ \Longrightarrow\ \nabla W\in H^2
\]
by \eqref{aff:profile-acc} and \eqref{aff:orders}.
In radial coordinates the tail bounds needed here are
\begin{align*}
 \int_{|x|>1}|\nabla W|^2
 &\le C\int_1^\infty R^{N+2\ell-5}\,dR,\\
 \int_{|x|>1}|G|^2
 &\le C\int_1^\infty
       \big(R^{N+4\ell-7}+R^{N-3-2k(\gamma-1)}\big)\,dR .
\end{align*}
Using $\int_1^\infty R^\sigma\,dR<\infty$ for $\sigma<-1$ gives
\begin{align*}
 \ell<(4-N)/2&\quad\Longrightarrow\quad \nabla W\in L^2,\\
 \ell<(6-N)/4,\quad k(\gamma-1)>(N-2)/2
      &\quad\Longrightarrow\quad G\in L^2 .
\end{align*}
This proves the sufficient conditions in Remark~\ref{aff:scope}.
Finally $W,G\in C_0$ and $H^2\hookrightarrow C_0$ yield
$u,v,w\in C([0,T];C_0)$. For uniform decay use a finite
$\epsilon$-net of the image of $[0,T]$ in $C_0$, or \eqref{vel:exterior}.
For $\rho$ one directly has $\rho(t,x)\le C_T\Omega(x)$.

\section{Higher spatial derivatives at positive times}\label{pos:section}

\begin{proposition}[Interior regularity]
For every integer $j\ge0$ and $0<t_a<T$,
\begin{equation}\label{sc:physical-orders}
 \sup_{\substack{x\in\R^N\\ t_a\le t\le T}}
 F^j\big(\Omega^{-1}|\nabla^j\rho|+
            |\nabla^ju|+|\nabla^jv|+|\nabla^jw|\big)\le C_{j,t_a,T}.
\end{equation}
\end{proposition}
\begin{proof}
Fix $x_*\in\R^N$, $t_*\in[t_a,T]$ and put
\[
 r_*=r_0 F(x_*),\qquad x=x_*+r_*y,\qquad
 P(t,y)=Z(t,x),\qquad b(t,y)=a(t,x)/r_*^2 ,
\]
where $4r_0\|\nabla F\|_\infty\le 1/2$. Write $D=\nabla_y$ in this proof
and denote $u(t,x),w(t,x)$ in these coordinates by $\tilde u,\tilde w$.
On $B_1$, $F(x)/F(x_*)$ lies between $7/8$ and $9/8$. By
\eqref{rel:rho-ratio}, \eqref{uw:layer-bound} and $\nabla_x a=-(\eta/\alpha)w$,
\begin{equation}\label{pos:coeff-gradient}
 0<c_T\le b\le C_T,\qquad |P|+|DP|\le C_{t_a,T},\qquad
 Db=-\frac{\eta}{\alpha r_*}\tilde w
 \quad\text{on }[t_a/2,T]\times B_1 .
\end{equation}
In particular $r_*^{-1}\le(r_0\inf F)^{-1}$ and $\tilde u,\tilde w$
are fixed linear functions of $P$. Substituting
$\nabla_x Z=r_*^{-1}DP$ into \eqref{grad:augmented-div} gives
\begin{equation}\label{pos:equation}
 P_t-\Div_y(b\mathcal F(DP))=H,\qquad
 H=r_*^{-1}\big(-\tilde u\cdot DP+
                \alpha^{-1}\mathcal F(DP)\tilde w\big)+C(r_*^2b)P .
\end{equation}

\emph{Differentiation of the flux and the source.}
Fix $m\ge1$, $|\mu|=m$ and choose $i$ with $\mu_i>0$.
For $P_\mu=\partial^\mu P$, differentiating \eqref{pos:equation} gives
\begin{equation}\label{pos:comm}
 (P_\mu)_t-\Div_y(b\mathcal F(DP_\mu))=\Div_y L_\mu,\quad
 L_\mu=J_\mu+(\partial^{\mu-e_i}H)\otimes e_i ,
\end{equation}
where
\[
 J_\mu=\sum_{0<\xi\le\mu}\binom{\mu}{\xi}
          (\partial^\xi b)\mathcal F(D\partial^{\mu-\xi}P).
\]
Only $m-1$ derivatives of $H$ occur in $L_\mu$.
The identity for $Db$ gives, on $B_R$ with $1/2\le R\le1$,
\[
 \|D^s b\|_2\le C_{s} r_*^{-1}\|D^{s-1}P\|_2\quad(s\ge1),
 \qquad
 \|b\|_{H^m}\le C_{m,T}(1+\|P\|_{H^{m-1}}).
\]
For $m=1$, $J_{e_i}=b_i\mathcal F(DP)$ and
$\|J_{e_i}\|_2+\|H\|_2\le C_{t_a,T}(1+\|P\|_{H^1})$.
For $m\ge2$ put $l=m-1$. On these balls the product estimate is
\begin{equation}\label{pos:tame}
 \|fg\|_{H^l}\le C_l\big(\|f\|_\infty\|g\|_{H^l}
                             +\|g\|_\infty\|f\|_{H^l}\big).
\end{equation}
Indeed, for an individual product of total order $l$, set
$q_s=2l/s$ for $1\le s\le l$ and $q_0=\infty$. Bounded extension from
the ball and Gagliardo--Nirenberg give
\[
 \frac1{q_s}+\frac1{q_{l-s}}=\frac12,\qquad
 \|D^s f\|_{q_s}
 \le C_l\|f\|_\infty^{1-s/l}\|f\|_{H^l}^{s/l}.
\]
H\"older's inequality on $D^s f\,D^{l-s}g$, followed by Young's
inequality, gives the two terms in \eqref{pos:tame}. Dilation from
$B_1$ gives a common constant for the stated radii.
In $J_\mu$ take $f=Db$, $g=DP$, $s=|\xi|-1$. Thus
\[
 \|J_\mu\|_2\le C_m\big(\|Db\|_\infty\|DP\|_{H^{m-1}}
                  +\|DP\|_\infty\|Db\|_{H^{m-1}}\big).
\]
For the first two terms of $H$, apply \eqref{pos:tame} to $P$ and $DP$.
For the pressure, let $\sigma=(\gamma-\alpha)/\eta>0$. Then
$C(r_*^2b)=r_*^{-2\sigma}b^{-\sigma}C(1)$ and
\[
 \|b^{-\sigma}\|_{H^l}
 \le C_{l,T}(1+\|b\|_{H^l}).
\]
In fact a derivative of order $l$ is a sum of bounded multiples of
$\prod_{d=1}^q D^{s_d}b$, where $s_d\ge1$ and $\sum_d s_d=l$.
The preceding interpolation with exponents $2l/s_d$ bounds each
product in $L^2$ by $C_l\|b\|_\infty^{q-1}\|b\|_{H^l}$.
Since \(r_*^{-2\sigma}\) is bounded, applying estimate \eqref{pos:tame} to \(b^{-\sigma}P\) once more yields, for every \(m\ge1\),
\begin{equation}\label{pos:errors}
 \|J_\mu\|_{L^2(B_R)}+\|H\|_{H^{m-1}(B_R)}
       \le C_{m,t_a,T}(1+\|P\|_{H^m(B_R)}).
\end{equation}

\emph{Local energy inequality.}
Let
\[
 \tau=\min(1,t_a/4),\qquad
 I_R=[t_*-\tau R^2,t_*],\qquad
 Q_R=I_R\times B_R.
\]
For \(1/2\le r<R\le1\), choose a spatial cutoff function \(\chi\)
and a temporal cutoff function \(\omega\) such that the support of \(\chi\) is contained in
\(B_R\), and \(\omega\) vanishes identically near the left endpoint of the time interval \(I_R\).
Both cutoff functions take values between zero and one and satisfy
\[
 \chi|_{B_r}=1,\quad\omega|_{I_r}=1,\quad
 |D\chi|\le \frac{C}{R-r},\quad
 |\omega'|\le \frac{C}{\tau(R-r)^2}.
\]
Testing equation \eqref{pos:comm} with \(\omega\chi^2P_\mu\) gives the identity
\begin{align*}
 \frac12\frac{d}{dt}\int\omega\chi^2|P_\mu|^2
    +\int\omega\chi^2 b\mathcal F(DP_\mu):DP_\mu
 ={}&\tfrac12\int\omega'\chi^2|P_\mu|^2\\
 &-2\int\omega\chi b\mathcal F(DP_\mu):
                      (P_\mu\otimes D\chi)\\
 &-\int\omega\chi^2L_\mu:DP_\mu\\
 &-2\int\omega\chi L_\mu:(P_\mu\otimes D\chi).
\end{align*}
Set
\[
 A_\mu=\|\sqrt\omega\chi DP_\mu\|_2,\qquad
 B_\mu=\|\sqrt\omega|D\chi|P_\mu\|_2,\qquad
 E_\mu=\|\sqrt\omega L_\mu\|_2.
\]
Let \(c_*=\kappa_F\inf b>0\).
Using the Cauchy--Schwarz inequality and Young's inequality, the sum of the absolute values of the three flux error terms above is at most
\[
 C_T A_\mu B_\mu+A_\mu E_\mu+2B_\mu E_\mu
    \le \tfrac12c_* A_\mu^2+C_T(B_\mu^2+E_\mu^2).
\]

Integrating the energy identity above from the left endpoint of the time interval \(I_R\) to \(s\in I_r\), and using estimate \eqref{pos:errors}.
Taking the supremum over \(s\in I_r\) yields an upper bound for the energy term,
while taking \(s=t_*\) yields an upper bound for the dissipation term.
Summing the energy estimates corresponding to derivatives of orders one through \(m\),
and combining them with the zeroth-order estimate in \eqref{pos:coeff-gradient}, we obtain
\begin{equation}\label{pos:nested}
 \sup_{I_r}\|P\|_{H^m(B_r)}^2+\int_{I_r}\|P\|_{H^{m+1}(B_r)}^2\,dt
 \le\frac{C_{m,t_a,T}}{(R-r)^2}
                \left(1+\int_{I_R}\|P\|_{H^m(B_R)}^2\,dt\right).
\end{equation}

At the $m$th step assume only $P\in L^2(I_R;H^m(B_R))$ and the
bounds in \eqref{pos:coeff-gradient}. Let $\beta=\mu-e_i$,
$R'=(R+r)/2$, $\tau_h f(y)=f(y+he_i)$ and $\delta_h=(\tau_h-I)/h$.
For $0<|h|<R-R'$ use $U_h=\delta_h\partial^\beta P$ on $Q_{R'}$.
In distributions,
\begin{equation}\label{pos:weak-quot}
 \begin{aligned}
 \delta_h\partial^\beta(b\mathcal F(DP))
   &=(\tau_h b)\mathcal F(DU_h)+K_h,\\
 \delta_h\partial^\beta H
   &=\partial_i\int_0^1\partial^\beta H(t,y+\theta he_i)\,d\theta .
 \end{aligned}
\end{equation}
The remainder is
\begin{align*}
 K_h={}&(\delta_h b)\mathcal F(D\partial^\beta P)\\
 &+\sum_{0<\xi\le\beta}\binom{\beta}{\xi}
  \big\{(\tau_h\partial^\xi b)\mathcal F(\delta_h D\partial^{\beta-\xi}P)
     +(\delta_h\partial^\xi b)\mathcal F(D\partial^{\beta-\xi}P)\big\}.
\end{align*}
Write each difference quotient as an average of $\partial_i$ on the
translated segment. In the first term $\delta_h b$ is bounded by
$\|Db\|_\infty$. The two products in braces distribute $m-1$
derivatives between $Db$ and $DP$, with respectively $|\xi|-1$
and $|\xi|$ derivatives on $Db$. All translated points lie in $B_R$.
The same H\"older exponents as above and Minkowski's inequality give
\[
 \|K_h\|_{L^2(B_{R'})}
 +\left\|\int_0^1\partial^\beta H(t,\cdot+\theta he_i)\,d\theta
        \right\|_{L^2(B_{R'})}
 \le C_{m,t_a,T}(1+\|P(t)\|_{H^m(B_R)}).
\]
For fixed $h$, $U_h\in L^2(I_{R'};H^1(B_{R'}))$ by the outer $H^m$
bound. Its equation gives $(U_h)_t\in L^2(I_{R'};H^{-1}(B_{R'}))$.
The local energy identity therefore applies with a spatial cutoff in
$B_{R'}$. The estimate is uniform in $h$ since
$\|U_h(t)\|_{L^2(B_{R'})}\le\|\partial^\mu P(t)\|_{L^2(B_R)}$
and $\tau_h b\ge\inf b$. As $h\to0$, $U_h\to P_\mu$ locally in
$L^2$ in space-time. The bounded gradients converge weakly along a
subsequence to $DP_\mu$. Weak lower semicontinuity gives
\eqref{pos:nested} with $R'-r=(R-r)/2$ in the cutoff bounds.
For the initial interior regularity argument in
Proposition~\ref{lc:local-theorem}, this calculation uses only bounds
on the fixed outer cylinder.

\emph{Induction and return to physical variables.}
Fix $m\ge2$ and put $R_i=1-i/(2m)$ for $0\le i\le m$.
Write $A_i=\sup_{I_{R_i}}\|P\|_{H^i(B_{R_i})}^2$ and
$B_i=\int_{I_{R_i}}\|P\|_{H^{i+1}(B_{R_i})}^2\,dt$. By
\eqref{pos:coeff-gradient}, $B_0\le C_{t_a,T}$. At the first two orders
\eqref{pos:nested} gives
\[
 A_1+B_1\le C_{1,t_a,T}(2m)^2(1+B_0),\qquad
 A_2+B_2\le C_{2,t_a,T}(2m)^2(1+B_1).
\]
In general $A_i+B_i\le C_{i,t_a,T}(2m)^2(1+B_{i-1})$, whence
$A_m+B_m\le C_{m,t_a,T}$. To include the upper time face, take a sequence of
times increasing to $t_*$ in the set where the bound holds. A subsequence converges
weakly in $H^m(B_{1/2})$, and its distributional limit is $P(t_*)$
by the local time trace. This proves
\begin{equation}\label{pos:all-chart}
 \sup_{\substack{x_*\in\R^N\\ t_*\in[t_a,T]}}
       \|Z(t_*,x_*+r_*\,\cdot)\|_{H^m(B_{1/2})}\le C_{m,t_a,T}.
\end{equation}
For $m>j+N/2$, Sobolev embedding and $r_*=r_0F(x_*)$ yield
\[
 F(x_*)^j|\nabla_x^j Z(t_*,x_*)|
       =r_0^{-j}|D^jP(t_*,0)|\le C_{j,t_a,T}.
\]
For the density use
\[
 \rho(t_*,x_*+r_*y)
     = r_*^{-2/\eta} b(t_*,y)^{-1/\eta}
     = r_0^{-2/\eta}\Omega(x_*) b(t_*,y)^{-1/\eta}.
\]
By \eqref{pos:coeff-gradient} and \eqref{pos:all-chart}, $b$ is
bounded in $H^m(B_{1/2})$ and bounded away from zero there. The
composition estimate and the same embedding bound $|D^j b^{-1/\eta}(t_*,0)|$
uniformly. Multiplying by $r_*^{-j}$ and evaluating at $y=0$ gives
\eqref{sc:physical-orders}, since $v,w,u$ are fixed linear functions of $Z$.
\end{proof}

Squaring the velocity bounds, multiplying by $\Omega$ and integrating yields
\begin{equation}\label{pos:chart-sum}
 \sup_{[t_a,T]}\|Z\|_{\mathcal H^m}^2
 \le \|\Omega\|_1\sum_{i=0}^m\sup_{[t_a,T]}\|F^i\nabla^i Z\|_\infty^2 .
\end{equation}
The bound of order $m+1$ gives
$\int_{t_a}^T\|Z(t)\|_{\mathcal H^{m+1}}^2\,dt\le C_{m,t_a,T}$.
For the time derivatives, \eqref{pos:equation} and the mass equation give
\[
 P_t=b\Div_y\mathcal F(DP)+\mathcal F(DP)Db+H,\qquad
 b_t=\frac{\eta b}{r_*}\Div_y\tilde u+
           \frac{\eta}{\alpha r_*^2}\tilde u\cdot\tilde w .
\]
Thus one time derivative uses at most two additional spatial derivatives.
Repeated differentiation gives all mixed derivatives on $[t_a,T]$.
For the kinetic norms, local time continuity and the integrable
majorant $C_{m,t_a,T}\Omega$ give strong continuity by dominated convergence.

\section{Uniqueness up to the initial time}\label{rough:stability}

Take two positive solutions with the same traces and the bounds
\eqref{main:pointwise}, \eqref{main:layer}. Write
\[
 g_i=a_i/A-1,\quad b=g_1-g_2,\quad z=Z_1-Z_2,\quad
 \delta u=u_1-u_2,\quad\delta w=w_1-w_2,\qquad k_1(t)=1+t^{-1/2}.
\]
We use the fixed density measure $\|q\|_\Omega^2=\int\Omega|q|^2$.
The bounds common to the two solutions are
\begin{align}
 c_T\le1+g_i\le C_T,\qquad
 |u_i|+|w_i|+|Z_i|&\le C_T,\notag\\
 F(|\nabla Z_i|+|\nabla u_i|)&\le C_T k_1(t),\qquad t>0 .
 \label{uni:given}
\end{align}

\subsection{The density difference}
From \eqref{aff:scalar} one has
\begin{align}
 \nabla b&=-\frac{\eta}{\alpha A}\delta w-b\nabla\log A,\notag\\
 |F\nabla b|&\le C_T(|z|+|b|),\qquad
 |F\nabla g_i|\le C_T .\label{uni:db}
\end{align}
These estimates use $\inf F>0$, $|\delta w|\le|z|/\lambda_0$,
$F/A=F^{-1}$ and $F|\nabla\log A|\le C$.
Again by \eqref{aff:scalar},
\begin{align*}
 |(g_i)_t|&\le\eta(1+g_i)|\Div u_i|
                    +\frac{\eta}{\alpha A}|u_i||w_i|\le C_T k_1(t),\\
 |b(t,x)|&\le C_T\int_0^t(1+s^{-1/2})\,ds\le C_T(t+2\sqrt t) .
\end{align*}
Integration first from $\delta$ to $t$ and then use of the common local
initial trace justifies the second line. Thus, with $d_b=\|b\|_\Omega^2$,
\begin{equation}\label{uni:initial-b}
 \lim_{t\downarrow0}t^{-1/2}d_b(t)=0 .
\end{equation}
The exact difference equation is
\[
 b_t=\eta(1+g_1)\Div\delta u+\eta b\Div u_2+
       \frac{\eta}{\alpha A}(\delta u\cdot w_1+u_2\cdot\delta w).
\]
Pair it with $\Omega b$. For the divergence,
\begin{align*}
 \int\Omega b(1+g_1)\Div\delta u
 =-\int\Omega\delta u\cdot\big\{(1+g_1)\nabla b+
       b\nabla g_1+b(1+g_1)\nabla\log\Omega\big\}.
\end{align*}
By \eqref{uni:db}, and $|\delta u|+|\delta w|\le C|z|$, its absolute
value is at most $C_T\int\Omega(|z|^2+|b||z|)$. Also,
\begin{align*}
 \left|\int\Omega b^2\Div u_2\right|
     &\le C_T k_1(t)d_b,\\
 \left|\int\Omega A^{-1}b(\delta u\cdot w_1+u_2\cdot\delta w)\right|
     &\le C_T d_b^{1/2}d_z^{1/2},\qquad d_z=\|z\|_\Omega^2 .
\end{align*}
It follows that
\begin{equation}\label{uni:scalar}
 d_b'(t)\le C_T k_1(t)d_b(t)+C_T d_z(t).
\end{equation}

\subsection{The augmented velocity difference}
Let $B_i=C(a_i)$ denote the pressure matrix in this calculation.
The divergence equations \eqref{grad:augmented-div} give
\begin{equation}\label{uni:vec}
 z_t-\Div(a_1\mathcal F(\nabla z))
    =\Div(Ab\,\mathcal F(\nabla Z_2))+H_z ,
\end{equation}
where
\begin{align*}
 H_z={}&-u_1\cdot\nabla z-\delta u\cdot\nabla Z_2
 +\alpha^{-1}\mathcal F(\nabla z)w_1+
       \alpha^{-1}\mathcal F(\nabla Z_2)\delta w\\
 &\hspace{8mm}+B_1z+(B_1-B_2)Z_2 .
\end{align*}
Since $B_i=(1+g_i)^{-(\gamma-\alpha)/\eta}C(A)$,
\begin{equation}\label{uni:R}
 |B_1-B_2|\le C_T|b|,\qquad
 |H_z|\le C_T|\nabla z|+C_T k_1(t)|z|+C_T|b| .
\end{equation}
Testing with $\Omega z$, split the principal integral:
\begin{align*}
 \int a_1\mathcal F(\nabla z):\nabla(\Omega z)
 &=\int\Omega a_1\mathcal F(\nabla z):\nabla z+
      \int\Omega a_1\mathcal F(\nabla z):(z\otimes\nabla\log\Omega)\\
 &\ge c_T\|F\nabla z\|_\Omega^2-
               C_T\int\Omega(F|\nabla z|)|z| .
\end{align*}
The coefficient difference in \eqref{uni:vec} is estimated by
\begin{align*}
 \left|\int Ab\,\mathcal F(\nabla Z_2):\nabla(\Omega z)\right|
 &\le C_T k_1(t)\int\Omega|b|(F|\nabla z|+|z|)\\
 &\le\epsilon\|F\nabla z\|_\Omega^2+
         C_{\epsilon,T}k_1(t)^2d_b+C_Td_z .
\end{align*}
Finally \eqref{uni:R} gives
\[
 \left|\int\Omega H_z\cdot z\right|
 \le\epsilon\|F\nabla z\|_\Omega^2+
        C_{\epsilon,T}\big(k_1(t)d_z+d_b\big).
\]
Combining these bounds yields
\begin{equation}\label{uni:vector}
 d_z'+c_T\|F\nabla z\|_\Omega^2
          \le C_T k_1(t)^2d_b+C_T k_1(t)d_z .
\end{equation}
For the spatial integrations, first take $t\in[\delta,T]$ and insert
$\chi_R^2$. The extra terms are bounded by
$C_{\delta,T}\sup_{\mathcal A_R}(F/R)\int_{\mathcal A_R}\Omega$
by \eqref{uni:given} and \eqref{uni:db}. This tends to zero.

\subsection{The singular coefficient at zero}
Let $\mathcal J(t)=d_z(t)+t^{-1/2}d_b(t)$. By
\eqref{uni:scalar}--\eqref{uni:vector},
\begin{align*}
 \mathcal J'
 &\le C_T\big[(k_1+t^{-1/2})d_z+
             (k_1^2+t^{-1/2}k_1)d_b\big]-\tfrac12t^{-3/2}d_b\\
 &\le C_T k_1(t)\mathcal J(t),\qquad
       \sqrt t\,k_1(t)^2=\sqrt t+2+t^{-1/2}\le C_T k_1(t).
\end{align*}
By the initial trace and dominated convergence, $d_z(t)\to0$.
Equation \eqref{uni:initial-b} shows that $\mathcal J(\delta)\to0$.
For $0<\delta<t$ it follows that
\[
 0\le\mathcal J(t)\le\mathcal J(\delta)
   \exp\big(C_T[t-\delta+2(\sqrt t-\sqrt\delta)]\big)\longrightarrow0 .
\]
Thus $g_1=g_2$, $Z_1=Z_2$. The definitions of $g,Z$ determine $\rho,u$.

\begin{proof}[Completion of the proof of Theorem~\ref{main:theorem}]
Proposition~\ref{lc:local-theorem} and \eqref{aff:global} give a
global positive solution with the prescribed data.
Equations \eqref{rel:rho-ratio}, \eqref{uw:layer-bound}, and \eqref{grad:target}
give the relative density and velocity estimates. Equations
\eqref{time:gain}, \eqref{time:affine-traces}, \eqref{time:rho},
\eqref{time:weightedZ} and \eqref{time:localacc} give the asserted
regularity. The estimates for positive time and uniqueness follow
from \eqref{sc:physical-orders} and \eqref{uni:scalar}--\eqref{uni:vector}.
\end{proof}

\section{The lower endpoint of the viscosity exponent}\label{sec:alpha-endpoint}
When choosing the initial data, one already needs to satisfy the condition \(\alpha>1-1/N\).
In the three-dimensional case, the stronger lower bound on \(\alpha\) appears only when choosing the exponent of the power test function. The direct computation below shows where these two restrictions come from.

\begin{proposition}\label{end:mass-obstruction}
Let \(\rho\) be a positive \(C^1\) function on \(\R^N\), and let \(\eta>0\).
If
\[
 \int_{\R^N}\rho<\infty,\qquad
 \|\nabla\rho^{-\eta}\|_{L^\infty}<\infty ,
\]
then necessarily \(\eta<1/N\).
\end{proposition}

\begin{proof}
Let \(a=\rho^{-\eta}\). Integrating its gradient along the line segment connecting the origin and \(x\) gives
\[
 0<a(x)=a(0)+\int_0^1\nabla a(tx)\cdot x\,dt
    \le a(0)+\|\nabla a\|_\infty|x|
    \le C(1+|x|).
\]
Raising both sides of the inequality above to the power \(-1/\eta\), since the exponent is negative, reverses the direction of the inequality. Hence
\[
 \rho(x)\ge c(1+|x|)^{-1/\eta}.
\]
Integrating radially over the region \(|x|>1\), the finiteness of the mass implies
\[
 N-1-\frac1\eta<-1,
\]
that is, \(\eta<1/N\), which proves the proposition.
\end{proof}

In particular, in the three-dimensional case, when \(\alpha=2/3\), as long as the total mass at some time is finite and nonzero, the estimate in \eqref{grad:target} cannot hold at that time.
This conclusion remains valid even if the prescribed algebraic decay condition on the density is relaxed, because the proof above does not use any assumption on the reference profile \(\Omega\).

We next examine the admissible parameter range when \(\alpha\) is slightly larger than \(2/3\).
Fix \(0\le\beta<1\), and at the point under consideration take
\[
 v=e_1,\qquad Dv=\operatorname{diag}(s,t,t).
\]
At \(v=e_1\), the first derivative of the power map \(v\mapsto |v|^{p-2}v\) multiplies the first component by \(p-1\) and leaves the remaining components unchanged. Therefore
\begin{align}
 d^{-1}\mathsf S(Dv):D(|v|^{p-2}v)
 &= (p-1)s^2+2t^2
    -\eta(s+2t)((p-1)s+2t)\notag\\
 &=\alpha(p-1)s^2+2(2\alpha-1)t^2
    -2p(1-\alpha)st .
 \label{end:diagonal-test}
\end{align}
The determinant of the matrix corresponding to this quadratic form in two variables is
\[
 2\alpha(2\alpha-1)(p-1)-p^2(1-\alpha)^2
 =2D_3(\alpha,p).
\]
Indeed, here we used the identities
\[
 \alpha(2\alpha-1)=3\alpha-2+2(1-\alpha)^2,
 \qquad
 p^2-4(p-1)=(p-2)^2.
\]

By multiplying the corresponding affine function by a smooth cutoff function that equals one in a neighborhood of the point under consideration, one can construct a smooth compactly supported vector field with any prescribed function value and first derivative at that interior point.

Therefore, even if one performs the power test on a single velocity field, the condition \(D_3>0\) is necessary for the pointwise coercivity estimate to hold strictly for arbitrary gradients.
In the joint test with two vector fields, setting the second block to zero yields exactly the same example.

When \(Dv\) is a symmetric matrix, regardless of which eigenvalue is chosen, one has
\[
 \mathsf S(Dv)=d\bigl(Dv-\eta\tr(Dv)I\bigr).
\]

For $2/3<\alpha<1$, $D_3(\alpha,2)=3\alpha-2>0$ and $D_3$ is strictly concave in $p$. If there is any $p>3$ with $D_3(\alpha,p)>0$, the whole interval between $2$ and $p$ belongs to the positive set. In particular $2(3\alpha-2)-(1-\alpha)^2/2=D_3(\alpha,3)>0$, which requires $\alpha>7-2\sqrt{10}$. For the estimates on intrinsic balls we choose $p>2/\eta-3$ as in \eqref{main:p-choice}. The same concavity argument shows that a $p$ satisfying both conditions exists, when $\varepsilon=\nu$, exactly when $D_3(\alpha,p_3)>0$. Formula \eqref{mom:3d-new-range} is therefore the source of $\alpha_\dagger$. At $\alpha=2/3$ and $p=3$ the choice $s=1$, $t=3/2$ makes the form in \eqref{end:diagonal-test} equal to $-1/6$. This example concerns dissipation of a pointwise power test. It gives no conclusion about singularity formation for the evolution equation.

At $\beta=0$ in two dimensions, $p_2=2\alpha/(1-\alpha)$. Solving $D_2(\alpha,p)=0$ for the larger root gives $p_{\max}=2\alpha/(\alpha-\sqrt{2\alpha-1})$. The denominator is positive since $\alpha^2-(2\alpha-1)=(1-\alpha)^2$. For $1/2<\alpha<1$,
\[
 p_2<p_{\max}\quad\Longleftrightarrow\quad
 2\alpha-1<\sqrt{2\alpha-1},
\]
which follows from $0<2\alpha-1<1$. Hence the strict interval needed to obtain both the dissipative moment and the local rescaling persists down to the finite-mass threshold in two dimensions.

\appendix

\section{An interior estimate for the velocity system}\label{sec:parabolic-appendix}

The velocity moment supplies one spatial exponent $p$. We keep this
exponent fixed. The freedom to choose a larger exponent for integration
in time gives the endpoint estimate at the center of a backward
cylinder. We include the argument for systems since the first-order
term contains matrices and the leading term has a longitudinal part.

Write $Q_r=(-r^2,0)\times B_r(0)$. On a cylinder $Q=I\times B$ let
\[
 \|g\|_{q,p;Q}
  =\left(\int_I\left(\int_B|g(s,z)|^p\,dz\right)^{q/p}ds\right)^{1/q}.
\]
The corresponding norm $W_{q,p}^{1,2}$ is the sum of the four
$L^q_sL^p_z$ norms of $g$, $g_s$, $\nabla g$, and $D^2g$.

\begin{lemma}\label{int:lame-local-lemma}
Let $N<p<\infty$, and let $\mathcal A$ be a constant real linear map
on $\mathbb R^{m\times N}$ such that
\[
 |\mathcal A(L)|\le K|L|,\qquad
 \mathcal A(L):L\ge\kappa|L|^2\quad(\kappa>0).
\]
Suppose $a$ is measurable in time, $0<a_*\le a\le a^*$, and
$|a(s,z)-a(s,z')|\le\omega(|z-z'|)$ for a.e. $s$ and
$z,z'\in B_1$, where $\omega(r)\to0$ as $r\downarrow0$.
Consider a local strong solution of
\begin{equation}\label{int:local-model}
 Y_s-a\Div\mathcal A(\nabla Y)
         =\sum_{j=1}^N B_j\partial_jY+G \quad\text{in }Q_1 .
\end{equation}
Assume
\[
 M=\sum_j\|B_j\|_{L^\infty_sL^p_z(Q_1)}<\infty,\qquad
 Y,G\in L^\infty_s L^p_z(Q_1).
\]
Here it suffices that on compact interior subcylinders the solution
belong qualitatively to $W_{q,p}^{1,2}$ for the finite $q$ chosen
below. In particular the lemma applies to the classical solutions on
their intervals of local existence. Then
\begin{equation}\label{int:local-lame-estimate}
\begin{aligned}
 \|Y\|_{L^\infty(Q_{1/2})}
     +\|\nabla Y\|_{L^\infty(Q_{1/2})}
 \le C\big(&\|Y\|_{L^\infty_s L^p_z(Q_1)}
       +\|G\|_{L^\infty_s L^p_z(Q_1)}\big).
\end{aligned}
\end{equation}
The constant depends only on $N,m,p,K,\kappa,a_*,a^*,M$ and
$\omega$. For a solution that is spatially $C^1$ continuously up to
$s=0$, the estimate holds on that time face as well.
\end{lemma}

\begin{proof}
\emph{The principal operator.}
Choose once and for all a finite $q$ satisfying
\begin{equation}\label{int:mixed-subcritical}
 q\ge p,\qquad \frac2q+\frac Np<1.
\end{equation}
For example $q=p+4/(1-N/p)$ works. The coefficient tensor of the
nondivergence operator $L_0Y=Y_s-a\Div\mathcal A(\nabla Y)$ is the
product of $a$ with a constant tensor. In particular $a$ is outside the
spatial divergence and no derivative of $a$ occurs here. The
Legendre--Hadamard condition follows on taking $L=\zeta\otimes\xi$:
\[
 a\,\mathcal A(\zeta\otimes\xi):(\zeta\otimes\xi)
   \ge a_*\kappa |\zeta|^2|\xi|^2 ,
       \qquad \xi\in\mathbb R^N,\quad\zeta\in\mathbb R^m .
\]
For complex vectors the corresponding real-part estimate follows by
applying the real inequality to the real and imaginary parts separately.

For the whole-space theorem extend $a(s,\cdot)$ by composition with
the nearest point map onto $\overline B_1$. This projection is
$1$-Lipschitz; $a(s,\cdot)$ has a continuous extension to the closed
ball by the modulus assumption. A representative may be chosen
measurably in $s$ by taking limits along a countable dense subset.
This construction preserves the upper and lower bounds and the
modulus. On every ball of radius $r$ the spatial mean of
$|a(s,z)-a(s,z')|$ in its two variables is thus bounded by
$\omega(2r)$, uniformly in $s$. Averaging this estimate also in time
gives the spatial VMO condition on the matrix coefficients.

We use the following consequence of Dong and Kim
\cite[Theorem~2.4]{DongKimMixed}. On a time interval of fixed length one,
a function $V$ of zero initial trace satisfies
\begin{equation}\label{int:frozen-estimate}
 \|V\|_{W^{1,2}_{q,p}((-1,0)\times\mathbb R^N)}
      \le C_0\|L_0V\|_{q,p;(-1,0)\times\mathbb R^N}.
\end{equation}
The theorem in the cited journal version is for nondivergence
systems, bounded coefficients satisfying the Legendre--Hadamard
inequality, spatial VMO, and $1<p\le q<\infty$. Its operator has the
opposite overall sign, which leaves the estimate unchanged.
The constant depends on the length of the time interval, fixed here
before any cutoff is taken. We apply this estimate only to the
principal part. The coefficients $B_j$ in the present lemma are
allowed to be unbounded in space.

\emph{Spatial interpolation.}
For every $R\in[1/2,7/8]$, $U\in W^{2,p}(B_R)$ and $0<d\le1$, the
bounds
\begin{equation}\label{int:both-interpolations}
 \|U\|_\infty+\|\nabla U\|_\infty+\|\nabla U\|_p
 \le d\|U\|_{W^{2,p}(B_R)}
           +C d^{-l}\|U\|_{L^p(B_R)}
\end{equation}
hold for some finite $l=l(N,p)>0$. To see the power of $d$, extend
from the ball and use the Gagliardo--Nirenberg exponents
$N/(2p)$ for $U$ in $L^\infty$, $(1+N/p)/2$ for $\nabla U$ in
$L^\infty$, and $1/2$ for $\nabla U$ in $L^p$. All are strictly less
than one since $p>N$. For $0<\theta<1$, Young's inequality bounds
$CX^\theta Y^{1-\theta}$ by
$dX+C_\theta d^{-\theta/(1-\theta)}Y$. This gives the displayed
estimate with the largest of these exponents after adjusting $C$.
The ball extension constants are bounded throughout the interval of
radii. The same inequality holds on all of $\mathbb R^N$, and
integration in time gives the corresponding $L^q_s$ estimate. In
particular, on the whole space
\[
 \left\|\sum_jB_j\partial_jV\right\|_{q,p}
 \le M\|\nabla V\|_{L^q_sL^\infty_z}
 \le Md\|V\|_{W^{1,2}_{q,p}}+CMd^{-l}\|V\|_{q,p},
\]
where $B_j$ may be extended by zero outside $B_1$. Choose
$d$ so that $C_0Md\le1/4$. Then this first-order term is absorbed on
application of \eqref{int:frozen-estimate}. The choice is also valid
for $M=0$ if $M$ is replaced by $1+M$ in its denominator.

\emph{Losses at a cutoff.}
Take $1/2\le r<R\le7/8$, write $h=R-r$ and choose a cutoff
$\chi$ supported in $(-R^2,0]\times B_R$, equal to one on $Q_r$
and zero near the left time face. We can arrange
\[
 0\le\chi\le1,\qquad |\nabla\chi|\le C h^{-1},\qquad
 |D^2\chi|+|\chi_s|\le C h^{-2}.
\]
Use $V=\chi Y$, extended by zero in space and on the left in time.
In component notation let $A^{ij}$ be the constant matrices for which
$\Div\mathcal A(\nabla Y)=\sum_{i,j}A^{ij}\partial_{ij}Y$.
Direct differentiation gives
\[
\begin{aligned}
 L_0V={}&\sum_j B_j\partial_jV+\chi G
       -\sum_j (\partial_j\chi)B_jY+\chi_sY\\
 &-a\sum_{i,j}A^{ij}\big(
 (\partial_{ij}\chi)Y+(\partial_i\chi)\partial_jY
                  +(\partial_j\chi)\partial_iY\big).
\end{aligned}
\]
The two mixed cutoff derivatives have been kept separately; this
identity therefore holds without a symmetry assumption on the matrices.
In the term containing $B_jY$, use
$\|B_jY\|_{L^p(B_R)}\le\|B_j\|_{L^p(B_R)}
\|Y\|_{L^\infty(B_R)}$ at each time. Bounding this product by the
product of two $L^p$ norms would in general give only $L^{p/2}$.

Put $E(r)=\|Y\|_{W^{1,2}_{q,p}(Q_r)}$ and
$H=\|Y\|_{q,p;Q_1}+\|G\|_{q,p;Q_1}$. After absorbing the term
$\sum B_j\partial_j V$ as above, the cutoff terms satisfy
\[
 E(r)\le C_Mh^{-2}H+
  C_Mh^{-1}\big(\|\nabla Y\|_{q,p;Q_R}
                       +\|Y\|_{L^q_sL^\infty_z(Q_R)}\big).
\]
Here $\|V\|_{q,p}\le\|Y\|_{q,p;Q_1}$ and $C_M$ also contains the
principal-part constants. Apply \eqref{int:both-interpolations} on
$B_R$ with $d$ proportional to $\epsilon h/C_M$.
There are constants $k=\max(2,1+l)$ and $C_\epsilon$ such that
\begin{equation}\label{int:nesting}
 E(r)\le\epsilon E(R)+C_\epsilon h^{-k}H .
\end{equation}
In particular the power $k$ does not change when $\epsilon$ is
decreased. For any fixed $1/2<r_*<R_*<7/8$, take
$r_n=R_*-(R_*-r_*)2^{-n}$. Iterating \eqref{int:nesting} gives
\[
 E(r_*)\le\epsilon^n E(R_*)+
 C_\epsilon\left(\frac2{R_*-r_*}\right)^k
             \sum_{j=0}^{n-1}(2^k\epsilon)^j H .
\]
Choose $0<\epsilon<2^{-k-1}$. The series converges and the first
term tends to zero. Only qualitative local regularity is used to
dispose of that term. If the time face $s=0$ has no assigned trace,
make these tests up to $s=-\delta<0$ instead, taking the same spatial
radii and lower time cutoffs and the same norms truncated at $-\delta$.
The whole-space constant is uniform in this upper time: the
zero-initial solution for the truncated right-hand side can be
continued on $(-\delta,0)$ by the homogeneous whole-space problem
and estimated on the fixed interval of length one. Uniqueness gives
the original solution on the truncated interval. Thus one can first
pass $n\to\infty$ for each $\delta$, then $\delta\downarrow0$.
We have proved $E(r_*)\le C H$ on any fixed inner cylinder as above.

\emph{Point evaluation.}
We give an explicit proof of the mixed-norm embedding needed here.
Take one further cutoff, supported in $Q_{r_*}$, equal to one on
$Q_{1/2}$, and write $W$ for the product with $Y$. We have
$\|W_s-\Delta W\|_{q,p}\le C E(r_*)$ and the initial trace is zero.
Let $\Gamma_t(z)=(4\pi t)^{-N/2}\exp(-|z|^2/(4t))$ and
$D=W_s-\Delta W$. The heat equation on the whole space gives
$W(s)=\int_{-1}^{s}\Gamma_{s-\sigma}*D(\sigma)\,d\sigma$.
The formula follows first for smooth functions by differentiating
$e^{(s-\sigma)\Delta}W(\sigma)$ in $\sigma$, and then for the indicated
Sobolev functions by density or uniqueness of the zero-data heat
problem. For $p'=p/(p-1)$,
\[
 \|\nabla^i\Gamma_t\|_{L^{p'}}
       =C_{N,p,i}t^{-i/2-N/(2p)},\qquad i=0,1.
\]
Space convolution and H\"older's inequality in time now give
\[
 \|\nabla^i W(s)\|_\infty\le C
   \left(\int_0^1 t^{-q'(i/2+N/(2p))}\,dt\right)^{1/q'}
             \|D\|_{q,p},\qquad q'=q/(q-1).
\]
For $i=1$ the integral is finite precisely when
$2/q+N/p<1$, and the requirement for $i=0$ is weaker. This proves
the asserted bound for both $W$ and its gradient. Approximation of
$D$ in $L^q_sL^p_z$ by smooth functions, together with this same
uniform estimate, gives continuous representatives in the smaller
cylinder. The assumed trace at the time face agrees with these
representatives. Finally $H$ is at most the sum of the two
$L^\infty_sL^p_z$ norms in \eqref{int:local-lame-estimate} since the
outer time interval has length one.
\end{proof}

\section{The modulus of a Lam\'e solution}\label{ap:lame}
The preceding interior estimate is needed even when the two diffusion
coefficients are close. Consider the constant-coefficient Cauchy
problem
\[
 U_t=\nu_0\Delta U+b_0\nabla\Div U,\qquad
       \nu_0>0,\quad\nu_0+b_0>0 .
\]
Here $U$ takes values in $\mathbb R^N$, with $N\ge2$. Its Fourier symbol has positive transverse and longitudinal
diffusivities. We show that the inequality
$\|U(t)\|_\infty\le\|U(0)\|_\infty$ for all smooth compactly
supported initial fields holds exactly when $b_0=0$.

For $b_0\ne0$ choose $l$ with $b_0 l>0$ and a cutoff
$0\le\chi\le1$ equal to one near zero. Set
\[
 \theta(x)=l x_1x_2,\qquad
 U(0,x)=\chi(x)(\cos\theta(x),\sin\theta(x),0,\ldots,0).
\]
Then $|U(0,x)|\le1$ with equality near zero. At zero
$\theta=0$, $\nabla\theta=0$ and $\Delta\theta=0$.
The first component has zero Hessian there since
$\partial_{ij}\cos\theta
=-\cos\theta\,\partial_i\theta\partial_j\theta-
  \sin\theta\,\partial_{ij}\theta$.
The Hessian of the second component agrees with that of $\theta$.
The only nonzero entries are $(1,2)$ and $(2,1)$, both equal to $l$.
Consequently
\[
 U(0,0)=e_1,\qquad\Delta U(0,0)=0,\qquad
 [\nabla\Div U(0,0)]_j
     =\sum_i\partial_{ji}U_i(0,0)=l\delta_{j1}.
\]
The solution is differentiable in time at zero for these smooth
data. At the fixed point $x=0$ this gives
$\partial_t|U(t,0)|_{t=0}=e_1\cdot U_t(0,0)=b_0l>0$.
Thus $|U(t,0)|>1$ for sufficiently small positive $t$. For
$b_0=0$ each component is a heat solution and
$(\partial_t-\nu_0\Delta)|U|^2=-2\nu_0|\nabla U|^2\le0$;
scalar comparison gives the asserted contraction. This calculation
explains the use of the finite-power flux bound and the subsequent
system estimate for the effective velocity.

\section{The velocity spaces at infinity}\label{en:app-weight}

For the exact profile $\Omega=\langle x\rangle^{-k}$, at zero velocity and zero relative perturbation, the effective initial datum is already nontrivial:
\[
 a_0=\langle x\rangle^{k\eta},\quad
 w_0=-\alpha k\,x\langle x\rangle^{k\eta-2},\quad
 v_0=cw_0.
\]
Consequently $|w_0|\asymp |x|^{k\eta-1}$ for $|x|\ge1$ and $w_0\to0$. Nevertheless its unweighted $L^2$ mass is bounded below by a positive multiple of
\[
 \int_1^\infty r^{N-1+2(k\eta-1)}\,dr .
\]
For $N\ge2$ this integral diverges since $k\eta>0$. The same field has finite weighted kinetic energy since
$\int\Omega |w_0|^2\le\|w_0\|_\infty^2\int\Omega<\infty$.
For the gradient,
\[
 \partial_j(w_0)_i=-\alpha k\big\{\delta_{ij}\langle x\rangle^{k\eta-2}
    +(k\eta-2)x_ix_j\langle x\rangle^{k\eta-4}\big\}.
\]
In every tangential direction the second matrix vanishes. Thus $|\nabla w_0|$ is comparable to $|x|^{k\eta-2}$ at infinity, including the lower estimate. In dimension three its unweighted square is integrable only if $k\eta<1/2$. The boundedness of $\sqrt{a_0}\,\nabla w_0$ instead follows from $3\vartheta-2<0$. This gives the necessity of subtracting the gradient of the reference field in the three-dimensional cases with $k\eta\ge1/2$. The next computation shows that even the physical acceleration can fail to
belong to unweighted $L^2$ at time zero. Take $\gamma=1$ and $u_0=0$.
For this smooth profile the original momentum equation gives
\[
 u_t(0)=-\nabla\log\Omega+
 \varepsilon^2\nabla\bigl(\alpha F^2\Div w_0+|w_0|^2/2\bigr).
\]
The first term equals $kx/\langle x\rangle^2$. For the second, derivatives of
$F^2=\langle x\rangle^{k\eta}$ of order $j\le3$ are
$O(|x|^{k\eta-j})$ at infinity, so the gradient in parentheses is
$O(|x|^{2k\eta-3})=o(|x|^{-1})$. It follows that
$|u_t(0,x)|\ge c/|x|$ for large $|x|$, with divergent square integral
in both dimensions. This is the reason for specifying the time derivative
in \eqref{aff:kinetic} in the kinetic measure. Moreover, \eqref{aff:increments} gives $v(t)-v_0\notin L^2$ and $u(t)\notin L^2$ at every $t>0$ for this example, since $G_\Omega=u_t(0)\notin L^2$.

\paragraph{The pressure and capillary contributions for a radial profile.}
Keep $\Omega=\langle x\rangle^{-k}$ and set $r=\langle x\rangle$,
$\ell=k(1-\alpha)$. Since $W=-\alpha k x r^{\ell-2}$,
\[
 \Div W=-\alpha k\{(N+\ell-2)r^{\ell-2}
                              +(2-\ell)r^{\ell-4}\}.
\]
Using $|x|^2=r^2-1$ gives
\begin{align*}
 \alpha A\Div W+\tfrac12|W|^2
    &=\alpha^2 k(C_0r^{2\ell-2}+C_1r^{2\ell-4}),\\
 C_0&=k/2-(N+\ell-2),\qquad C_1=\ell-2-k/2 .
\end{align*}
Consequently
\begin{equation}\label{tail:exact-G}
 \begin{aligned}
 G_\Omega=kx\big\{&\gamma r^{-2-k(\gamma-1)}
     +\eps^2\alpha^2(2\ell-2)C_0r^{2\ell-4}\\
     &+\eps^2\alpha^2(2\ell-4)C_1r^{2\ell-6}\big\}.
 \end{aligned}
\end{equation}
Put $d_p=1+k(\gamma-1)$, $d_c=3-2\ell$, $d_r=5-2\ell$.
For $d\in\{d_p,d_c,d_r\}$ let
\[
 b_d=\gamma{\bf1}_{d=d_p}
     +\eps^2\alpha^2(2\ell-2)C_0{\bf1}_{d=d_c}
     +\eps^2\alpha^2(2\ell-4)C_1{\bf1}_{d=d_r}.
\]
In \eqref{tail:exact-G}, combine the terms with the same decay order, and denote the combined coefficient by \(b_d\). If \(d_*\) is the smallest decay exponent for which
\(b_{d_*}\ne0\), then
\[
 \lim_{|x|\to\infty}|x|^{d_*}|G_\Omega(x)|
 =k|b_{d_*}|.
\]
Therefore, including the case in which all coefficients vanish, we have
\begin{equation}\label{tail:exact-cut}
 G_\Omega\in L^2
 \quad\Longleftrightarrow\quad
 b_d=0\quad\text{for all }d\le N/2.
\end{equation}
Indeed, the radial square integral corresponding to a term of decay order \(d\) is
\[
 \int_1^\infty s^{N-1-2d}\,ds,
\]
which diverges logarithmically when \(2d=N\).
Since the last term has decay exponent \(d_r>3\), this term is always square integrable.

We now give two examples. Take \(N=3\), \(\alpha=4/5\),
\(k=4\), and \(\nu=\eps\).
Then \(\ell=4/5\), \(C_0=1/5\), and \(d_c=7/5\).

\begin{enumerate}
\item
If \(\gamma=7/5\), then \(d_p=13/5\).
In this case the pressure force belongs to \(L^2\), while the capillary force contains a nonzero term of decay order \(|x|^{-7/5}\).
Therefore, by \eqref{aff:increments}, for every \(t>0\),
\[
 v(t)-v_0\notin L^2.
\]

\item
If \(\gamma=11/10\), then \(d_p=d_c=7/5\).
At this decay order, the combined coefficient is
\[
 b_{7/5}=\frac{11}{10}-\frac{32}{625}\eps^2 .
\]
When \(\eps^2=1375/64\), the pressure force and the capillary force cancel exactly at this order, leaving only a term with decay exponent \(d_r=17/5\).
Therefore, in this case,
\[
 G_\Omega\in L^2,\qquad
 v-v_0\in C([0,T];H^2).
\]
\end{enumerate}

Examining the initial trace at \(t=0\) can also explain the difference between
\eqref{aff:time} and the estimates for time derivatives in the constant diffusion coefficient case in \cite{GHLvac}.

Still take \(\rho_0=\Omega\), and let
\[
 u_0=\sum_{n\ge2}n^{-1}
 \phi(\cdot-2^{n^2}e_1)e_1,\qquad
 0\ne\phi\in C_c^\infty(B_1).
\]
Since the supports of the terms are pairwise disjoint, \(u_0\in H^2\).
Write
\[
 L_v=\Div\mathsf S(\nabla\,\cdot).
\]
At the initial time, the effective velocity equation gives
\[
 v_t(0)-G_\Omega=A L_vu_0+f,\qquad f\in L^2,
\]
where \(A=a_\Omega\).
Indeed, since \(w_0=w_\Omega\), all remaining terms can be written as products of bounded coefficients with \(\nabla u_0\) or \(u_0\), including the nonlinear convection term \(u_0\cdot\nabla u_0\).
The ellipticity of $L_v$ implies $L_v(\phi e_1)\ne0$. On the $n$th
support $A\asymp 2^{n^2 k\eta}$, so $A L_vu_0\notin L^2$. The local
time trace fixes this value distributionally. Thus a global
$C([0,T];L^2)$ trace for the corrected acceleration would exclude
velocities allowed by \eqref{main:data}.

More explicitly, for this datum let $R_0=v_t(0)-G_\Omega-A L_vu_0$.
Expanding \eqref{mom:v-conservative} yields
\begin{align*}
 R_0&=-u_0\cdot\nabla(u_0+cW)+\mathsf S(\nabla u_0)W,\\
 \|R_0\|_2&\le C(\|u_0\|_\infty+\|W\|_\infty)\|\nabla u_0\|_2
                      +c\|\nabla W\|_\infty\|u_0\|_2 .
\end{align*}
The symbol of $-L_v$ has eigenvalues $\nu|\xi|^2$ and
$\alpha d|\xi|^2$. By Plancherel,
$\|L_v(\phi e_1)\|_2\ge\min(\nu,\alpha d)\|\Delta\phi\|_2>0$.
Consequently the two integrals of the principal part satisfy
\begin{align*}
 \int |A L_vu_0|^2\,dx
   &\ge C\|L_v(\phi e_1)\|_2^2
                    \sum_{n\ge2}n^{-2}2^{\,2\ell n^2}=\infty,\\
 \int\Omega |A L_vu_0|^2\,dx
   &\le \|\Omega^{1-2\eta}\|_\infty\|L_v(\phi e_1)\|_2^2
                                     \sum_{n\ge2}n^{-2}<\infty .
\end{align*}
Thus the acceleration appearing in \eqref{time:rate} has finite kinetic
norm even for this sequence of translated bumps.

For the same profile the isothermal entropy at time zero is absolutely integrable, since $r^{N-1-k}\log r$ is integrable at infinity. The second spatial moment is infinite when $N<k\le N+2$. Hence replacing the fractional moment in the entropy argument by a second moment would discard genuine data in Theorem~\ref{main:theorem}. Conversely, smoothness or decay of $u_0$ cannot compensate for a mass divergence of the prescribed background at $k=N$. These conclusions can all be checked on the unperturbed density, before solving any equation.

\section{Homogeneous inequalities for density powers}\label{app:homogeneous}
This appendix records the spatial inequalities used in
\eqref{ld:negative-morrey} and \eqref{ld:max-time}. For a positive
density tending to zero the two issues are different. A negative power
of the density can grow at infinity, while a positive power can decay
too slowly to belong to $L^2$. We give the arguments on balls with
constants independent of their radii.

\subsection{Morrey's inequality using only the gradient}
For $p>N$, $g\in W_{\mathrm{loc}}^{1,p}(\R^N)$ and $\nabla g\in L^p$,
take the locally continuous representative. We claim
\begin{equation}\label{app:morrey-difference}
 |g(x)-g(y)|\le C_{N,p}|x-y|^{1-N/p}
          \|\nabla g\|_{L^p(B_{2|x-y|}((x+y)/2))}.
\end{equation}
To prove the claim, put $r=|x-y|>0$, let $B$ be the ball on the right
and denote the mean of $g$ over $B$ by $g_B$. Work first with $g$ smooth.
For $x_1=x$ or $y$, apply the fundamental theorem of calculus along
the segments from $x_1$ to $z\in B$:
\[
 |g(x_1)-g_B|
 \le \frac1{|B|}\int_0^1\int_B
       |z-x_1|\,|\nabla g(x_1+t(z-x_1))|\,dz\,dt .
\]
For fixed $t$ substitute $h=t(z-x_1)$. The new integration region
lies in $|h|<4rt$, and $x_1+h\in B$ by convexity. Its Jacobian
contributes $t^{-N}$ and the length $|z-x_1|$ contributes a
further $t^{-1}|h|$. For each $h\ne0$ integrate this bound first
in $t$:
\[
 \frac{|h|}{|B|}\int_{|h|/(4r)}^1 t^{-N-1}dt
           \le C_N |h|^{1-N},\qquad 0<|h|<4r .
\]
It follows that
\[
 |g(x_1)-g_B|\le C_N\int_B
              \frac{|\nabla g(z)|}{|z-x_1|^{N-1}}\,dz .
\]
Let $p'=p/(p-1)$. The $p'$-power of the kernel has integral at most
$C_N\int_0^{4r}t^{N-1-(N-1)p'}dt$.
The power at zero is greater than $-1$ exactly when $p>N$ and its
$1/p'$ power is $C_{N,p}r^{1-N/p}$. H\"older's inequality, first
with $x_1=x$ and then with $x_1=y$, proves \eqref{app:morrey-difference}.
For a locally Sobolev function, convolution on a slightly larger ball
converges in $W^{1,p}(B)$; the estimate just proved, together with
convergence of the means, gives uniform convergence on smaller balls
and the same inequality for the continuous representative. Only the
gradient of $g$ on a finite ball occurs. In particular the calculation
applies with $g=\rho^{-s_0}$ irrespective of the behavior of $g$ itself
at infinity.

\subsection{A three-dimensional homogeneous estimate without a polynomial ambiguity}
Let $\phi\in L^a(\R^3)$ for a finite $1\le a<\infty$ and suppose its
local weak first derivatives are in $H^1_{\mathrm{loc}}$ and
$D^2\phi\in L^2(\R^3)$. Then
\begin{equation}\label{app:homo-gradient-six}
                  \|\nabla\phi\|_6\le C\|D^2\phi\|_2 .
\end{equation}
Here is a derivation that also identifies the additive constants
in the individual components of $\nabla\phi$. Fix $g=\partial_i\phi$
and let $\psi\in C_c^\infty(B_1)$ have integral one. On $B_R$ the
ordinary Sobolev--Poincar\'e inequality about the mean gives
\[
 \|g-g_{B_R}\|_{L^6(B_R)}\le C\|\nabla g\|_{L^2(B_R)} .
\]
The constant does not depend on $R$: in the substitution $x=Rz$ the
$L^6$ norm of the value and the $L^2$ norm of the gradient both
carry the same factor $R^{1/2}$. Put
$\psi_R(x)=R^{-3}\psi(x/R)$ and $m_R=\int g\psi_R$. Since
$\|\psi_R\|_{6/5}=R^{-1/2}\|\psi\|_{6/5}$, one has
\[
 |m_R-g_{B_R}|\le CR^{-1/2}\|\nabla g\|_{L^2(B_R)}.
\]
When measuring this constant in $L^6(B_R)$ the factor $R^{1/2}$
cancels $R^{-1/2}$. In particular
$\|g-m_R\|_{L^6(B_R)}\le C\|\nabla g\|_{L^2(B_R)}$.
We can determine $m_R$ because $g$ is the derivative of $\phi$:
\[
 |m_R|=\left|\int\phi\,\partial_i\psi_R\right|
    \le R^{-1-3/a}\|\phi\|_a\|\partial_i\psi\|_{a'}\to0 .
\]
For any fixed $L$, restrict the previous estimate to $B_L\subset B_R$
and let $R\to\infty$. It follows that
$\|g\|_{L^6(B_L)}\le C\|\nabla g\|_2$; sending $L$ to infinity and
summing over $i$ gives \eqref{app:homo-gradient-six}.
For instance, an affine function of nonzero slope would have a
nonzero constant gradient and zero Hessian. Its exclusion comes from
the finite $L^a$ hypothesis on $\phi$. With
$\phi=\rho^{(3\alpha-2)/2}$ one may take $a=2/(3\alpha-2)$, by mass
conservation alone.

\subsection{The scale that fixes the time-integrable density power}
Let $g$ be in $L^a(\R^3)$ with $1\le a<\infty$, and let $\nabla
g\in L^6$. On $B_l(x)$ estimate the average by H\"older and the
difference from the average by the first argument of this appendix
at $p=6$. Writing $U=\|g\|_a$ and $V=\|\nabla g\|_6$, one obtains
\[
              |g(x)|\le C\big(l^{-3/a}U+l^{1/2}V\big),\qquad l>0 .
\]
If both norms are positive, choose $l=(U/V)^{1/(1/2+3/a)}$. The
two terms then agree and yield
\[
 \|g\|_\infty\le C V^{\theta}U^{1-\theta},\qquad
                   \theta=6/(a+6) .
\]
If either norm vanishes, $g=0$ almost everywhere by integrability,
so the inequality holds without optimizing. To see how this determines
the endpoint, set $b_0=(3\alpha-2)/2$, $Q_0=6\alpha-3$ and
$g=\rho^{b_0}$, $a=Q_0/b_0$. The two quantities supplied by energy
are $\sup_t U^a=\sup_t\int\rho^{Q_0}$ and
$\int_0^S V^2\,dt$. If the interpolation estimate is raised to a
power $s$, its gradient factor becomes $V^{\theta s}$. Using exactly
the two time-integrable powers of $V$ requires $s=2/\theta$.
The density maximum then has exponent
\[
 b_0s=\frac{b_0(a+6)}{3}
     =\frac{6\alpha-3}{3}+3\alpha-2=5\alpha-3 .
\]
The exponent of the integral $\int\rho^{Q_0}$ is
$(1-\theta)s/a=1/3$. The endpoint $\gamma=6\alpha-3$ in the
velocity-moment argument uses this precise pair of exponents.
Smaller positive powers of the density maximum are integrable on a
finite time interval by $x^d\le1+x^{5\alpha-3}$ for
$0<d\le5\alpha-3$. A higher power would require additional information
beyond these two energy bounds and this interpolation.
\section*{Acknowledgments}
X. Huang is partially supported by Chinese Academy of Sciences Project for Young Scientists in Basic Research (Grant No. YSBR-031) and National Natural Science Foundation of China(No. 12494542).
\section*{AI assistance}

The authors used ChatGPT (OpenAI) to assist in the mathematical
analysis and the preparation of this manuscript. The main idea
was inspired by the approach of Gu, Huang and Lei~\cite{GHLvac}
to the quantum Navier--Stokes equations with vacuum at infinity.
Taking a blow-up criterion in terms of the upper bounds of the
density $\rho$ and the velocity $u$ as a starting point, the
authors asked ChatGPT to explore the coupled equations for $w$
and $v$ and investigate possible ways of obtaining uniform
$L^\infty$ estimates for these two quantities.

The authors subsequently reviewed and revised the mathematical
arguments, checked the calculations and proofread the manuscript.
The authors take full responsibility for the accuracy, originality
and integrity of the entire work.
\vspace{1cm}
    
	\noindent\textbf{Data availability statement.} Data sharing is not applicable to this article.
	
	\vspace{0.3cm}
	\noindent\textbf{Conflict of interest.} The authors declare that they have no conflict of interest.

\end{document}